\documentclass{amsart}

\usepackage{amsmath,amssymb,amsthm,amscd}
\usepackage{bm}
\usepackage{color}
\usepackage{mathrsfs}
\usepackage{mathtools}
\usepackage{upgreek}
\usepackage[all]{xy}
\usepackage{comment}
\usepackage{appendix}
\usepackage{tikz}
\usetikzlibrary{cd}

\newtheorem{theorem}{Theorem}

\newtheorem{proposition}[theorem]{Proposition}
\newtheorem{lemma}[theorem]{Lemma}
\newtheorem{corollary}[theorem]{Corollary}
\newtheorem{example}[theorem]{Example}
\newtheorem{remark}[theorem]{Remark}

\newtheorem*{thmA}{Theorem A}
\newtheorem*{thmB}{Theorem B}

\numberwithin{theorem}{section}
\numberwithin{equation}{section}

\newcommand{\Z}{\mathbb{Z}}
\newcommand{\Q}{\mathbb{Q}}
\newcommand{\C}{\mathbb{C}}

\newcommand{\g}{\mathfrak{g}}

\newcommand{\gl}{\mathfrak{gl}}
\newcommand{\slf}{\mathfrak{sl}}

\newcommand{\Lie}{\operatorname{Lie}}

\newcommand{\Kdim}{\operatorname{Kdim}}

\newcommand{\p}{\mathfrak{p}}

\newcommand{\Vect}{\operatorname{Vect}}
\newcommand{\Der}{\operatorname{Der}}
\newcommand{\End}{\operatorname{End}}
\newcommand{\Hom}{\operatorname{Hom}}
\newcommand{\Ker}{\operatorname{Ker}}
\newcommand{\Img}{\operatorname{Img}}
\newcommand{\id}{\operatorname{id}}
\newcommand{\ev}{\operatorname{ev}}
\newcommand{\red}{\operatorname{red}}
\newcommand{\Spec}{\operatorname{Spec}}
\newcommand{\isom}[1][]{\mathop{\xrightarrow[#1]%
{\rule{0pt}{.9ex}%
{\raisebox{-.4ex}[0ex][-.6ex]{$\mspace{3mu}\sim\mspace{3mu}$}}}}}
\newcommand{\NO}[1]{:\!#1\!:}

\newcommand{\nubf}{{\boldsymbol{\nu}}}

\title[Wakimoto realization]{Wakimoto realization and screening operators for affine vertex superalgebras}

\author[N. Genra]{Naoki Genra}
\address{Faculty of Science, Academic Assembly, University of Toyama 3190 Gofuku, Toyama, Japan, 930--8555.}
\email{genra@sci.u-toyama.ac.jp}

\author[T. Iwane]{Takumi Iwane}
\address{Graduate School of Mathematics, Nagoya University. Furocho, Chikusaku, Nagoya, Japan, 464--8602.}
\email{takumi.iwane.c8@math.nagoya-u.ac.jp}

\author[S. Nakatsuka]{Shigenori Nakatsuka}
\address{Laboratoire de Mathématiques d’Orsay, Université Paris-Saclay, 91405 Orsay, France}
\email{ shigenori.nakatsuka@universite-paris-saclay.fr}

\begin{document}

\begin{abstract}
We give a uniform construction of Wakimoto realizations of universal affine vertex superalgebras associated with basic classical simple Lie superalgebras.
Our construction is based on the chiralization of differential operator realizations arising from the geometry of flag supervarieties.
For an arbitrary choice of a triangular decomposition, we construct a family of Wakimoto modules and the corresponding screening operators associated with the simple roots.
We further show that, at generic levels, the image of the Wakimoto realization coincides with the intersection of the kernels of these screening operators.
These results extend the theory of Wakimoto realizations and screening operators for affine vertex algebras to the super setting.
\end{abstract}

\maketitle
\section{Introduction}

Wakimoto modules constitute an important class of representations of affine Kac–Moody algebras.
They were originally introduced by Wakimoto \cite{Wakimoto} for the affine Lie algebra associated with $\mathfrak{sl}_2$ and subsequently generalized by Feigin and Frenkel \cite{FF88, FF90} to affine Lie algebras associated with arbitrary finite-dimensional simple Lie algebras.
A fundamental feature of Wakimoto modules is that they provide realizations of affine Lie algebras in terms of free fields.
Such realizations have played an important role in conformal field theory, the representation theory of affine Lie algebras, and the theory of $W$-algebras.

From the point of view of vertex algebras, Wakimoto modules arise naturally from an embedding of a universal affine vertex algebra into a tensor product of a $\beta\gamma$-system and a Heisenberg vertex algebra.
A geometric construction of this embedding is based on the infinitesimal action of a simple Lie algebra on the big cell of the corresponding flag variety.
By passing from differential operators to their chiral analogues, one obtains the Wakimoto realization of the affine vertex algebra.
This approach was developed systematically by Frenkel \cite{Frenkel} and provides a geometric interpretation of the free field realization.

Another essential ingredient in the theory of Wakimoto modules is a family of intertwining operators, called screening operators.
These operators are naturally associated with the simple roots of the underlying Lie algebra and admit a geometric interpretation in terms of the action of the maximal unipotent subgroup on the big cell.
One of the fundamental results in the theory asserts that, at generic levels, the image of the Wakimoto realization coincides with the intersection of the kernels of the screening operators.
This description is particularly useful in the study of free field realizations of $W$-algebras and the center of affine vertex algebras at the critical level.

In the super setting, free field realizations of affine Lie superalgebras have also been extensively studied.
Rasmussen \cite{Rasmussen} developed a general approach to free field realizations and screening currents based on differential operator realizations of finite-dimensional Lie superalgebras.
Explicit realizations of affine currents and screening currents were subsequently obtained by Yang, Zhang and Liu \cite{YZL} for $\mathfrak{gl}(m|n)$, and by Yang, Zhang and Kault \cite{YZK} for the orthosymplectic series.
Wakimoto modules for certain classes of affine Lie superalgebras were constructed by Iohara and Koga \cite{IK}.
More recently, Wakimoto realizations and their screening-kernel descriptions have been employed in the study of affine vertex superalgebras of type $A$ and their associated $W$-superalgebras \cite{AN, AFN}.

The purpose of the present paper is to develop a uniform geometric approach to Wakimoto realizations and screening operators for affine vertex superalgebras associated with basic classical simple Lie superalgebras.
In particular, we establish a screening-kernel description of these vertex superalgebras at generic levels.

Let $\mathfrak{g}$ be a basic classical simple Lie superalgebra over $\C$, equipped with a non-degenerate even supersymmetric invariant bilinear form $\kappa$.
Fix a triangular decomposition
\begin{align*}
\mathfrak{g}=
\mathfrak{n}_{+} \oplus \mathfrak{h} \oplus \mathfrak{n}_{-},
\end{align*}
and let $\Pi$ be the corresponding set of simple roots.
Denote by $V^\kappa(\mathfrak{g})$ the universal affine vertex superalgebra of $\mathfrak{g}$ at level $\kappa$.

We start with a differential representation of $\mathfrak{g}$ arising from the infinitesimal action of the corresponding algebraic supergroup $G$ on the big cell of its flag supervariety (Sec.\ref{sec:Differential operator realization}).
More precisely, by differentiating the $G$-action on the flag supervariety, we obtain a homomorphism \eqref{g action on HU}:
\begin{align*}
U(\mathfrak{g}) \longrightarrow \mathcal{D}_{N_+}\otimes U(\mathfrak{h}),
\end{align*}
where $N_+$ is the unipotent supergroup corresponding to $\mathfrak{n}_+$, and $\mathcal{D}_{N+}$ denotes the algebra of differential operators on $N_+$.

By constructing a chiral analogue of this homomorphism, we obtain our first main result.
\begin{thmA}[Corollary \ref{cor:Wakimoto_general}, Proposition \ref{prop:Wakimoto_inj}]
For every $\kappa$, there exists an injective homomorphism of vertex superalgebras
\begin{align*}
\widehat{\rho}^\kappa \colon V^\kappa(\mathfrak{g}) \rightarrow 
\mathbb{W}^\kappa := M^\mathfrak{g} \otimes \pi^{\kappa-\kappa_c},
\end{align*}
where $M^\mathfrak{g}$ is the tensor vertex superalgebra of $\dim(\mathfrak{n}_+)_{\bar{0}}$-copies of $\beta\gamma$-system and $\dim(\mathfrak{n}_+)_{\bar{1}}$-copies of $bc$-system,
and $\pi^{\kappa-\kappa_c}$ is the Heisenberg vertex algebra of $\mathfrak{h}$ at level $\kappa-\kappa_c$.
\end{thmA}

The embedding $\widehat{\rho}^\kappa$ is called the Wakimoto realization of $V^\kappa(\mathfrak{g})$.
For each $\xi\in\mathfrak{h}^*$,
let $\pi^{\kappa-\kappa_c}_{\xi}$ denote the Heisenberg Fock module of highest weight $\xi$.
Via the homomorphism $\widehat{\rho}^\kappa$, the tensor product
\begin{align*}
\mathbb{W}^\kappa(\xi) := M^\mathfrak{g} \otimes \pi^{\kappa-\kappa_c}_\xi
\end{align*}
acquires the structure of a $V^\kappa(\mathfrak{g})$-module, which we call the Wakimoto module with the highest weight $\xi$.

We next construct screening operators between Wakimoto modules.
The construction is based on the natural action of $N_+$ on itself by multiplication.
The infinitesimal version \eqref{eq:left inverse action} of this action gives rise to a family of differential operators, whose chiral analogues are used to define screening operators.

For each simple root $\alpha_i\in\Pi$, we construct a screening operator \eqref{eq:def_screening}:
\begin{align*}
S_{\alpha_i}\colon
\mathbb{W}^\kappa
\longrightarrow
\mathbb{W}^\kappa(-\alpha_i),
\end{align*}
of parity $p(\alpha_i)$, which supercommutes with the action of the affine Lie superalgebra.
In particular, the image of the Wakimoto realization is contained in the kernel of every screening operator (Theorem \ref{thm:injective_screening}).

Our second main result asserts that the converse inclusion holds at generic levels.

\begin{thmB}[Theorem \ref{thm:screening operators generic}]
For generic $\kappa$,
the image of the Wakimoto realization is given by
the intersection of the kernel of screening operators $S_{\alpha_i}$ for all $\alpha_i \in \Pi$.
In particular, there is an isomorphism of vertex superalgebras
\begin{align*}
V^\kappa(\mathfrak{g})
\simeq
\bigcap_{\alpha_i\in\Pi}
\Ker S_{\alpha_i}.
\end{align*}
\end{thmB}

This result provides a super analogue of the screening-kernel description of ordinary affine vertex algebras.
We emphasize that our construction applies to arbitrary choices of triangular decompositions, including those involving odd isotropic simple roots.

The geometric construction developed in this paper gives a unified interpretation of Wakimoto realizations and their screening operators in terms of the geometry of flag supervarieties.
We expect that it will also be useful in the study of free field realizations of $W$-superalgebras, resolutions by Wakimoto modules, and the representation theory of affine Lie superalgebras.

A closely related development in the supersymmetric (SUSY) setting is due to the second author \cite{Iwane}, who constructed Wakimoto-type realizations of ($N=1$) SUSY affine vertex algebras and their screening operators using the geometry of flag supervarieties.
In his work, the description of the image of the Wakimoto realization as the intersection of the kernels of the screening operators at generic levels was left as an open problem.
We hope that our approach will also shed light on the analogous problem in the SUSY setting.
\smallskip

The paper is organized as follows.
In Section 2, we recall the basic facts concerning affine superschemes, algebraic supergroups and Lie superlgebras.
In Section 3, we study the geometry of flag supervarieties and construct the relevant differential operator realizations.
In Section 4, we construct their chiral analogues and establish Theorem A.
Section 5 is devoted to the construction of screening operators and their intertwining properties.
Finally, in Section 6, we prove Theorem B.
\smallskip

\textit{Acknowledgments}\quad The work of N.G. is supported by JSPS KAKENHI Grant Number JP24K16888 and JP26H01997. The work of T.I. is supported by JSPS KAKENHI Grant Number JP25KJ1393.
The authors acknowledge ChatGPT (OpenAI) for assistance in refining the English exposition of the manuscript and identifying a gap in an earlier version of the proof of Proposition~\ref{prp:conformal vector}.
The authors have independently verified the mathematical arguments and take full responsibility for the content of the paper.



\section{Preliminaries on supergeometry}\label{sec:preliminary}
In this section, we review basic materials on affine superschemes, algebraic supergroups and Lie superlgebras, which are necessary in the subsequent sections. The main reference here is \cite{CCF}, see also \cite{Kostant, Manin, Milne, Varadarajan}. Most of the definitions and results here are contained in \cite{CCF}, but we include proofs for those which \cite{CCF} does not contain a detailed one. Throughout this section the base field is the field of complex numbers $\C$.

\subsection{Superschemes}\label{affsch}
A vector superspace $V$ is a vector space with a $\Z_2$-grading $V=\bigoplus_{\bar{i}\in \Z} V_{\bar{i}}$ where $\Z_2 = \{\bar{0}, \bar{1}\}$. For a homogeneous element $v\in V_{\bar{i}}$, $\overline{v} := \bar{i}$ is called the parity of $v$ and $v$ is called even (resp. odd) if $\bar{v} = \bar{0}$ (resp.\ $\bar{v} = \bar{1}$). 
We denote by $\mathsf{SVec}$ the category of vector superspaces whose morphisms are all the $\C$-linear maps. 
A supercommutative algebra is a commutative algebra object in $\mathsf{SVect}$ whose structure morphisms are all even. Equivalently, it is a vector superspace $A=A_{\bar{0}}\oplus A_{\bar{1}}$ which is a unital associative algebra satisfying $a b=(-1)^{\overline{a}\,\overline{b}}ba$ for $a, b \in A$. We denote by $\mathsf{SAlg}$ the category of supercommutative algebras. The morphisms are $\C$-algebra homomorphisms \emph{preserving $\Z_2$-gradings}. 

A locally ringed superspace is a pair $(X,\mathcal{O}_X)$ of a topological space $X$ endowed with a sheaf $\mathcal{O}_X$ of supercommutative algebras, called the structure sheaf of $X$, such that the salk $\mathcal{O}_{X,x}$ at each point $x$ is a local (supercommutaitve) ring. We often omit $\mathcal{O}_X$ and write $X$ instead of $(X,\mathcal{O}_X)$. 
Given a supercommutative algebra $A$, we may associate a locally ringed superspace $\operatorname{Spec}A$, called the affine superscheme of $A$ in the same way as ususal schemes, that is, the underlying topological space $\operatorname{Spec}A$ is the set of all prime ideals of $A$ equipped with the Zariski topology and the structure sheaf $\mathcal{O}_{\operatorname{Spec}A}$ is defined by the localization of $A$. Hence its stalk $\mathcal{O}_{\Spec A,\mathfrak{p}}$ at $\mathfrak{p}\in \operatorname{Spec}A$ is the localization $A_{\mathfrak{p}}$ of $A$ by the multiplicative set $A\backslash \mathfrak{p}$. 

The superspace $\operatorname{Spec}A$ is also constructed in terms of the usual scheme $\Spec A_{\bar{0}}$ by noticing the following fact: every prime ideal $\mathfrak{p}\in \operatorname{Spec}A$ contains $A_{\bar{1}}$ and thus $\mathfrak{p}=\mathfrak{p}_{\bar{0}}\oplus A_{\bar{1}}$ since odd elements $a\in A_{\bar{1}}$ are nilpotent $a^2=0$.
Hence $\operatorname{Spec}A \rightarrow \operatorname{Spec}A_{\bar{0}}$, $(\mathfrak{p} \mapsto \mathfrak{p}_{\bar{0}})$ is a homeomorphism. 
Under this identification,  $\mathcal{O}_{\operatorname{Spec}A }$ can be defined also by  $\Gamma(U,\mathcal{O}_{\operatorname{Spec}A })= \Gamma(U,\mathcal{O}_{\operatorname{Spec}A_{\bar{0}}})\otimes_{A_{\bar{0}}}A$ for open subsets $U \subset \operatorname{Spec}A$. 

Let $\mathsf{ASSch}$ denote the category of affine superschemes. Then the assignment $\mathsf{SAlg}\rightarrow \mathsf{ASSch}$, $A\mapsto \operatorname{Spec}A$ gives a contravariant equivalence of categories whose inverse is taking the global sections of the structure sheaf $(X,\mathcal{O}_X)\mapsto \Gamma(X,\mathcal{O}_X)$. 
Given $X=\Spec A$, we have the so-called functor of points
\begin{align*}
\mathsf{ASSch}\rightarrow \mathsf{Set},\quad Y \mapsto \Hom_{\mathsf{ASSch}}(Y, X),
\end{align*}
where $\mathsf{Set}$ is the category of sets. Under $\mathsf{ASSch}^\mathrm{op} \simeq \mathsf{SAlg}$, it is nothing but
\begin{align*}
\mathsf{SAlg}\rightarrow \mathsf{Set},\quad B \mapsto X(B) :=\Hom_{\mathsf{SAlg}}(A, B),
\end{align*}
which assigns the $B$-valued points $X(B)$ of $X$. 

Finally, we prepare some terminology: a superscheme is a locally ringed superspace $X$ which admits an open covering $X=\cup_{\lambda\in \Lambda}U_{\lambda}$ by affine superschemes $U_{\lambda}$. In particular, $X$ is called algebraic if $\Lambda$ is a finite set and $A_{\lambda}:=\Gamma(U_\lambda,\mathcal{O}_{U_\lambda})$ is finitely generated for all $\lambda \in \Lambda$. 
We may associate with $X$ a scheme $X^{\operatorname{red}}$, called its reduced (not in the sense of schemes) scheme, defined by replacing $A_{\lambda}=\Gamma(U_\lambda,\mathcal{O}_{U_\lambda})$ with $A_{\lambda}^{\operatorname{red}}=A_{\lambda}/A_{\lambda}A_{\lambda,\bar{1}}$. 
We mean by an algebraic supervariety, an algebraic superscheme $X$ such that $X^{\red}$ is an integral scheme, that is an irreducible algebraic supervariety in the sense of \cite{CCF}.

\subsection{Smoothness}\label{sec:smooth}
Let $(A,\mathfrak{m})$ be a finitely generated local supercommutative algebra with maximal ideal $\mathfrak{m}$. Then the Krull dimension $\Kdim A_{\bar{0}}$ is finite, say $m$.
A system of odd parameters is a sequence $\xi_1, \ldots, \xi_{\ell}$ in $A_{\bar{1}}$ such that 
\begin{align*}
 \Kdim(A_{\bar{0}}/\operatorname{Ann}_{A_{\bar{0}}}(\xi_1\cdots\xi_\ell))=m
\end{align*}
where $\operatorname{Ann}_{A_{\bar{0}}}(\xi_1\cdots\xi_\ell) = \{ a \in A_{\bar{0}} \mid a\cdot\xi_1\cdots\xi_\ell = 0\}$.
Let $n$ be the maximal length of such systems. Then the Krull superdimension of $A$ is defined as
\begin{align*}
\operatorname{Kdim} A = m \mid n.
\end{align*}
By \cite[Lemma 5.1]{MZ20} we have $\Kdim A \leq \operatorname{sdim}_\C (\mathfrak{m}/\mathfrak{m}^2)$ and we say $(A, \mathfrak{m})$ regular if the equality holds. 
Let $\C[x_1,\ldots,x_m,\xi_1,\ldots,\xi_n]$ denote the superpolynomial ring generated by even $x_i$ and odd $\xi_j$. Since this algebra is the coordinate ring of the affine superspace $\mathbb{A}^{m \mid n}$, we denote it also by $\C[\mathbb{A}^{m \mid n}]$. 
Let $\C[\![\mathbb{A}^{m \mid n}]\!]$ denote the completion $\underset{\leftarrow}{\operatorname{lim}}\C[\mathbb{A}^{m|n}]/\mathfrak{m}_0^n$ with respect to $\mathfrak{m}_0= (x_1, \ldots, x_m,\xi_1,\ldots,\xi_n)$.
\begin{lemma}[{\cite[Theorem 5.5 and Corollary 5.7]{MZ20}}]\label{lem:MZ_regular}
Let $(A, \mathfrak{m})$ be a finitely generated (or more generally Noetherian)  local supercommutative algebra with $A/\mathfrak{m} \simeq \C$. Then the followings are equivalent:\\
(1) $A$ is regular with $\Kdim A =m \mid n$.\\
(2) $\operatorname{gr}_\mathfrak{m}A=\bigoplus_{n\geq0} \mathfrak{m}^n/\mathfrak{m}^{n+1}$ is isomorphic to $\C[\mathbb{A}^{m \mid n}]$ as algebras.\\
(3) $\widehat{A}=\underset{\leftarrow}{\mathrm{lim}}A/\mathfrak{m}^n$ is isomorphic to $\C[\![\mathbb{A}^{m \mid n}]\!]$ as topological algebras.
\end{lemma}

In general, a finitely generated supercommutative algebra $A$ is called regular if $A_{\mathfrak{p}}$ is regular for all $\mathfrak{p}\in\operatorname{Spec} A$.
Accordingly, an algebraic supervariety $X$ is called smooth (or non-singular) of superdimension $\operatorname{sdim}X = m\mid n$ if it admits an open covering $X=\cup_\lambda U_\lambda$ by affine superschemes $U_\lambda=\Spec A_\lambda$ such that each $A_\lambda$ is regular of $\Kdim A_\lambda = m\mid n$.
We note that the smoothness of algebraic supervarieties is also introduced in \cite{Fioresi} which uses the property in Lemma \ref{lem:MZ_regular} (3). Hence Lemma \ref{lem:MZ_regular} says that two definition are equivalent. 

Although we will not use, we record the Jacobi's criterion for regularity at a closed point of a closed  subvariety $X\subset\mathbb{A}^{m|n}$: let $$\C[X]=\C[\mathbb{A}^{m|n}]/(f_1,\ldots, f_r,\varphi_1,\ldots,\varphi_s)$$
with even $f_{i}$ and odd $\varphi_j$. By Hilbert Nullstellensatz, the closed points of $X$ are  $(x_1-p_1,\ldots, x_m-p_m,\xi_1,\cdots, \xi_n)$ for some $p=(p_1,\ldots,p_m)\in \C^m$ satisfying $f_i(p)=\varphi_j(p)=0$ for all $i,j$. Then by \cite[Lemma 3.5]{Fioresi}, we have
\begin{align*}
m|n - \operatorname{sdim} X=\operatorname{srk}\frac{\partial (f,\varphi)}{\partial (x,\xi)}(p)
\end{align*}
where
\begin{align*}
\operatorname{srk}\frac{\partial (f,\varphi)}{\partial (x,\xi)}(p):=
\left.
\operatorname{rk}\left(
\begin{array}{ccc}
\frac{\partial{f_1}}{\partial{x_j}}(p) & \cdots & \frac{\partial{f_1}}{\partial{x_m}}(p) \\
\hdots & & \hdots \\
\frac{\partial{f_r}}{\partial{x_1}}(p) & \cdots & \frac{\partial{f_r}}{\partial{x_m}}(p)
\end{array}
\right)
\right\vert
\operatorname{rk}
\left(
\begin{array}{ccc}
\frac{\partial{\varphi_1}}{\partial{\xi_1}}(p) & \cdots & \frac{\partial{\varphi_1}}{\partial{\xi_n}}(p) \\
\hdots & & \hdots \\
\frac{\partial{\varphi_s}}{\partial{\xi_1}}(p) & \cdots & \frac{\partial{\varphi_s}}{\partial{\xi_n}}(p)
\end{array}
\right).
\end{align*} 

\subsection{K\"{a}hler superdifferentials}\label{Kahler superdifferentials}
Let $A$ be a supercommutative algebra and $M$ be a ($\Z_2$-graded) left $A$-module. 
For $A$-modules $M, N$, a morphism $f$ from $M$ to $N$ is a $A$-homomorphism from $M$ to $N$. We note that kernel and cokernel object for $f$ do not exist in general due to the lack of $\Z_2$-grading for them, but do exist as far as $f$ is parity-homogeneous. All important morphisms appearing later will be parity-homogeneous and thus the usual ring theory will be available. We add non-homogeneous morphisms since it is useful to consider $\Hom_{A}(M,N)$ as a whole.

Let $B$ be a supercommutative $A$-algebra and $M$ a $B$-module. 
An $A$-homomorphism $d\colon B\rightarrow M$ is called an $A$-superderivation if it satisfies the Leibniz rule
\begin{align*}
(ab) = d(a)b+(-1)^{\overline{a}\overline{d}}a\, d(b),\quad (a, b\in B). 
\end{align*}
We denote by $\mathrm{Der}_A(B,M)$ the set of $A$-superderivations $B\rightarrow M$ and, in particular, by $\mathrm{Der}_A(B)$ if $M = B$. 
The tensor product $B\otimes_A B$ is a $B$-algebra by $b'.a\otimes b=b'a\otimes b$. Let $I\subset B\otimes_A B$ denote the kernel of $B$-algebra homomorphism $B\otimes_A B\rightarrow B$, $a \otimes b\mapsto ab$. 
Then the $B$-module $\Omega_{B/A}:=I/I^2$ is calld the set of K\"{a}hler superdifferential forms of $B$ over $A$ and admits an even $A$-superderivation
\begin{align}\label{total differential}
d \colon  B \rightarrow I/I^2,\quad b \mapsto 1\otimes b - b\otimes1.    
\end{align}
By \cite[Lemma 3.6]{MZ20}, $\Omega_{B/A}$ behaves well under base-change and localization as in the non-super setting.
Accordingly, for a morphism $f\colon X\rightarrow Y$ between superschemes, let $\mathcal{I}$ denote the defining ideal sheaf of the image (which is locally closed) of the diagonal $\Delta_{X/Y}\colon X\rightarrow X \times_Y X$. We denote by $\Omega_{X/Y}$ the $\mathcal{O}_X$-module $\Delta_{X/Y}^{-1}(\mathcal{I}/\mathcal{I}^2)$.
Note that if $X=\Spec B$, $Y=\Spec A$ and $f$ is induced by the embedding $A\rightarrow B$, then $I=\Gamma(X\times_Y X,\mathcal{I})$ and $\Omega_{B/A}=\Gamma(X,\Omega_{X/Y})$. The differential \eqref{total differential} induces an even $\C_X$-module homomorphism 
\begin{align}\label{relative differential}
  d=d_{X/Y}\colon \mathcal{O}_X\rightarrow \Omega_{X/Y}  
\end{align}
where $\C_X$ is the $\C$-valued locally constant sheaf over $X$.

\begin{proposition}[{\cite[Theorem 6.3]{MZ20}}]\label{loc free for rel. diff}
Let $X$ be an algebraic superscheme (over $\C$). Then $X$ is regular of $\operatorname{sdim}X=m \mid n$ if and only if $\Omega_{X/\C}$ is a locally free $\mathcal{O}_X$-module of rank $m \mid n$.
\end{proposition}
Then their differentials $dx_1,\ldots,dx_{m+n}$ form a base of a free $\mathcal{O}_X$-module $\Omega_{X/\C}|_U=\Omega_{U/\C}$.

\subsection{Sheaf of differential operators}\label{Sheaf of differential operators}
Let $X$ be a smooth algebraic supervariety over $\C$ of $\operatorname{sdim}=m \mid n$. The $\mathcal{O}_X$-module $\mathscr{T}_X:=\operatorname{\mathcal{H}om}_{\mathcal{O}_X}(\Omega_{X/\C},\mathcal{O}_X)$ is called the tangent sheaf of $X$, which is a locally free $\mathcal{O}_X$-module of rank $m \mid n$ by Proposition \ref{loc free for rel. diff}. Let $\mathcal{E}nd_{\C_X}(\mathcal{O}_X)$ be the sheaf of $\C_X$-endomorphisms of $\mathcal{O}_X$.
Then have an embedding $\mathscr{T}_X\rightarrow \mathcal{E}nd_{\C_X}(\mathcal{O}_X)$ of $\C_X$-modules by
$$\mathcal{O}_X \times \mathscr{T}_X\overset{d\times id}{\longrightarrow}\Omega_{X/\C}\times \mathscr{T}_X\rightarrow \mathcal{O}_X$$
where the last is the canonical pairing. 
By restricting to a sufficiently small affine open subset $U\subset X$ as in the last part of the previous paragraph, $\mathscr{T}_X|_U$ trivialized by the dual base of $\{dx_1,\ldots,dx_{m+n}\}$ which we denote by $\{\partial_{1},\ldots,\partial_{m+n}\}$. Then $\partial_{1},\ldots,\partial_{m}$ are even and $\partial_{m+1},\ldots,\partial_{m+n}$ are odd. They satisfy
\begin{align}\label{prop:local_diff}
    \partial_i x_j = \delta_{i,j},\quad [\partial_i,\partial_j]=0,\quad (1\leq i,j \leq m+n)
\end{align}
where $[\cdot,\cdot]$ denotes the superbracket $[x,y]=xy-(-1)^{\bar{x}\bar{y}}yx$ of $\mathcal{E}nd_{\C_X}(\mathcal{O}_X)$.
Then the sheaf $\mathcal{D}_X$ of differential operators on $X$ is defined as a subsheaf of $\mathcal{E}nd_{\C_X}(\mathcal{O}_X)$ generated by $\mathcal{O}_X$ and $\mathscr{T}_X$. 

\subsection{Jet supershemes}

Let $X$ be as in \S\ref{Sheaf of differential operators}, $\mathfrak{p}\in X$ a closed point, and $(\mathcal{O}_{X,\mathfrak{p}},\mathfrak{m}_\mathfrak{p})$ the local ring at $\mathfrak{p}$.
The vector superspace $T_\mathfrak{p}X:= \mathscr{T}_{X,\mathfrak{p}}/\mathfrak{m}_{X,\mathfrak{p}}\mathscr{T}_{X,\mathfrak{p}}$ is called the tangent space of $X$ at $\mathfrak{p}$.
The embedding $\mathscr{T}_{X,\mathfrak{p}}\hookrightarrow \End_\C(\mathcal{O}_{X,\mathfrak{p}})$ induces an isomorphism $T_\mathfrak{p}X \simeq \mathrm{Der}_\C(\mathcal{O}_{X,\mathfrak{p}},\C)$.
Then the Leibniz rule implies $T_\mathfrak{p}X \simeq \Hom_\C(\mathfrak{m}_{X,\mathfrak{p}}/\mathfrak{m}_{X,\mathfrak{p}}^2, \C)$ 
as vector superspaces by \cite[Proposition 10.6.7]{CCF}.

Let $T X$ denote the superscheme $\operatorname{Spec}(\operatorname{Sym}_{\mathcal{O}_X}\Omega_{X/\C})$.
The natural embedding $\mathcal{O}_X \hookrightarrow \operatorname{Sym}_{\mathcal{O}_X}\Omega_{X/\C}$ induces a projection $\pi_{TX} \colon TX \twoheadrightarrow X$. By Proposition \ref{loc free for rel. diff}, for a sufficiently small affine open subset $U\subset X$, we have $\pi_{TX}^{-1}(U)\simeq U \times \mathbb{A}^{m|n}$ and thus $X$ is a smooth algebraic supervariety over $X$. The fiber at a closed point $\mathfrak{p}$ is 
$\pi_{TX}^{-1}(\mathfrak{p})=\Spec(\operatorname{Sym}_{\C}(\Omega_{X/\C}|_{\mathfrak{p}}))$ which is isomorphic to $T_\mathfrak{p}X$ as affine superschemes by the pairing $\Omega_{X/\C}|_{\mathfrak{p}}\times T_{\mathfrak{p}}X\rightarrow \C$.
Moreover, $\mathscr{T}_X$ is isomorphic to the sheaf of sections of the projection $\pi_{TX} \colon TX \twoheadrightarrow X$.

We note that $TX$ is generalized to the so-called jet superschemes $J_n X$ of $X$.
When $X$ is affine, then $J_n X$ is the object in the category $\mathsf{ASSch}$ of affine superschemes which represents the functor
\begin{align*}
\mathsf{ASSch}\rightarrow \mathsf{Set},\quad \Spec B \mapsto X(B_n),
\end{align*}
where $B_n=B[\epsilon]/(\epsilon^{n+1})$ and $\epsilon$ is an even indeterminate, see \cite{EM} for the representability. For a general superscheme $X$, take an affine covering $X=\cup_{\lambda\in \Lambda}U_\lambda$. Then the family $\{J_nU_\lambda \twoheadrightarrow U_\lambda\}_{\lambda\in \Lambda}$ glues to a superscheme $J_nX$ over $X$, which is the $n$-th jet superscheme of $X$.
In particular, we have $J_0 X = X$ and $J_1 X = TX$.
Since the family of $\C$-algebras $\{B_n=B[\epsilon]/(\epsilon^{n+1})\}_{n\geq0}$ form a projective system $\{\pi_{m,n}: B_m\rightarrow B_n\}_{m\geq n}$, so does the family of jet superschemes $\{\Phi_{m,n}: J_mX\twoheadrightarrow J_nX\}_{m\geq n}$. The projective limit $J_{\infty}X:=\underset{\leftarrow}{\operatorname{lim}}J_mX$ is represented by a superscheme, called the infinite jet superscheme of $X$.

\subsection{Affine supergroups and Lie superalgebras}\label{groups algebras}
Let $\mathsf{Grp}$ be the category of groups. 
An affine supergroup $G$ is an object which represents a functor $\mathsf{ASSch}\rightarrow \mathsf{Grp}$.
By Yoneda's lemma, the structure of groups gives rise to a set of morphisms $\mu \colon G \times G \rightarrow G$, $e \colon \operatorname{Spec}\C \rightarrow G$ and $i \colon G \rightarrow G$ corresponding to the multiplication, the unit and the inverse of $G$, respectively. 
Equivalently, the coordinate ring $\C[G]$ admits homomorphisms $\Delta: \C[G]\rightarrow \C[G]\otimes \C[G]$, $\varepsilon: \C[G]\rightarrow \C$ and $S: \C[G]\rightarrow \C[G]$ making $(\C[G],\Delta,\varepsilon,S)$ a Hopf superalgebra, that is, it satisfies the following commutative diagrams:
\begin{equation}\label{coass}
\xymatrix@W10pt@H12pt@R20pt@C20pt{
\C\otimes\C[G]&\C[G]^{\otimes2}\ar[l]_-{\varepsilon\otimes\operatorname{id}} \ar[r]^-{\operatorname{id}\otimes \varepsilon} &\C[G]\otimes\C \\
\C[G]\ar[u]^-\simeq  & \C[G] \ar[u]^-\Delta\ar[l]^{\operatorname{id}}\ar[r]_{\operatorname{id}}&\C[G] \makebox[0pt][l]{\,,} \ar[u]^-\simeq
}\ 
\xymatrix@W10pt@H12pt@R20pt@C20pt{
\C[G]^{\otimes2} \ar[r]^-{\Delta\otimes \operatorname{id}} & \C[G]^{\otimes 3} \\
 \C[G]\ar[u]^-\Delta \ar[r]^-\Delta & \C[G]^{\otimes2} \makebox[0pt][l]{\,,} \ar[u]^-{\operatorname{id}\otimes \Delta}
 }
\end{equation}
\begin{equation}\label{antipode}
\vcenter{ \xymatrix@W10pt@H12pt@R20pt@C20pt{
\C[G]^{\otimes 2}\ar[d]^-{m}&& \C[G]^{\otimes2}\ar[ll]_-{\operatorname{id}\otimes S}\ar[rr]^-{S\otimes \operatorname{id}}&& \C[G]^{\otimes2}\ar[d]^{m}\\
\C[G]&\C\ar[l]& \C[G]\ar[u]^-\Delta\ar[l]^\varepsilon\ar[r]_\varepsilon&\C\ar[r]&\C[G] \makebox[0pt][l]{\,,}}
}
\end{equation}
where $m \colon \C[G]^{ \otimes2}\rightarrow \C[G]$ is the multiplication. 
In the below, we use the convention of operations of groups instead of using the morphisms $\mu,e,i$, see e.g. \eqref{eq: Adjoint action} below. In particular, $e \in G$ means the image of $\Spec \C$ by $e$, which is the closed point corresponding to the unit of $G$. 
\smallskip

The following result is fundamental:

\begin{lemma}[{\cite[Corollary 4.3]{Fioresi}}]\label{lem: smoothness}
Affine algebraic supergroups are smooth.
\end{lemma}

From now on, let $G$ denote an affine algebraic supergroup. Recall that the total tangent superspace $TG=J_1G$ represents the functor
\begin{align*}
\mathsf{SAlg}\rightarrow \mathsf{Grp},\quad A \rightarrow G(A[\epsilon]/(\epsilon^2)).
\end{align*}
Thus $TG$ itself is an affine algebraic supergroup and the projection $\pi\colon TG\rightarrow G$ is a morphism of algebraic supergroups. The fiber $T_eG:=\pi_{TX}^{-1}(e)$, which is the tangent superspace of $G$ at $e$, represents the  functor
\begin{align*}
\mathsf{SAlg}\rightarrow \mathsf{Grp},\quad A\mapsto \Ker\left(TG(A)\rightarrow G(A)\right).
\end{align*}
and thus is an affine algebraic supergroup. This is nothing but the additive structure on the affine superspace $T_eG\simeq \Hom_\C(\Omega_{G/\C},\C)$ 
viewed as a vector superspace. We will equip $T_eG$ with a Lie superalgebra structure induced by the Adjoint action 
\begin{align}\label{eq: Adjoint action}
    G\times T_eG\rightarrow T_eG,\quad (g,X)\mapsto \operatorname{Ad}_gX:=gXg^{-1}.
\end{align}
Since our purpose is to make it consistent with the usual Lie superalgebras realized by matrices, we start with the case of the general linear supergroups.

For an object $A$ in $\mathsf{SAlg}$, let $A^{m|n} = A v_1 \oplus A v_2 \oplus \cdots \oplus A v_{m+n}$ be a free left $A$-module generated by $v_j$ even for $j=1, \ldots, m$ and odd for $j=m+1, \ldots, m+n$.
Let $\End_A A^{m|n}$ denote the set of endmorphisms of $A^{m|n}$ as a left $A$-module which preserves the $\Z_2$-grading. 
Then each element $P$ in $\End_A A^{m|n}$ is expressed by $P =(a_{i, j})$ if $P v_j = \sum_{i=1}^{m+n}a_{i, j}v_i$ and thus by a block matrix 
\begin{align}\label{matrix shape}
P = \left(
\begin{array}{cc}
P_{00} & P_{01}\\
P_{10} & P_{11}
\end{array}
\right),\quad
P_{st} = (a_{i, j})_{i \in \mathscr{I}_{\bar{s}}, j\in \mathscr{I}_{\bar{t}}},
\end{align}
where $\mathscr{I}_{\bar{0}} = \{1, \ldots, m\}$, $\mathscr{I}_{\bar{1}} = \{m+1, \ldots, m+n\}$. 
Note that the entries of $P_{0,0}$ and $P_{1,1}$ (resp.\ $P_{0,1}$ and $P_{1,0}$) are elements in $A_{\bar{0}}$ (resp.\ $A_{\bar{1}}$). 
Then for $P = (a_{i, j})$, $Q=(b_{i, j})$, we have
\begin{align*}
(P \cdot Q) v_j = \sum_{k=1}^{m+n}P b_{k, j}v_k = \sum_{k=1}^{m+n}b_{k, j} P v_k = \sum_{i, k=1}^{m+n}b_{k, j}a_{i, k}v_i
\end{align*}
and thus
\begin{align}\label{eq:matrix-product}
(a_{i , j}) \cdot (b_{i, j}) = \left( \sum_{k=1}^{m+n}b_{k, j}a_{i, k} \right) = \left( \sum_{k=1}^{m+n}(-1)^{\overline{a}_{i,k}\,\overline{b}_{k,j}}a_{i, k}b_{k, j} \right).
\end{align}
The assignment $A\mapsto \End_AA^{m|n}$ defines a functor $\mathsf{SAlg}$ to the category of all the $\C$-superalgebras. It is represented by the affine superscheme  $\End_{m|n}$ defined by 
$$\C[\End_{m|n}]=\C[x_{i,j}\mid 1\leq i,j\leq m+n]$$
where $x_{i, j}$ are indeterminates even for $1 \leq i, j \leq m$ or $m+1 \leq i, j \leq m+n$ and odd otherwise.
It has a coproduct $\Delta$ induced by \eqref{eq:matrix-product} and the counit $\varepsilon$ corresponding to the identity in $\End_AA^{m|n}$ satisfying \eqref{coass}. Namely, they are 
\begin{align}\label{eq:coproduct of GL}
\Delta(x_{i,j}) = \sum_{k=1}^{m+n} (-1)^{\overline{x}_{i,k}\,\overline{x}_{k,j}} x_{i,k} \otimes x_{k, j},\quad \varepsilon(x_{i,j})=\delta_{i,j}.
\end{align}
The (bi)algebra $\C[\End_{m|n}]$ does not admit the antipode which refletcs the fact that elements in $\End_AA^{m|n}$ do not admit their inverse in general. But we restrict the elements to invertible ones, we obtain a functor
$$\mathsf{SAlg}\rightarrow \mathsf{Grp},\quad A\mapsto \{ P \in \End_A A^{m|n} \mid P\ \mathrm{is}\ \mathrm{invertible}\}$$
which is represented by an open subsupescheme $\operatorname{GL}_{m|n}$, called the general linear supergroup, of $\End_{m|n}$ defined by 
\begin{align}\label{functions over GL}
\C[\operatorname{GL}_{m|n}] = \C[\End_{m|n}][d_1, d_2]/((\operatorname{det}P_0) d_1 -1, (\operatorname{det}P_1) d_2 -1)
\end{align}
where $P_1 = (x_{i, j})_{i, j=1}^m$ and $P_2 = (x_{i,j})_{i, j=m+1}^{m+n}$. We note that since the entries in $P_{0,1}$ and $P_{1,0}$ in \eqref{matrix shape} are odd, $P$ is invertible if and only if $P_{0,0}$ and $P_{1,1}$ are invertible. 
We prefer the convention \eqref{eq:coproduct of GL} for $GL_{m|n}$ which might not be standard in the literature, see \S \ref{sec:remarks_on_coproducts} below for the reason. 

It follows from the definition that under the expression \eqref{matrix shape}, the $A$-valued points $T_e\operatorname{GL}_{m|n}(A)$ consists of elements of the forms
\begin{align}\label{eq:LieGL_elements}
 \left(
\begin{array}{cc}
I_m + \epsilon\, u_{0,0} & \epsilon\, u_{0,1}\\
\epsilon\,u_{1,0} & I_n + \epsilon\, u_{1,1}
\end{array}
\right),
\end{align}
where $I_n$ is an $n \times n$ identity matrix. 
Thus we have $T_e\operatorname{GL}_{m|n}\simeq \End_{m|n}$ as superschemes and the group structure is the entry-wise addition for each $u_{i,j}$, i.e. $x_{i,j}\mapsto x_{i, j}\otimes1 + 1\otimes x_{i,j}$ for the coordinate ring.

Now, we consider the Adojoint action \eqref{eq: Adjoint action}. To see it more concretely, let us write the element in \eqref{eq:LieGL_elements} as $\mathrm{e}^{\epsilon u }$ ($u\in \End_AA^{m|n}$). Then the Adjoint action for $A$-valued points $GL_{m|n}(A)\times \End_{m|n}(A)\rightarrow \End_{m|n}(A)$ is 
$$(g,\mathrm{e}^{\epsilon u})\mapsto g \mathrm{e}^{\epsilon u} g^{-1}=\mathrm{e}^{\epsilon (g u g^{-1})}.$$
It induces a map
\begin{align}\label{valued Lie bracket}
[\cdot,\cdot]_A\colon \End_{m|n}(A)\times \End_{m|n}(A)\mapsto \End_{m|n}(A),\quad (u,v)\mapsto [u,v]    
\end{align}
defined by 
\begin{align*}
\mathrm{e}^{\epsilon' u}\mathrm{e}^{\epsilon v}\mathrm{e}^{-\epsilon' u}
= \mathrm{e}^{\epsilon(v+\epsilon' [u, v])}.
\end{align*}
Here we have used two even indeterminates $\epsilon$, $\epsilon'$ for two $\End_{m|n}(A)$ respectively and the calculation is done on $\End_{\widetilde{A}}\widetilde{A}^{m|n}$ with $\widetilde{A}=A[\epsilon,\epsilon']/(\epsilon^2,\epsilon'^2)$.
As in the non-super case, it is straightforward to check that the map \eqref{valued Lie bracket} defines a Lie algebra structure on $\End_{m|n}(A)$. Explicitly, it is given by 
\begin{align*}
    [aE_{i,j},bE_{k,l}]_A=ba\delta_{j,k}E_{i,l}-ab\delta_{l,i}E_{k,j}
\end{align*}
where $E_{i,j}$ denotes the $(i,j)$ fundamental matrix of size $m+n$. 
Recall that the affine superscheme $\End_{m|n}$ can be also seen as a vector superspace over $\C$. It is nothing but the set of matrices \eqref{matrix shape} with entries in $\C$, that is $\mathfrak{gl}_{m|n}(\simeq \C^{m^2+n^2|2nm}$).
By using $\End_AA^{m|n}=(A\otimes_\C\mathfrak{gl}_{m|n})_{\bar{0}}$, we may introduce a $\C$-bilinear map
$$[\cdot,\cdot]\colon \mathfrak{gl}_{m|n}\times \mathfrak{gl}_{m|n}\rightarrow \mathfrak{gl}_{m|n}$$
by the formula
$$[a\otimes X,b\otimes Y]_A=ba\otimes [X,Y],\quad (a,b\in A,\ X,Y\in \mathfrak{gl}_{m|n}).$$
It is straightforward to see that $[\cdot,\cdot]$ is a Lie superbracket and coincides with the usual one $[E_{i,j},E_{k,l}]=\delta_{j,k}E_{i,l}-(-1)^{\bar{E}_{i,j}\bar{E}_{k,l}}\delta_{l,i}E_{k,j}$ as desired.

Note that the above construction applies for closed subgroupschemes of $\operatorname{GL}_{m|n}$.
\begin{proposition}[{\cite[Theorem 11.7.9]{CCF}}]\label{lem:G_to_GL}
Let $G$ be an affine algebraic supergroup. Then there exists a closed embedding $G \hookrightarrow \operatorname{GL}_{m|n}$ for suitable $m, n$.
\end{proposition}
For clarification, let $\Lie(G)$ denote the Lie superalgebra defined over $T_eG$, which is induced from that of $GL_{m|n}$.
For our purpose, the existence of affine algebraic supergroups $G$ whose Lie superalgebras $T_eG$ are in the list below is important:
\begin{enumerate}
    \item $\gl_{m|n}$, $\slf_{m|n}$, $\mathfrak{psl}_{n|n}$;
    \item $\mathfrak{osp}_{m|2n}$;
    \item $F(4)$, $G(3)$;
    \item $D(2,1;\alpha)$, ($\alpha\in \C$),
\end{enumerate}
see \S \ref{sec:finitewakimoto} for more details.
This problem has been solved by R. Fioresi and F. Gavarini \cite{FG} for (1), (2) and (3) (over $\Z$) and by F. Gavarini \cite{Gav} for (4) (over $\Z[\alpha]$) in the spirit of Chevalley's construction of algebraic groups over arbitrary fields whose Lie algebras are simple.
Therefore, we always have a closed subgroupscheme $G\subset GL_{m|n}$ for some $m,n$ whose Lie superalgebras $T_eG\subset \gl_{m|n}$ are listed in (1)--(4). 

\subsection{Some coordinate rings}
For reader's convenience, we include the description of coordinate rings in the case (1) and (2) of the previous subsection, \cite{Boseck}.

(i) $\mathrm{SL}_{m|n}$: 
$$\C[\mathrm{SL}_{m|n}]=\C[\mathrm{GL}_{m|n}]/(\mathrm{Ber}_{m|n}-1),\quad \operatorname{Ber}_{m|n}=\frac{\operatorname{det}(P_{0,0}-P_{0,1}P_{0,0}^{-1}P_{1,0})}{\operatorname{det}(P_{1,1})}$$
where $P_{i,j}$ denotes the matrix in \eqref{matrix shape} with $a_{i,j}$'s replaced by $x_{i,j}$'s. Then 
$$\Lie(\mathrm{SL}_{m|n})=\mathfrak{sl}_{m|n}:=\{X\in\gl_{m|n}\mid \mathrm{str}X(=\mathrm{tr}X_{0,0}-\mathrm{tr}X_{1,1})=0\}.$$
    
(ii) $\mathrm{PSL}_{n|n}$:
$$\C[\mathrm{PSL}_{n|n}]=\C[\mathrm{SL}_{n|n}]^{\C^\times}$$
where the action of $\C^\times(=\C\backslash\{0\}$) is given by 
$$z.x_{i,j}=zx_{i,j},\quad z.d_i=z^{-n}d_i,\quad (z\in \C^\times),$$
where $d_i$ is the element in \eqref{functions over GL}. Then 
$$\Lie(\mathrm{PSL}_{n,n})=\mathfrak{psl}_{n|n}:=\mathfrak{sl}_{n|n}/\C I_{n|n}.$$
Here $I_{n|n}$ is the identity matrix in $\gl_{n|n}$.

(iii) $\mathrm{OSp}_{m|2n}$:
$$\C[\mathrm{OSp}_{m|2n}]=\C[\mathrm{GL}_{m|2n}]/\mathcal{I}^{\mathrm{Osp}}_{m|2m}$$
    where $\mathcal{I}^{\mathrm{Osp}}_{m|2m}$ denotes the ideal generated by the entries of
    $${}^{st}P\mathbf{B}_{m|2n}P-\mathbf{B}_{m|2n}$$
    with
    \begin{align*}
    {}^{st}P=
    \left(
    \begin{array}{cc}
    {}^tP_{0,0}&-{}^tP_{1,0}\\
    {}^tP_{0,1}& {}^tP_{1,1}
    \end{array}\right),\quad 
\mathbf{B}_{m|2n} = \left(
\begin{array}{c|cc}
I_{m} & 0&0\\ \hline
0&0 & -I_{n}\\
0&I_n&0
\end{array}
\right).
\end{align*}
Here ${}^tX$ denotes the usual transpose of the matrix. Then we have 
$$\Lie(\mathrm{OSp}_{m|2n})=\mathfrak{osp}_{m|2n}:=\{X\in \mathfrak{gl}_{m|2n}\mid {}^{st}X\mathbf{B}_{m|2n}+\mathbf{B}_{m|2n}X=0\}$$
We note that as a topological space, $\mathrm{OSp}_{m|2n}$ is homeomorphic to $\mathrm{O}_m\times \mathrm{Sp}_{2n}$ and thus has two connected components. To take the identity component $\mathrm{SO}_m\times \mathrm{Sp}_{2n}$, we use the subgroupscheme $\mathrm{SOSp}_{m|2m}$ defined by 
$$\C[\mathrm{SOSp}_{m|2n}]=\C[\mathrm{OSp}_{m|2n}]/(\mathrm{Ber}_{m|2n}),$$
which also has $\Lie(\mathrm{SOSp}_{n|2m})=\mathfrak{osp}_{m|2n}$.

\subsection{Invariant vector fields over algebraic supergroups}
Let $G$ be an affine algebraic supergroup and thus $(\C[G],\Delta,\varepsilon,S)$ is a Hopf superalgebra. 
Recall that the global sections $\Gamma(G, \mathscr{T}_G)$ of the tangent sheaf $\mathscr{T}_G$ is identified with 
\begin{align}\label{global dervation}
\operatorname{Der}_\C(\C[G])
= \left\{
\xi \in \End_\C \C[G]
\,\middle|\,\xi\ \text{satisifes the property (P1)}
\right\},
\end{align}
where
\begin{itemize}
    \item [(P1)] $
\xi (f g) = \xi(f) g + (-1)^{\overline{\xi}\,\overline{f}}f\, \xi(g)$ for all $ f, g \in \C[G]$.
\end{itemize}
Note that  $\End_\C \C[G]$ is a Lie superalgebra by $[\xi, \eta] = \xi \eta-(-1)^{\overline{\xi}\,\overline{\eta}}\eta \xi$.
Then $\Gamma(G, \mathscr{T}_G)$ is a Lie subalgebra. Moreover,  $\Gamma(G, \mathscr{T}_G)$ has two Lie subalgebras $\operatorname{Vect}^L_G$ and  $\operatorname{Vect}^R_G$ consisting of left and right invariant ones in the sense that
\begin{align*}
\Delta \circ \xi = (\operatorname{id} \otimes \xi) \circ \Delta,\quad
\Delta \circ \xi = (\xi \otimes \operatorname{id}) \circ \Delta,
\end{align*}
respectively.
Since $G$ is affine, the superderivations $T_e G = \operatorname{Der}_\C(\mathcal{O}_{G, e}, \C)$ are determined uniquely by their values for $\C[G]$ due to Leibniz rule and thus
\begin{align}\label{local dervation}
&T_e G =\left\{
d \in \Hom_\C (\C[G], \C)
\,\middle|\, d\ \text{satisfies the property (P2)}
\right\},
\end{align}
where 
\begin{itemize}
    \item [(P2)] $
d (f g) = d(f) \varepsilon(g) + (-1)^{\overline{d}\,\overline{f}}\varepsilon(f)d(g)$ for all $f,g \in \C[G]$.
\end{itemize}
Under the identifications \eqref{global dervation} and \eqref{local dervation}, the evaluation $\operatorname{ev}_e \colon \Gamma(G, \mathscr{T}_G) \rightarrow T_e G$ is identified with $\xi \mapsto \varepsilon \circ \xi$. Let $\ev_e^L$ and $\ev_e^R$ denote the restriction of $\operatorname{ev}_e$ to the subspaces $\Vect_G^L$ and $\Vect_G^R$, respectively. 
The following is obtained in the proof of \cite[Theorem 11.6.3]{CCF}:

\begin{lemma}\label{lem:extension}
The maps
\begin{align*}
&\iota_L \colon T_e G \rightarrow \operatorname{Vect}^L_G,\quad
d \mapsto d^L := \left(\operatorname{id} \otimes d\right)\circ \Delta,\\
&\iota_R \colon T_e G \rightarrow \operatorname{Vect}^R_G,\quad
d \mapsto d^R := \left( d \otimes \operatorname{id}\right)\circ \Delta
\end{align*}
are isomorphisms of superspaces whose inverses are 
$\ev_e^L$ and $\ev_e^R$, respectively.
\end{lemma}

\begin{lemma}\label{lem:liealg}
Let $\iota=\iota_R\circ\iota_L^{-1}\colon \operatorname{Vect}^L_G \rightarrow \operatorname{Vect}^R_G$. Then $\iota([\xi, \eta])=-[\iota(\xi),\iota(\eta)]$ for all $\xi, \eta \in \operatorname{Vect}^L_G$.

\begin{proof}
Recall that the antipode $S\in \End_\C(\C[G])$ is even and satisfies $S^2=\operatorname{id}$ and $\varepsilon \circ S=\varepsilon$ since $S$ and $\varepsilon$ corresponds to the inverse and the unit for $A$-valued points $G(A)$, respectively. By \cite[Theorem III. 3.4.]{Kassel}, we have
\begin{align}
\label{antialg}&S(fg)=(-1)^{\bar{f}\bar{g}}S(g)S(f),\\
\label{opS}&\Delta \circ S=(S\otimes S)\circ \sigma\circ \Delta= \sigma\circ(S\otimes S)\circ\Delta,
\end{align}
where $\sigma \colon \C[G]^{\otimes 2}\rightarrow \C[G]^{\otimes 2}$ denotes the permutation $f\otimes g\mapsto (-1)^{\overline{f}\,\overline{g}}g\otimes f$. 
Then \eqref{antialg} implies that the Adjoint by $S$ preserves the superderivations:
$$S_*\colon \Der_\C(\C[G])\rightarrow \Der_\C(\C[G]),\quad \xi\mapsto S\circ \xi \circ S.$$
The following calculations showsthat $S_*$ sends $\Vect^L_G$ to $\Vect^R_G$ and gives an isomorphism of Lie superalgebras: 
\begin{eqnarray*}
\Delta(S_*(\xi)f)&=&\Delta\circ (S\circ \xi\circ S)(f)\\
&=&(S\otimes S)\circ \sigma\circ \Delta \circ \xi\circ S(f)\\
&=&(S\otimes S)\circ \sigma\circ (\operatorname{id}\otimes \xi)\circ\Delta\circ S(f)\\
&=&(S\otimes S)\circ \sigma\circ (\operatorname{id}\otimes \xi)\circ\sigma\circ (S\otimes S)\circ\Delta(f)\\
&=&(S\otimes S)\circ (\xi\otimes\operatorname{id})\circ (S\otimes S)\circ\Delta(f)\\
&=&(S_*(\xi)\otimes\operatorname{id})\circ\Delta(f).
\end{eqnarray*}
\begin{align*}
[S_*(\xi), S_*(\eta)]
&= (S \circ \xi \circ S) \circ (S \circ \eta \circ S) - (-1)^{\overline{\xi}\,\overline{\eta}} (S \circ \eta \circ S) \circ (S \circ \xi \circ S)\\
&=S \circ \xi \circ \eta \circ S - (-1)^{\overline{\xi}\,\overline{\eta}} S \circ \eta \circ \xi \circ S\\
&=S_*([\xi, \eta]).
\end{align*}

Now, the statement is immediate once we show $\iota=-S_*$. 
For this, we use an isomorphism of vector superspaces
\begin{align*}
\Hom_{\C}\left(\operatorname{Vect}^L_G, \operatorname{Vect}^R_G\right) \xrightarrow{\simeq} \End_{\C} T_e G,\quad
F \mapsto \operatorname{ev}_e^R \circ F \circ \left(\operatorname{ev}_e^L\right)^{-1},
\end{align*}
which sends $\iota$ to $\id$. Hence, it suffices to show that $S_*$ maps to $-\operatorname{id}$, i.e.
\begin{align}\label{eq:S*-property}
\mathrm{ev}_e^R \circ S_* \circ \left(\operatorname{ev}_e^L\right)^{-1} = -\operatorname{id}.
\end{align}
Applying the left-hand side to $d \in T_e G$, we obtain $d \circ S$ since
\begin{align*}
\left(\mathrm{ev}_e^R \circ S_* \circ \left(\mathrm{ev}_e^L\right)^{-1}\right)(d)
&= \varepsilon \circ S \circ (\operatorname{id} \otimes d) \circ \Delta \circ S
= \varepsilon \circ (S \otimes d) \circ \Delta \circ S\\
&= \varepsilon \circ (S\otimes d) \circ (S \otimes S) \circ \sigma \circ \Delta
= \varepsilon \circ \left(\operatorname{id} \otimes (d \circ S)\right) \circ \sigma \circ \Delta\\
&= \left(\varepsilon \otimes (d \circ S)\right) \circ \sigma \circ \Delta= \left( (d \circ S)\otimes \varepsilon\right) \circ \Delta\\
&= d \circ S.
\end{align*}
In the last equality, we have used \eqref{coass}.
On the other hand, by \eqref{antipode} we have 
\begin{align}\label{equalzero}
d\left(\sum S(f_1)f_2 \right) = d(\varepsilon(f)) = 0,
\end{align}
where $f\in \C[G]$ and we have used the Sweedler's notation $\Delta(f)=\sum f_{1}\otimes f_{2}$.
Now,  \eqref{eq:S*-property} follows since the left-hand side of \eqref{equalzero} equals to $d\circ S(f)+d(f)$:

\begin{align*}
d\left(\sum S(f_1) \cdot f_2\right)
&= \sum \Bigl(
(d \circ S)(f_1) \varepsilon (f_2) + (-1)^{\overline{d}\ \overline{f}_1} \epsilon(S(f_1)) d(f_2)
\Bigr)\\
&= \sum \Bigl(
(d \circ S)(f_1) \varepsilon (f_2) + d\left(\varepsilon(S(f_1))f_2\right)
\Bigr)\\
&= \left(
(d \circ S) \circ (\operatorname{id} \otimes \varepsilon) \circ \Delta + d \circ \bigl((\varepsilon \circ S)\otimes\operatorname{id}\bigr) \circ \Delta
\right) (f)\\
&= \left(
(d \circ S) \circ (\operatorname{id} \otimes \varepsilon) \circ \Delta + d \circ (\varepsilon \otimes \operatorname{id}) \circ \Delta
\right)(f)\\
&= (d \circ S)(f) + d(f)
\end{align*}
by \eqref{coass} and $\varepsilon\circ S=\varepsilon$. This completes the proof.
\end{proof}
\end{lemma}
Now, recall that $T_eG$ has a Lie superalgebra structure $\Lie(G)$.
\begin{lemma}\label{lem:canonical isom}
The map $\iota_L \colon \operatorname{Lie}(G) \rightarrow \operatorname{Vect}^L_G$ is an isomorphism of Lie superalgebras.
\begin{proof}
By Lemma \ref{lem:extension}, it remains to show that $\iota_L$ is a morphism of Lie superalgebras and by  Lemma \ref{lem:G_to_GL}, it reduces to the case $G = \operatorname{GL}_{m|n}$. By using  \eqref{eq:coproduct of GL}, we obtain $\partial_{x_{i,j}}^L x_{p,q} = ((\operatorname{id} \otimes  \partial_{x_{i,j}}) \circ \Delta )(x_{p, q}) = \delta_{j,q} x_{p,i}$. Then, it follows that 
\begin{align*}
[\partial_{x_{i,j}}^L, \partial_{x_{k,\ell}}^L] x_{p,q}
&= \partial_{x_{i,j}}^L \delta_{\ell,q}x_{p,k} - (-1)^{\overline{x}_{i,j}\,\overline{x}_{k,\ell}}\partial_{x_{k, \ell}}\delta_{j,q}x_{p,i}\\
&= \delta_{j,k}\delta_{\ell,q}x_{p,i}-(-1)^{\overline{x}_{i,j}\,\overline{x}_{k,\ell}}\delta_{j,q}\delta_{i,\ell}x_{p,k}\\
&=[\partial_{x_{i,j}}, \partial_{x_{k,\ell}}]^L x_{p,q}
\end{align*}
and thus $[\partial_{x_{i,j}}^L, \partial_{x_{k,\ell}}^L] = [\partial_{x_{i,j}}, \partial_{x_{k,\ell}}]^L$.
This completes the proof.
\end{proof}
\end{lemma}
Then  Lemma \ref{lem:liealg} implies the following:
\begin{remark}\label{rem:iota_R}
We have an isomorphism of Lie superalgebras
$$\Lie(G)\rightarrow \Vect_G^R,\quad d\mapsto -d^R.$$
\end{remark}

In the proof of Lemma \ref{lem:canonical isom}, we have obtained the formula
\begin{align}\label{eq:left-inv formula}
\partial^L_{x_{i, j}} = \sum_{k=1}^{m+n} x_{k, i}\partial_{x_{k, j}}
\end{align}
for $G = \operatorname{GL}_{m|n}$. To derive \eqref{eq:left-inv formula}, we may use the infinitesimal multiplication technique. For simplicity, we set $A = \C[\operatorname{GL}_{m|n}]\otimes \C[\End_{m|n}]$. 
Let $x_{i, j}$ and $x_{i, j}'$ denote $x_{i,j}\otimes 1$ and $1\otimes x_{i,j}$ , respectively, and $K(x_{i, j})$ the element in $\operatorname{GL}_{m|n}(A)$ defined by $K(x_{i, j}) = (x_{i, j})_{1\leq i, j \leq m+n}$, and $\mathrm{e}^{\epsilon K(x_{i, j}')}$ the element in $\operatorname{Lie}(\operatorname{GL}_{m|n})(A)$ defined by $\mathrm{e}^{\epsilon K(x_{i, j}')} = I_{m|n}+ \epsilon K(x_{i, j}')$. By direct computation, we find 
\begin{align}\label{infinitesimal calculation}
K(x_{i, j})  \mathrm{e}^{\epsilon K(x_{i, j}')} = K\left(x_{i, j}+\epsilon D^L x_{i,j}\right),\quad
D^L = \sum_{i, j=1}^{m+n} x_{i, j}' \partial_{x_{i, j}}^L.
\end{align}
Note that the element $K(x_{i,j})$ is indeed an element in  $GL_{m|n}(\C[GL_{m|n}])$ corresponding to the identity map under the identification 
$$GL_{m|n}(\C[GL_{m|n}])=\Hom_{\mathsf{SAlg}}(\C[GL_{m|n}],\C[GL_{m|n}]).$$
For this reason, $K(x_{i,j})$ is sometimes called the canonical element, which is the same for $K(x_{i,j}')\in \Lie(G)(\C[\End_{m|n}])$.
From \eqref{infinitesimal calculation}, we may recover the superderivation $X^L$ for an arbitrary \emph{parity-homogeneous} element $X=\sum a_{i,j}E_{i,j}\in \Lie(GL_{m|n})$, by specialization 
\begin{align}
 K\left(x_{i, j}+\epsilon \phi X^L x_{i,j}\right)=K(x_{i, j}) \mathrm{e}^{\epsilon K(x_{i, j}')}\mid_{x_{i,j}'\mapsto \phi a_{i,j}}
\end{align}
where $\phi$ is an even (resp.\ odd) indeterminate for even (resp.\ odd) $X$. 
Therefore, we have the same formula for arbitrary affine algebraic supergroups $G$ by embedding it into $GL_{m|n}$ for suitable $(m,n)$ by Proposition \ref{lem:G_to_GL}. Note that the canonical element $K_G$ in $G(\C[G])$ is obtained from $K(x_{i,j})$ by projection $\C[GL_{m|n}]\twoheadrightarrow \C[G]$. For clarification of variable dependence, let us write $K_G=K_G(x_{i,j})$.
Then for $X\in \Lie(G)$, $X^L$ is determined by  
\begin{align*}
K_G(x_i+\epsilon \phi X^L(x_i))=K_G(x_{i,j}) \mathrm{e}^{\epsilon K(x_{i, j}')}\mid_{x_{i,j}'\mapsto \phi a_{i,j}}
\end{align*}
by expressing $X=\sum a_{i,j}E_{i,j}\in \Lie(G)\subset \gl_{m|n}$.
Similarly, $X^R$ is determined by 
\begin{align*}
 K_G(x_{i,j}+ \epsilon\phi X^R x_{i,j})=\mathrm{e}^{\epsilon K(x_{i,j}')} K_G(x_{i,j})\mid_{x_{i,j}'\mapsto \phi a_{i,j}}.
\end{align*}

\begin{proposition}
Let $\C_G$ be the $\C$-valued constant sheaf over $G$. Then the natural embeddings $\mathcal{O}_G \otimes_{\C_G} \operatorname{Vect}^L_G \hookrightarrow \mathscr{T}_G$ and $\mathcal{O}_G \otimes_{\C_G} \operatorname{Vect}^R_G \hookrightarrow \mathscr{T}_G$ are isomorphisms of $\mathcal{O}_G$-modules. In particular, $\mathscr{T}_G$ is free over $\mathcal{O}_G$.
\begin{proof}
We only prove the case $\mathcal{O}_G \otimes_{\C_G} \operatorname{Vect}^L_G$ since the other case $\mathcal{O}_G \otimes_{\C_G} \operatorname{Vect}^R_G$ is proven in the same way. 
Since $\mathscr{T}_G$ is a locally free $\mathcal{O}_G$-module, it suffices to show that the evaluation of $\mathscr{T}_G/(\mathcal{O}_G \otimes_{\C_G} \operatorname{Vect}^L_G)$ at each close point $g\in G$ is zero.
Since the left action of $g$ on $G$ induces an isomorphism $g^* \colon \C[G] \rightarrow \C[G]$ and then $T_eG \simeq T_g G$ by $d \mapsto d \circ g^*$. Therefore, the vector superspace obtained by evaluation of $\mathscr{T}_G/(\mathcal{O}_G \otimes_{\C_G} \operatorname{Vect}^L_G)$ at $g\in G$ is isomorphic to the one at the identity $e\in G$, in which case the assertion holds by Lemma \ref{lem:extension}.
This completes the proof.
\end{proof}
\end{proposition}

\subsection{Remarks on coproducts}\label{sec:remarks_on_coproducts}
There are two natural choices of coproducts for $\C[\operatorname{GL}_{m|n}]$, namely 
$${}_R\Delta\colon x_{i,j}\mapsto  \sum_{k=1}^{m+n} x_{i, k} \otimes x_{k, j},\quad \Delta\colon x_{i,j}\mapsto  \sum_{k=1}^{m+n}(-1)^{\bar{x}_{i,k}\bar{x}_{k,j}}
x_{i, k} \otimes x_{k, j}.$$
In this paper, we choose the second one, which is induced by the product of $\End_AA^{m|n}$ where $A^{m|n}$ is viewed as a left $A$-module, see \S \ref{groups algebras}. The first one ${}_R\Delta$ corresponds to the case when $A^{m|n}$ as a right $A$-module. 
This means that when we treat arbitrary affine algebraic supergroups $G$ and realize them as closed subgroupschemes of some $\operatorname{GL}_{m|n}$ by Proposition \ref{lem:G_to_GL} we have two choices for the realization of coproducts in terms of matrix calculus.
We can treat both cases in a parallel way: in particular we have isomorphisms of vector superspaces \begin{align*}
&{}_R\iota_L \colon T_e G \rightarrow \operatorname{Vect}^L_G,\quad
d \mapsto {}_Rd^L := \left(\operatorname{id} \otimes d\right)\circ {}_R\Delta,\\
&{}_R\iota_R\colon T_e G \rightarrow \operatorname{Vect}^R_G,\quad
d \mapsto {}_Rd^R := \left( d \otimes \operatorname{id}\right)\circ {}_R\Delta,
\end{align*}
which are compared with Lemma \ref{lem:extension}. 
Although the choice $\Delta$ implies that $\iota_{L}$ is an isomorphism of Lie superalgebras (Lemma \ref{lem:canonical isom}), neither of ${}_R\iota_{L}$ and ${}_R\iota_R$ satisfies of this property: 
\begin{proposition}\label{prop:R_extension}
For $d_1, d_2 \in \operatorname{Lie}(G)$, we have
\begin{align*}
[{}_Rd^L_1, {}_Rd^L_2] = (-1)^{\overline{d}_1\,\overline{d}_2}{}_R[d_1, d_2]^L,\quad
[{}_Rd^R_1, {}_Rd^R_2] = - (-1)^{\overline{d}_1\,\overline{d}_2}{}_R[d_1, d_2]^R.
\end{align*}
\begin{proof}
The assertion reduces to the case $G = \operatorname{GL}_{m|n}$, in which case we have
\begin{align*}
{}_R\partial^L_{x_{i, j}} = \sum_{k=1}^{m+n} (-1)^{\overline{x}_{i, j}\,\overline{x}_{k,i}}x_{k, i}\partial_{x_{k, j}},
\end{align*}
see the proof of Lemma \ref{lem:canonical isom}. Now, the first one is immediate and then the second one follows by Lemma \ref{lem:liealg}.
\end{proof}
\end{proposition}

\subsection{Group actions}
Let $G$ be an affine algebraic supergroup. By a left $G$-superscheme (resp. $G$-supervariety) $M$, we mean a superscheme (algebraic supervariety) $M$ equipped with a structure morphism $\eta^L \colon G \times M \rightarrow M$ which make the diagrams
\begin{equation*}
\xymatrix@W10pt@H12pt@R20pt@C30pt{
\operatorname{Spec}\C \times M \ar[r]^-{e \times \operatorname{id}} \ar[rd]^-{\operatorname{pr}_2}&G \times M \ar[d]^-{\eta^L} \\
& M \makebox[0pt][l]{\,,}
}\quad
\xymatrix@W10pt@H12pt@R20pt@C30pt{
G \times G \times M \ar[r]^-{\operatorname{id} \times \eta^L} \ar[d]^-{\mu \times \operatorname{id}} & G \times M \ar[d]^-{\eta^L}\\
G \times M \ar[r]^-{\eta^L} & M \makebox[0pt][l]{\,,}
 }
\end{equation*}
commutative. Here $\operatorname{pr}_i$ denotes the projection to the $i$-th component. If $M$ is affine, $\eta~L$ is equivalent to a comodule map $\Delta_M^L \colon \C[M] \rightarrow \C[G] \otimes \C[M]$ which satisfies
\begin{align*}
(\varepsilon\otimes\operatorname{id}) \circ \Delta_M^L = \operatorname{id},\quad
(\Delta \otimes \operatorname{id}) \circ \Delta_M^L = (\operatorname{id} \otimes \Delta_M^L) \circ \Delta_M^L.
\end{align*}
Similarly, by a right $G$-sueprscheme ($G$-supervariety) $M$ we mean a superscheme (algebraic supervariety) $M$ equipped with $\eta^R \colon M \times G \rightarrow M$ which makes the diagrams
\begin{equation*}
\xymatrix@W10pt@H12pt@R20pt@C30pt{
M \times \operatorname{Spec}\C \ar[r]^-{\operatorname{id} \times e} \ar[rd]^-{\operatorname{pr}_1}&M \times G \ar[d]^-{\eta^R} \\
& M \makebox[0pt][l]{\,,}
}\quad
\xymatrix@W10pt@H12pt@R20pt@C30pt{
M \times G \times G \ar[r]^-{\eta^R \times \operatorname{id}} \ar[d]^-{\operatorname{id} \times \mu} & M \times G \ar[d]^-{\eta^R}\\
M \times G \ar[r]^-{\eta^R} & M \makebox[0pt][l]{\,,}
 }
\end{equation*}
commutative. If $M$ is affine, then $\eta^R$ is equivalent to a  comodule map $\Delta_M^R \colon \C[M] \rightarrow \C[M] \otimes \C[G]$ which satisfies
\begin{align*}
(\operatorname{id}\otimes\varepsilon) \circ \Delta_M^R = \operatorname{id},\quad
(\operatorname{id}\otimes\Delta) \circ \Delta_M^R = (\Delta_M^R \otimes \operatorname{id}) \circ \Delta_M^R.
\end{align*}

Let $M$ be an $G$-supervariety. Applying the first jet $J_1(?)$ to  the morphisms $\eta^L$ and $\eta^R$, we obtain
\begin{align*}
J_1\eta^L \colon TG \times TM \rightarrow TM,\quad
J_1\eta^R \colon TM \times TG \rightarrow TM,
\end{align*}
respectively, where we use $J_1(X_1 \times X_2) \simeq J_1X_1 \times J_1 X_2$ and $J_1X = TX$. Restricting them to the product of the closed subvarieties $T_eG\subset TG$ and $M\subset TM$, whcih is the zero section of $\pi_{TM}\colon TM\twoheadrightarrow M$, we obtain the morphisms 
\begin{align}\label{sections}
d\eta^L \colon T_eG \times M \rightarrow TM,\quad
d\eta^R \colon M \times T_eG \rightarrow TM,
\end{align}
or equivalently, $\C$-linear maps
\begin{align*}
d\eta^L \colon T_eG \rightarrow \operatorname{Vect}_M,\quad
d\eta^R \colon T_eG \rightarrow \operatorname{Vect}_M,
\end{align*}
where $\operatorname{Vect}_M = \Gamma(M, \mathscr{T}_M)$. 
When $M$ is affine, we may express them in terms of the comodule maps
\begin{align*}
&d\eta^L \colon T_e G \rightarrow \operatorname{Vect}_M,\quad
d \mapsto (d\otimes\operatorname{id}) \circ \Delta^L_M,\\
&d\eta^R \colon T_e G \rightarrow \operatorname{Vect}_M,\quad
d \mapsto (\operatorname{id}\otimes d) \circ \Delta^R_M
\end{align*}
under the identification $\operatorname{Vect}_M=\Der_\C(\C[M])$.

\begin{lemma}\label{lem:mor_Vect}
Let $M$ be a $G$-supervariety. Then $d\eta^R$ (resp.\ $d\eta^L$) induces a homomorphism 
$\eta_*^R \colon \operatorname{Vect}_G^L \rightarrow \operatorname{Vect}_M,$
(resp.\ $\eta_*^L \colon \operatorname{Vect}_G^R \rightarrow \operatorname{Vect}_M$)
of Lie superalgebras by the isomorphism $\iota_L$ (resp.\ $\iota_R$).
\begin{proof}
Since the proof for $\eta_*^L$ is exactly similar, we will only show the case $\eta_*^R$. First of all, suppose that $M$ is affine. Then for $d\in T_eG$ we have
\begin{align}\label{eq: 1}
\Delta^R_M \circ d\eta^R(d)=(\operatorname{id}\otimes d^L) \circ \Delta^R_M    
\end{align}
since
\begin{align*}
\Delta^R_M \circ d\eta^R(d)
= \Delta^R_M \circ (\operatorname{id}\otimes d) &\circ \Delta^R_M
= (\operatorname{id}\otimes\operatorname{id}\otimes d) \circ (\Delta^R_M \otimes \operatorname{id}) \circ \Delta^R_M\\
&= (\operatorname{id}\otimes\operatorname{id} \otimes d) \circ ( \operatorname{id} \otimes \Delta) \circ \Delta^R_M
= (\operatorname{id}\otimes d^L) \circ \Delta^R_M.
\end{align*}
Then for $d_1, d_2 \in T_eG$, applying \eqref{eq: 1} twice for $\Delta^R_M \circ (d\eta^R(d_1) \circ d\eta^R(d_2))$ we obtain 
\begin{align}\label{some formula}
    \Delta^R_M \circ [d\eta^R(d_1), d\eta^R(d_2)]=\left(\operatorname{id}\otimes [d_1, d_2]^L \right) \circ \Delta^R_M.
\end{align}
Applying $\operatorname{id}\otimes \varepsilon$ from the left, we conclude 
$[\eta_*^R(d_1^L), \eta_*^R(d_2^L)]=\eta_*^R ([d_1, d_2]^L)$ as desired.
In general $M$, we have a finite affine covering $M=\bigcup_{\lambda \in \Lambda}U_\lambda$ and then obtain maps $\eta_{*\lambda}^R:\operatorname{Vect}_G^L \rightarrow \operatorname{Vect}_{U_\lambda}$ for each $\lambda\in\Lambda$. 
They are homomorphisms of Lie superalgebras since \eqref{sections} is restricted to $U_\lambda \times T_eG\rightarrow TU_\lambda$ and the argument for the affine case is applied here.
Now, we may glue the family of homomorphisms of Lie superalgebras $\eta_{*\lambda}^R$ along the intersections $\eta_{*,\lambda\mu}^R\colon \operatorname{Vect}_G^L \rightarrow \operatorname{Vect}_{U_\lambda\cap U_{\mu}}$ to obtain a homomorphism 
$\eta_*^R\colon \Vect_G^L\rightarrow \Vect_M$.
This completes the proof.
\end{proof}
\end{lemma}
Now, it is immediate that in the setting of Lemma \ref{lem:mor_Vect} above, Lemma \ref{lem:canonical isom} and Remark \ref{rem:iota_R} imply the following.
\begin{corollary}\label{induced infinitesimal action}
The maps $d\eta^R$ and $d\eta^L$ induce homomorphisms of Lie superalgebras
\begin{align*}
    &\eta_{\Lie}^R\colon \Lie(G)\rightarrow \Vect_M,\quad X\mapsto \eta_*^R(X^L),\\
    &\eta_{\Lie}^L\colon \Lie(G)\rightarrow \Vect_M,\quad X\mapsto -\eta_*^L(X^R).
\end{align*}
\end{corollary}
As in the case $M=G$ itself, we may express $\eta_*^R$ and $\eta_*^L$ restricted to affine open subvarieties $U\subset M$ by the infinitesimal technique. 
Suppose $\C[U]=\C[x_i\mid i\in I]/I$ for some ideal $I$ and let $K_U=K_U(x_i)$ denote the canonical element for $U$. Then we have
\begin{align}\label{infinitesimal action formula}
\begin{split}
&K_U(x_i) \cdot \mathrm{e}^{\epsilon \varphi X} = K_U\left(x_i+\epsilon \varphi \eta^R_{\Lie}(X)(x_i)\right),\\
&\mathrm{e}^{-\epsilon \varphi X } \cdot K_U(x_i) = K_U\left(x_i+\epsilon \varphi \eta_{\Lie}^L(X)(x_i)\right).
\end{split}
\end{align}
where $\cdot$ in the left-hand side denotes the left and right actions \eqref{sections} of $T_eG$, respectively.

\section{Finite-dimensional cases}\label{sec:finitecase}

\subsection{Homogeneous superspaces}
Here we quickly review the (super)scheme-theoritic definition of homogeneous superspaces and their basic properties, following \cite{FKT, MZ11}. 
We start with the super \'{E}tale site, the category $\mathsf{SSch}$ of superschemes over $\C$, equipped with a Grothendieck topology.

A morphism $f \colon X \rightarrow Y$ in $\mathsf{SSch}$ is called \'{e}tale if for each point $\mathfrak{p}\in X$ there exist affine open neighborhood $\mathfrak{p}\in U\subset X$ and $f(\mathfrak{p})\in V\subset Y$  such that:
\begin{equation*}
\xymatrix@W10pt@H12pt@R20pt@C30pt{
U \ar@{^{(}-_>}[r] \ar[d]^-{f} & \Spec \left(A\otimes \C[\mathbb{A}^{m|n}]/(f_{1},\ldots,f_{m},\varphi_1, \ldots, \varphi_n)\right) \ar[d]\\
V \ar@{^{(}-_>}[r] & \Spec A \makebox[0pt][l]{\,,}
 }
\end{equation*}
where $f_\alpha$ (resp.\ $\varphi_\beta$) are even (resp.\ odd) satisfying that
$\frac{\partial (f,\varphi)}{\partial (x,\xi)}$ is invertible. 
For a superscheme $X$, let $\operatorname{Cov}(X)_{\operatorname{\text{\'{e}}t}}$ denote the collection of all the families of morphisms $\{f_\lambda\colon U_\lambda\rightarrow X\}_{\lambda\in \Lambda}$ of \'{e}tale morphisms such that $X=\cup_{\lambda\in \Lambda}f_{\lambda}(U_\lambda)$ as topological spaces.
Then $\operatorname{Cov}(\cdot)_{\operatorname{\text{\'{e}}t}}$ satisfies the following axioms of Grothendieck topology:
\begin{enumerate}
\item If $U \rightarrow X$ is an isomorphism, $\{U \rightarrow X\} \in \operatorname{Cov}(X)_{\operatorname{\text{\'{e}}t}}$.
\item If $\{U_i \rightarrow Y\}_{i} \in \operatorname{Cov}(Y)_{\operatorname{\text{\'{e}}t}}$ and $X \rightarrow Y$ is a morphism of superschemes, $\{ U_i \times_Y X \rightarrow X\}_{i} \in \operatorname{Cov}(X)_{\operatorname{\text{\'{e}}t}}$.
\item If $\{U_i \rightarrow X\}_{i} \in \operatorname{Cov}(X)_{\operatorname{\text{\'{e}}t}}$ and $\{U_{i,j} \rightarrow U_i\}_{j} \in \operatorname{Cov}(U_i)_{\operatorname{\text{\'{e}}t}}$, then $\{U_{i,j} \rightarrow U_i \rightarrow X\}_{i, j} \in \operatorname{Cov}(X)_{\operatorname{\text{\'{e}}t}}$.
\end{enumerate}
The pair $(\mathsf{SSch},\operatorname{Cov}(\cdot)_{\operatorname{\text{\'{e}}t}})$ is called the super \'{E}tale site.

Now, let $G$ be an affine algebraic supergroup and $H\subset G$ a closed subgroup.
Then by \cite{FKT, MZ11} the sheafification of the functor
\begin{align*}
\left(\mathsf{SSch}^{\operatorname{op}},\operatorname{Cov}(\cdot)_{\operatorname{\text{\'{e}}t}}\right) \rightarrow  \mathsf{Set},\quad T \mapsto G(T)/H(T),\quad (\text{resp}.\ H(T)\backslash G(T))
\end{align*}
is representated by a smooth superscheme, $G/H$, (resp.\ $H\backslash G$) called a homogeneous superspace. By construction, $G/H$ and $H\backslash G$ are equipped with morphisms 
$$\pi^L\colon G\rightarrow G/H,\quad \pi^R\colon G\rightarrow H\backslash G$$
satisfying the following commutative diagram:
\begin{equation}\label{eq:diag_lift1}
\xymatrix@W10pt@H12pt@R20pt@C30pt{
G \times G \ar[r]^-{\mu} \ar[d]^-{\operatorname{id} \times \pi^L} & G \ar[d]^-{\pi^L} \\
G \times G/H \ar[r]^-{\eta^L} & G/H \makebox[0pt][l]{\,,}
}\quad
\xymatrix@W10pt@H12pt@R20pt@C30pt{
G \times G \ar[r]^-{\mu} \ar[d]^-{\pi^R \times \operatorname{id}} & G \ar[d]^-{\pi^R}\\
H\backslash G \times G \ar[r]^-{\eta^R} & H\backslash G \makebox[0pt][l]{\,,}
 }
\end{equation}
More generally, for a tower of closed subgroups $H_1 \subset H_2 \subset G$, we have natural morphisms $\pi^L_{12} \colon G/H_1 \rightarrow G/H_2$ and $\pi^R_{12}\colon H_1\backslash G \rightarrow H_2\backslash G$ satisfying the commutative diagrams:
\begin{equation}\label{eq:diag_lift2}
\xymatrix@W10pt@H12pt@R20pt@C30pt{
G \times G/H_1 \ar[r]^-{\eta^L_1} \ar[d]^-{\operatorname{id} \times \pi^L_{12}} & G/H_1 \ar[d]^-{\pi^L_{12}} \\
G \times G/H_2 \ar[r]^-{\eta^L_2} & G/H_2 \makebox[0pt][l]{\,,}
}\quad
\xymatrix@W10pt@H12pt@R20pt@C30pt{
H_1\backslash G \times G \ar[r]^-{\eta^R_1} \ar[d]^-{\pi^R_{12} \times \operatorname{id}} & H_1\backslash G \ar[d]^-{\pi^R_{12}}\\
H_2\backslash G \times G \ar[r]^-{\eta^R_2} & H_2\backslash G \makebox[0pt][l]{\,.}
 }
\end{equation}

\subsection{Flag supervarieties}\label{sec:finitewakimoto}
For the rest of this paper, let $G$ be an affine algebraic supergroup such that the Lie superalgebra $\g=\Lie(G)$ at the identity $e$ which is isomorphic to one of a finite dimensional simple Lie algebra over $\C$ or one of the list in \S \ref{groups algebras}, that is, 
\begin{align}\label{eq:list_g}
    \gl_{m|n},\quad \slf_{m|n},\quad \mathfrak{psl}_{n|n},\quad  \mathfrak{osp}_{m|2n},\quad  F(4),\quad G(3),\quad 
D(2,1;\alpha),\quad  (\alpha\in \C).
\end{align}
They are all simple except for $\gl_{m|n}$, $\mathfrak{sl}_{m|m}$, $\mathfrak{psl}_{1|1}$ and exhaust all the basic classical simple Lie superalgebras \cite{Kac}. In the following, we call all of them \emph{basic classical} or \emph{of Type A} (i.e., $\gl_{m|n}$, $\slf_{m|n}$,  $\mathfrak{psl}_{n|n}$), following \cite{Musson}. 
To introduce the flag supervarieties for $G$, let us start with some necessary backgrounds with an emphasis on the difference appearing in the super-setting and some exceptional cases.

Let $\g$ be basic classical or of Type $A$. Then $\g_{\bar{0}}$ is a  reductive Lie algebra and $\g_{\bar{1}}$ is semisimple as a $\g_{\bar{0}}$-module. Hence, by fixing a Cartan subalgebra $\mathfrak{h}_{\bar{0}}\subset \g_{\bar{0}}$, we have a root space decomposition 
\begin{align}\label{root space decomp}
    \g=\mathfrak{h}\oplus \bigoplus_{\alpha\in \Delta}\g_\alpha,\quad \g_{\alpha}=\{x\in \g\mid [h,x]=\alpha(h)x\ \text{for all}\ h\in \g\}
\end{align}
where $\mathfrak{h}$ denotes the centralizer of $\mathfrak{h}_{\bar{0}}$ and $\Delta$ the set of roots, i.e., $\{\alpha\in \mathfrak{h}_{\bar{0}}^*\mid \g_{\alpha}\neq 0\}$. 
We have $\mathfrak{h}=\mathfrak{h}_{\bar{0}}$ except for $\g=\mathfrak{sl}_{1|1}$, $\mathfrak{psl}_{1|1}$, in which case $\mathfrak{h}_{\bar{0}}\subsetneq \mathfrak{h}=\g$. In these two cases, we modify \eqref{root space decomp} as 
\begin{align}\label{root space decomp; sl11}
    \mathfrak{sl}_{1|1}=\mathfrak{h}\oplus \bigoplus_{\alpha\in \{ \pm \}}\mathfrak{sl}_{1|1,\alpha}
\end{align}
with 
$$\mathfrak{h}=\C (E_{1,1}+E_{2,2}),\quad \mathfrak{sl}_{1|1,+}=\C E_{1,2},\quad  \mathfrak{sl}_{1|1,-}=\C E_{2,1}$$
and $\mathfrak{h}=\mathfrak{psl}_{1|1}$ for $\g=\mathfrak{psl}_{1|1}$.
We note that $\mathfrak{psl}_{1|1}$ is abelian and isomorphic to $\C^{0|2}$.
By using a regular element $h$ in $\mathfrak{h}_{\bar{0}}$, which satisfies, by definition, $\{\alpha\in \Delta\mid \operatorname{Re}\alpha(h)=0\}=\varnothing$, we introduce a polarization of $\Delta$
\begin{align}\label{polarization}
    \Delta=\Delta_+\sqcup \Delta_-,\quad \Delta_\pm=\{\alpha\in \Delta\mid \operatorname{Re}\alpha(h)\gtrless 0\}
\end{align}
and then the corresponding triangular decomposition 
\begin{align}\label{triangular decomp}
\g=\mathfrak{n}_+\oplus \mathfrak{h}\oplus \mathfrak{n}_-,\quad \mathfrak{n}_\pm=\bigoplus_{\alpha\in \Delta_{\pm}}\g_{\alpha}.
\end{align}
In the cases $\g=\mathfrak{sl}_{1|1}$, $\mathfrak{psl}_{1|1}$, we call \eqref{root space decomp; sl11} and $\mathfrak{psl}_{1|1}=\mathfrak{h}$ (with $\mathfrak{n}_{\pm}=0$) the (only) triangular decomposition, respectively. 
The subspaces $\mathfrak{n}_{\pm}$ are nilpotent Lie superalgebras and $\mathfrak{b}_{\pm}=\mathfrak{h}\oplus \mathfrak{n}_\pm$ are solvable, called BPS (Borel--Penkov--Serganova) subalgebras. 
By the construction of $G$ in \cite{FG,Gav}, we have unique closed subgroups $H$, (resp.\ $N_\pm, B_\pm$) of $G$ such that $\operatorname{Lie}(H) = \mathfrak{h}$ (resp.\ $\operatorname{Lie}(N_\pm) = \mathfrak{n}_\pm$,  $\operatorname{Lie}(B_\pm) = \mathfrak{b}_\pm$). Then the homogeneous superspace $ B_-\backslash G$ is called a flag supervariety.
We have several remarks in order:
\begin{itemize}
    \item The usual definition of Borel subalgebra as a maximal solvable subalgebra does not work in the sense that the resulting decomposition \eqref{triangular decomp} is not symmetric, see e.g. \cite[\S 3.1]{Musson}.
    \item In general, BPS subalgebras are not conjugate to each other, see Example \ref{exapmle of inequivalent triangular} below. They give rise to inequivalent free field realizations of the corresponding affine vertex superalgebra.
    \item When $\g=\mathfrak{sl}_{2|2}$, $\mathfrak{psl}_{2|2}$, we have multiplicity for some roots, see Example \ref{root multiplicity} below.
\end{itemize}
 
\begin{example}[$\g=\mathfrak{gl}_{1|2}$]\label{exapmle of inequivalent triangular}
\hspace{0mm}\\
\textup{(1)}
\begin{align*}
    \mathfrak{n}_+=\left\{\left(\begin{array}{c|cc}0&*&*\\ \hline 0&0&*\\0&0&0\end{array}\right)\right\},\quad 
     \mathfrak{h}_=\left\{\left(\begin{array}{c|cc}*&0&0\\ \hline 0&*&0\\0&0&*\end{array}\right)\right\},\quad 
      \mathfrak{n}_-=\left\{\left(\begin{array}{c|cc}0&0&0\\ \hline *&0&0\\  *&*&0\end{array}\right)\right\}.
\end{align*}
\textup{(2)}
\begin{align*}
    \mathfrak{n}_+=\left\{\left(\begin{array}{c|cc}0&0&*\\ \hline *&0&*\\0&0&0\end{array}\right)\right\},\quad 
     \mathfrak{h}_=\left\{\left(\begin{array}{c|cc}*&0&0\\ \hline 0&*&0\\0&0&*\end{array}\right)\right\},\quad 
      \mathfrak{n}_-=\left\{\left(\begin{array}{c|cc}0&*&0\\ \hline 0&0&0\\  *&*&0\end{array}\right)\right\}.
\end{align*}
\textup{Here $*$ denotes an arbitrary complex number.}
\end{example}
\begin{example}[$\g=\mathfrak{sl}_{2|2}$, $\mathfrak{psl}_{2|2}$]\label{root multiplicity}\hspace{0mm}\\
\textup{
For $\g=\mathfrak{sl}_{2|2}$, (resp.\ $\mathfrak{psl}_{2|2}$), we set $\mathfrak{h}=\operatorname{span}\{h_1,h_2,h_3\}$ (resp.\ $\operatorname{span}\{h_1,h_2\}$) where
$$h_1=E_{1,1}-E_{2,2},\quad h_2=E_{3,3}-E_{4,4},\quad h_3=\sum_{i=1}^4E_{i,i}.$$
Let $\alpha_i$, ($i=1,2$) be elements of $\mathfrak{h}^*$ defined by 
\begin{align*}
    \alpha_1(h_1)=2,\quad  \alpha_1(h_2)=0,\quad \alpha_2(h_1)=-1,\quad \alpha_2(h_2)=-1
\end{align*}
and $\alpha_1(h_3)=\alpha_2(h_3)=0$ for $\g=\mathfrak{sl}_{2|2}$.
Then $\Delta_{\pm}=\pm \{\alpha_1, \alpha_2, \alpha_1+\alpha_2, \alpha_1+2\alpha_2\}$ and bases for root subspaces $\g_\alpha$ ($\alpha \in \Delta$) are given as follows.}
\begin{align*}
\begin{array}{|c||c|c|c|c|}
\hline
  \alpha&\alpha_1 & \alpha_2 & \alpha_1+\alpha_2 &\alpha_1+2\alpha_2\\ \hline
  \g_{\alpha}& E_{1,2} & E_{2,3}, E_{4,1} & E_{1,3}, E_{4,2} & E_{4,3}\\ \hline 
  \g_{-\alpha}& E_{2,1} & E_{3,2}, E_{1,4} & E_{3,1}, E_{2,4} & E_{3,4}\\ \hline 
\end{array}
\end{align*}
\end{example}
The Lie superalgebra $\g$ admits an even (super)symmetric invarinat bilinear form $\kappa=(\cdot|\cdot)$ except for the case $\g=\mathfrak{sl}_{n|n}$. As in the purely even case, $\kappa$ is restricted to a non-degenerate bilinear form on $\mathfrak{h}$ and satisfies $(\g_{\alpha},\g_\beta)=0$ unless $\alpha+\beta=0$.
For $\g=\gl_{m|n}$, $\mathfrak{osp}_{m|2n}$, we may take $\kappa$ to be the superstrace 
$\kappa_{\mathsf{str}}(x,y)=\operatorname{str}(xy)$. The form $\kappa_{\mathsf{str}}$ is still defined for $\mathfrak{sl}_{n|n}$, but degenerate on $\mathfrak{h}$. If we take $\mathfrak{h}=\operatorname{span}\{E_{i,i}\mid i=1,\ldots,2n\}$, then $I_{n|n}=\sum_{i=1}^{2n}E_{i,i}$ spans the radical. Then $\kappa_{\mathsf{str}}$ induces a non-degenerate bilinear form on $\mathfrak{psl}_{n|n}=\mathfrak{sl}_{n|n}/\C I_{n|n}$.

\subsection{Differential operator realization}\label{sec:Differential operator realization}
Consider the right $G$-action
\begin{align}\label{untwisted ver}
\eta^R_0 \colon  B_-\backslash G\times G \rightarrow B_-\backslash G.
\end{align}
Let $U\subset B_-\backslash G$ be the image of $N_+\subset G$ under $\pi^R\colon G\twoheadrightarrow B_-\backslash G$. It follows from $N_+\times_G B_-=e$ that $\pi$ induces an isomorphism $N_+\overset{\simeq}{\rightarrow}U$ as superschemes, which is open in $B_-\backslash G$.
Therefore, $U$ is smooth and indeed isomorphic to an affine superspace $\mathfrak{n}_+$ since $N_+$ is unipontent \cite{MO}, see also \cite[Corollary 1.6]{N20}. 
Let $\{e_\alpha\mid \alpha\in \Delta_+\}$ denote a basis of $\mathfrak{n}_+$ consisting of root vectors. 
Here $\Delta_+$ counts the multiplicity.
By taking the coordinates of $\{e_\alpha\mid \alpha\in \Delta_+\}$, we obtain $\C[\mathfrak{n}_+]=\C[x_{\alpha}\mid \alpha\in \Delta_+]$ and thus $\C[N_+]\simeq \C[x_{\alpha}\mid \alpha\in \Delta_+]$.
By Corollary \ref{induced infinitesimal action}, $\eta^R_0$ induces a homomorphism of Lie superalgebras $\g\rightarrow \Vect_{B_-\backslash G}$. By composing it with the restriction $\Vect_{B_-\backslash G}\rightarrow \Vect_U\simeq \Vect_{N_+}$, we obtain a map $\g\rightarrow \Vect_{N_+}$ and thus a homomorphism of $\C$-superalgebras 
\begin{align}\label{g action on U}
\rho^R_0 \colon U(\mathfrak{g}) \rightarrow \mathcal{D}(N_+).
\end{align}
Here $\mathcal{D}(N_+)$ is the algebra of differential operators on $N_+$, generated by $\{x_\alpha, \partial_{x_\alpha}\mid \alpha \in \Delta_+\}$ which satisfy the relations
\begin{align*}
[\partial_{x_\alpha}, x_\beta] = \delta_{\alpha, \beta},\quad
[\partial_{x_\alpha}, \partial_{x_\beta}] = [x_\alpha, x_\beta] = 0,\quad (\alpha,\beta \in \Delta_+).
\end{align*}
Let $F_\bullet\mathcal{D}(N_+)$ denote the filtration of $\mathcal{D}(N_+)$ given by the order of differential operators. In particular, we have $F_0\mathcal{D}(N_+)=\C[N_+]$ and a short exact sequence 
\begin{align}\label{tdo}
0\rightarrow \C[N_+]\rightarrow F_1\mathcal{D}(N_+)\rightarrow \Vect_{N_+}\rightarrow 0,    
\end{align}
which canonically splits. Indeed, we have a family of splittings and thus $\g\rightarrow F_1\mathcal{D}(N_+)$ called twisted differential operators parametrized by $\lambda\in \mathfrak{h}^*$.
A universal version of this twisted construction is obtained by using the homogeneous superspace $N_-\backslash G$ intstead of $B_-\backslash G$ in \eqref{untwisted ver}.
We have a natural projection $\pi\colon N_-\backslash G \twoheadrightarrow B_-\backslash G$ by \eqref{eq:diag_lift2} which is a trivial $H$-bundle since $H$ normalizes $N_-$ and $B_-\simeq N_-\times H$ as superschemes.
Then by using the fiber $\pi^{-1}(U)\simeq H\times N_+$ which is an open subscheme of $N_-\backslash G$, we obtain a homomorphism of Lie superalgebras
$\g\rightarrow \Vect_{\pi^{-1}(U)}\simeq \Vect_{H\times N_+}$.
More precisely, as we will see, this factors through $\g\rightarrow \Vect_{N_+}\ltimes (\C[N_+]\otimes_\C \Vect_{H}^L)$. Hence by indentifying $\mathfrak{h}\simeq \Vect_H^L$ by Lemma \ref{lem:canonical isom}, we obtain a homomorphism of $\C$-superalgebras
\begin{align}\label{g action on HU}
\rho^R \colon U(\mathfrak{g}) \rightarrow \mathcal{D}(N_+)\otimes U(\mathfrak{h}).
\end{align}
For $\lambda\in \mathfrak{h}^*$, let $\chi_\lambda\colon U(\mathfrak{h})\rightarrow \C$ denote the corresponding evaluation. The composition $\rho_\lambda^R:= \chi_\lambda\circ \rho^R$ corresponds to another splitting of \eqref{tdo} (see \eqref{eq:tilde_rhoL_formula} below) and gives rise to a family of twisted differential operators. The homomorphism \eqref{g action on U} correspond to the case $\lambda=0$.

The following is a generalization of \cite[\S 7.1.1]{Fre07} in the super-setting.
\begin{proposition}\label{prop:finite_injective}
The homomorphism $\rho^R$ is injective.
\end{proposition}
Before we prove this proposition, we derive a formula for $\rho^R$ by using \eqref{infinitesimal action formula}.
Let $\{e_\alpha \mid \alpha \in \Delta_+\}$ denote a basis of $\mathfrak{n}_+$ as before and fix bases $\{h_i\mid i\in I\}$ and  $\{f_\alpha\mid \alpha\in \Delta_+\}$ of $\mathfrak{h}$ and $\mathfrak{n}_-$, respectively, so that $(e_\alpha|f_\beta)=\delta_{\alpha,\beta}$.
Here $\kappa=(\cdot| \cdot)$ is an even (super)symmetric invariant bilinear form which is non-degenerate on $\mathfrak{n}_+\oplus \mathfrak{n}_-$. For each $\alpha\in \Delta_+$, we set $h_\alpha=[e_\alpha,f_\beta](\in \mathfrak{h})$.

By the closed embeddings $B_+=H\times N_+\subset G\subset GL_{m|n}$, the canonical element $K_{GL_{m|n}}$ of $GL_{m|n}$ induces that of $H$ and $N_+$, which we denote by $K_0$ and $K_{+}$ respectively. Through the isomorphism $\C[N_+]\simeq \C[x_\alpha\mid \alpha \in \Delta_+]$, we express $K_+=K_+(x)$.

Then $\rho^R(e_\alpha)$ ($\alpha \in \Delta_+$) is obtained from 
\begin{align}\label{upper triangular}
K_0K_+(x)\operatorname{e}^{\epsilon \varphi e_\alpha}=K_0K_+\left(x \right)\mid_{x_\beta\mapsto x_\beta +\epsilon \varphi P_{\alpha,\beta}^R(x),\ (\beta\in \Delta_+)}.    
\end{align}
Here $\epsilon$ is an even indeterminate satisfying $\epsilon^2=0$ and $\varphi$ is an indeterminate of parity equal to $e_{\alpha}$.
Then $\rho^{R}(e_\alpha)=\sum_{\beta\in\Delta_+}P_{\alpha,\beta}^R(x)\partial_{x_{\beta}}$ and the explicit form of $P_{\alpha,\beta}^R(x)$ is expressed in terms of the structure constants of $\mathfrak{n}_+$ via the Campbell--Hausdorff formula, see e.g. \cite[Eq 1.7]{N20}. In particular, we have
$$P_{\alpha,\alpha}^R(x)=1,\quad P_{\alpha,\beta}^R(x)=0,\quad (\beta \ngeq\alpha)$$
where $\beta\geq \alpha$ if and only if $\beta-\alpha\in Q_+(=\Z_{\geq0}\Delta_+$).
Similarly, $\rho^R(h_i)$ ($i\in I$) is obtained from
\begin{align}\label{cartan}
K_0K_+(x)\operatorname{e}^{\epsilon \varphi h_i}=K_0\operatorname{e}^{\epsilon\varphi h_i}K_+\left(x \right)\mid_{x_\beta\mapsto x_\beta +\epsilon \varphi P_{i,\beta}^R(x),\ (\beta\in \Delta_+)}.
\end{align}
Note that under the embedding $G\subset GL_{m|n}$, $\mathfrak{h}$ is embedded into a Cartan subalgebra of $\mathfrak{gl}_{m|n}$.
The elements $P_{i,\beta}^R(x)$ in \eqref{cartan} for $\g=\gl_{m|n}$ is exactly $-\beta(h_i)x_\beta$ and so does $P_{i,\beta}^R(x)$ in \eqref{cartan} for general case. Therefore, $\rho^{R}(h_i)=-\sum_{\beta\in\Delta_+}\beta(h_i)x_{\beta}\partial_{x_{\beta}}+h_i$.
Finally, $\rho^R(f_\alpha)$ ($\alpha\in \Delta_+$) is obtained from
\begin{align*}
    \begin{split}
    K_0K_+(x)\operatorname{e}^{\epsilon \varphi f_\alpha}
&=K_0\operatorname{e}^{\epsilon K_+(x) \varphi f_\alpha K_+(x)^{-1}}K_+\left(x \right)\\
&=K_0\operatorname{e}^{\epsilon (K_+(x) \varphi f_\alpha K_+(x)^{-1})_-}\operatorname{e}^{\epsilon (K_+(x) \varphi f_\alpha K_+(x)^{-1})_0}\\
&\hspace{2cm}\operatorname{e}^{\epsilon (K_+(x) \varphi f_\alpha K_+(x)^{-1})_+}K_+\left(x \right)\\
&=\operatorname{e}^{\epsilon (K_0K_+(x) \varphi f_\alpha (K_0K_+(x))^{-1})_-}K_0\operatorname{e}^{\epsilon (K_+(x) \varphi f_\alpha K_+(x)^{-1})_0}\\
&\hspace{2cm}\operatorname{e}^{\epsilon (K_+(x) \varphi f_\alpha K_+(x)^{-1})_+}K_+\left(x \right)\\
&=K_0\operatorname{e}^{\epsilon (K_+(x) \varphi f_\alpha K_+(x)^{-1})_0}\\
&\hspace{2cm}\operatorname{e}^{\epsilon (K_+(x) \varphi f_\alpha K_+(x)^{-1})_+}K_+\left(x \right)\\
\end{split}
\end{align*}
where $(\cdot)_0$ (resp.\ $(\cdot)_\pm$) is the projection onto $\mathfrak{h}$ (resp.\ $\mathfrak{n}_\pm$) via \eqref{triangular decomp}.
By the Campbell--Hausdorff formula, we may express 
$$\operatorname{e}^{\epsilon (K_+(x) \varphi f_\alpha K_+(x)^{-1})_+}K_+\left(x \right)=K_+(x)|_{x_\beta\mapsto x_\beta +\epsilon \varphi P_{-\alpha,\beta}^R(x),\ (\beta\in \Delta_+)}.$$
On the other hand, we have
$$\left(K_+(x) \varphi f_\alpha K_+(x)^{-1}\right)_0=\varphi\sum_{j\in I}h_j\otimes F_{\alpha,j}(x)$$
for some polynomials $F_{\alpha,j}(x)\in \C[N_+]$.
Therefore, $\rho^{R}(f_\alpha)=\sum_{\beta\in\Delta_+}P_{-\alpha,\beta}^R(X)\partial_{x_{\beta}}+\sum_{j\in I}F_{\alpha,j}(x)h_j$.
If $\kappa$ is non-degenerate on $\mathfrak{h}$, then by using the dual basis $\{h^i\mid i\in I\}$ of $\{h_i\mid i\in I\}$, we have 
$$(K_+(x) \varphi f_\alpha K_+(x)^{-1})_0=\sum_{j\in I}h_j\otimes \left(h^i\mid K_+(x) \varphi f_\alpha K_+(x)^{-1}\right)$$
and thus $\varphi F_{\alpha,j}(x)=\left(h^j\mid K_+(x) \varphi f_\alpha K_+(x)^{-1}\right)$.
In general, we have
\begin{align*}
(K_+(x) \varphi f_\alpha K_+(x)^{-1})_0
&=[x_\alpha e_\alpha,\varphi f_\alpha]+\cdots\\
&=\varphi (h_\alpha \otimes x_\alpha +\cdots).
\end{align*}
Here ``$\cdots$" is the term such that the degree of each monomial in $\C[N_+]$ appearing as the coefficients is greater than one.
To summarize, we have obtained  
\begin{align}\label{eq:tilde_rhoL_formula}
\begin{array}{clll}
    \rho^R\colon & U(\g)&\rightarrow & \mathcal{D}(N_+)\otimes U(\mathfrak{h})\\
     &e_\alpha&\mapsto &\partial_{x_\alpha}+\displaystyle{\sum_{\beta>\alpha}}P_{\alpha,\beta}(x)\partial_{x_\beta},\\
     &h_i&\mapsto& -\displaystyle{\sum_{\beta \in \Delta_+}}\beta(h_i)x_\beta\partial_{x_\beta}+h_i,\\
     & f_\alpha&\mapsto& \displaystyle{\sum_{\beta\in \Delta_+}} Q_{\alpha,\beta}(x)\partial_{x_\beta}+
  \underbrace{\displaystyle{\sum_{j\in I}}F_{\alpha,j}(x)h_j}_{= x_\alpha h_\alpha+\cdots}.
\end{array}
\end{align}
We note that the above calculation is essentially based on Gauss decomposition of elements of $A$-valued points $G(A)$ and is carried out by Rasmussen \cite{Rasmussen} in the physics literature. 
\begin{proof}[Proof of Proposition \ref{prop:finite_injective}]
Let $F_\bullet U(\mathfrak{g})$ denote the PBW filtration of $U(\mathfrak{g})$ and $F_\bullet \mathcal{D}(N_+)$ the filtration given by the order of differential operators. 
We introduce a filtration on $\mathcal{D}(N_+)\otimes U(\mathfrak{h})$ by setting
$F_n (\mathcal{D}(N_+)\otimes U(\mathfrak{h}))=\sum_{p+q=n}F_P\mathcal{D}(N_+)\otimes F_qU(\mathfrak{h})$. It follows from \eqref{eq:tilde_rhoL_formula} that $\rho^R$ preserves the filtration, i.e., 
\begin{align*}
\rho^R \colon F_nU(\mathfrak{g}) \rightarrow F_n(\mathcal{D}(N_+) \otimes U(\mathfrak{h}))
\end{align*}
an thus induces a homomorphism between their associated graded 
\begin{align*}
\operatorname{gr}\rho^R \colon \operatorname{Sym}(\mathfrak{g}) \rightarrow \C[T^* N_+] \otimes\operatorname{Sym}(\mathfrak{h}).
\end{align*}
since $\operatorname{gr}_FU(g)\simeq \operatorname{Sym}(\mathfrak{g})$ and 
$$\operatorname{gr}_F(\mathcal{D}(N_+)\otimes U(\mathfrak{h}))\simeq \operatorname{gr}_F(\mathcal{D}(N_+))\otimes \operatorname{gr}_F(U(\mathfrak{h})) \simeq \C[T^*N_+]\otimes \operatorname{Sym}(\mathfrak{h}).$$
Let $y_\alpha$ denote the image of $\partial_{x_{\alpha}}$ in $\C[T^*N_+]$. 
We introduce a partial order on the generating set 
$\{x_\alpha,y_\alpha\mid \alpha\in \Delta_+\}\sqcup \{h_i\mid i\in I\}$ of $\C[T^* N_+] \otimes\operatorname{Sym}(\mathfrak{h})$ by
$$h_i> y_\alpha> y_\beta>x_\beta>x_\alpha,\quad (i\in I,\ \alpha>\beta).$$
We extend this partial order for all the monomials in a lexicographical way and introduce a filtration on $\C[T^* N_+] \otimes\operatorname{Sym}(\mathfrak{h})$. Then by \eqref{eq:tilde_rhoL_formula} we find that the induced homomorphism $\overline{\operatorname{gr}}\rho^R$ maps 
\begin{align*}
e_{\alpha}\mapsto y_\alpha,\quad h_i\mapsto h_i,\quad f_{\alpha}\mapsto x_\alpha h_{\alpha}.
\end{align*}
It is obvious that $\overline{\operatorname{gr}}\rho^R$ is injective and thus so are $\operatorname{gr}\rho^R$ and $\rho^R$.
\end{proof}

Since $U\subset B_-\backslash G$ is isomorphic to $N_+$ as a superscheme, $N_+$ acts on $U$ from the left: $N_+\times U\rightarrow N_+$. By Corollary \ref{induced infinitesimal action}, this induces a homomorphism of $\C$-superalgebras 
\begin{align*}
\rho^L \colon U(\mathfrak{n}_+) \rightarrow \mathcal{D}(N_+),
\end{align*}
which is an analogue of \eqref{g action on U}.
We may calculate $\rho^L$ in a similar way as \eqref{upper triangular} by using \eqref{infinitesimal action formula}. Then we obtain 
\begin{align}\label{eq:left inverse action}
\rho^L(e_\alpha) = -\partial_{x_\alpha} + \sum_{\beta > \alpha} P_{\alpha,\beta}^L(x) \partial_{x_\beta}
\end{align}
for some polynomials $P_{\alpha,\beta}^L(x) \in \C[N_+]$.
Since the left and right action of $N_+$ on $U$ commute, it follows that 
$\operatorname{Im} \rho^R$ and $\operatorname{Im} \rho^L$ inside $\mathcal{D}(N_+)$ commute with each other.
\begin{remark}
\textup{In the purely even case, the right coset $G/B_-$ instead of the left coset $B_-\ \backslash G$ is commonly used.
Since the left action $G \times G/B_-$, $(g,[h])\mapsto [gh]$ gives rise to a right $\g$-module structure on $\C[N_+]$, we usually twist $(g,[h])\mapsto [g^{-1}h]$ to obtain a left $\g$-module on $\C[N_+]$.
The resulting homomorphism ${}^L\rho\colon U(\g)\rightarrow \mathcal{D}(N_+)$ resembles \eqref{eq:left inverse action}. 
The two choices $B_-\backslash G$ and $G/B_-$ are the same since the inverse $i\colon G\rightarrow G$ swaps $B_-\backslash G$ and $G/B_-$. Moreover, $i$ induces an isomorphism $\C[N_+]\simeq \C[N_+]$, namely, the antipode $S$. Then ${}^L\rho$ coincides up to $S$ with $\rho^R$ in \eqref{eq:tilde_rhoL_formula} composed by the projection $U(\mathfrak{h})\twoheadrightarrow U(\mathfrak{h})/\mathfrak{h}U(\mathfrak{h})\simeq \C$.
Actually, this trick holds in general since
$S(fg)=(-1)^{\bar{f}\bar{g}}S(g)S(f)=S(f)S(g)$
by \eqref{antialg}. In this paper, we choose $B_- \backslash G$ since it is more natural and $S$ uses complicated signs in practice.
}
\end{remark}

\subsection{Examples}\label{sec:finite_examples}
We give examples for the case $\g=\mathfrak{sl}_2$, $\gl_{1|1}$, $\mathfrak{osp}_{1|2}$ which play the role of $\mathfrak{sl}_2$ for the general super case.
\begin{example}\hspace{0mm}\\
\textup{
(1) $\g=\mathfrak{sl}_2$ We take a triangular decomposition \eqref{triangular decomp} by
$$\mathfrak{h}=\C h,\quad \mathfrak{n}_+=\C e,\quad \mathfrak{n}_-=\C f $$
with $h=E_{1,1}-E_{2,2}$, $e=e_\alpha=E_{1,2}$, $f=e_{-\alpha}=E_{2,1}$. Here $\alpha\in \mathfrak{h}^*$ is a unique simple root of $\mathfrak{sl}_2$ such that $\alpha(h) =2$. Then $\C[N_+]=\C[x]$ with $x$ even and the canonical element $K_+^{\mathfrak{sl}_2}$ given below. The homomorphisms $\rho^R$ and $\rho^L$ are given by 
\begin{align*}
\begin{array}{cl}
    \rho^R\colon  &e\mapsto \partial_{x},\quad h \mapsto - 2x\partial_x+h,\quad f\mapsto -x^2\partial_x+xh,\\
    &\\
    \rho^L\colon & e \mapsto - \partial_x.
\end{array}
\end{align*}
(2) $\g=\gl_{1|1}$ We take a triangular decomposition by
$$\mathfrak{h}=\operatorname{span}\{h_1,h_2\},\quad \mathfrak{n}_+=\C e,\quad \mathfrak{n}_-=\C f $$
with $h_1=E_{1,1}$, $h_2=E_{2,2}$, $e=e_{\alpha}=E_{1,2}$, $f=e_{-\alpha}=E_{2,1}$.  Here $\alpha\in \mathfrak{h}^*$ is a unique isotropic simple root of $\mathfrak{gl}_{1|1}$ such that $\alpha(h_1)=-\alpha(h_2)=1$.
Then $\C[N_+]=\C[\phi]$ with $\phi$ odd and the canonical element $K_+^{\mathfrak{gl}_{1|1}}$ given below.
The homomorphisms $\rho^R$ and $\rho^L$ are given by 
\begin{align*}
\begin{array}{cl}
    \rho^R\colon  &e \mapsto \partial_{\phi},\\
    &h_1\mapsto - \phi\partial_{\phi}+h_1,\quad h_2 \mapsto \phi\partial_{\phi}+h_2,\\
    &f\mapsto \phi(h_1+h_2),\\
    &\\
    \rho^L\colon & e \mapsto  -\partial_\phi.
\end{array}
\end{align*}
(3) $\g=\mathfrak{osp}_{1|2}$ We take a triangular decomposition by
$$\mathfrak{h}=\C h,\quad \mathfrak{n}_+=\operatorname{span}\{e_{\alpha},e_{2\alpha}\},\quad \mathfrak{n}_-=\operatorname{span}\{f_{\alpha}, f_{2\alpha}\}$$
with $h=E_{2,2}-E_{3,3}$, $e_\alpha = E_{2,1}-E_{1,3}$, $e_{2\alpha} = E_{2,3}$, $f_{\alpha} =e_{-\alpha}= E_{3,1} + E_{1,2}$ and $f_{2\alpha} =e_{-2\alpha}= E_{3,2}$.
Here $\alpha\in \mathfrak{h}^*$ is a unique non-isotropic simple root of $\mathfrak{osp}_{1|2}$ such that $\alpha(h)=1$.
Then $\C[N_+]=\C[x,\phi]$ with $x$ even and $\phi$ odd, and the canonical element $K_+^{\mathfrak{osp}_{1|2}}$ given below.
The homomorphisms $\rho^R$ and $\rho^L$ are given by 
\begin{align*}
\begin{array}{cl}
    \rho^R\colon  &e_{\alpha}\mapsto \partial_\phi - \phi\partial_x,\quad e_{2\alpha}\mapsto \partial_x, \\
    &h\mapsto -\phi\partial_\phi-2x\partial_x+h,\\
    &f_{\alpha}\mapsto x\partial_\phi-\phi x \partial_x+\phi h,\quad f_{2\alpha}\mapsto -x^2\partial_x-x\phi\partial_\phi+x h,\\
    &\\
    \rho^L\colon & e_\alpha \mapsto -(\partial_\phi+\phi\partial_x),\quad e_{2\alpha}\mapsto -\partial_x.
\end{array}
\end{align*}
}
\begin{align*}
K_+^{\mathfrak{sl}_2} =
    \left(
\begin{array}{cc}
1 & x \\
0 & 1
\end{array}
\right),\quad 
K_+^{\mathfrak{gl}_{1|1}} =
    \left(
\begin{array}{cc}
1 & \phi \\
0 & 1
\end{array}
\right),\quad 
K_+^{\mathfrak{osp}_{1|2}} = \left(
\begin{array}{ccc}
1 & 0 & -\phi \\
\phi & 1 & x \\
0 & 0 & 1
\end{array}
\right)
\end{align*}
\end{example}

The next example shows the difference of realizations for different BPS subalgebras for $\gl_{1|2}$, see also Example \ref{exapmle of inequivalent triangular}.
\begin{example}
\hspace{0mm}\\
\textup{(1) We take a triangular decomposition by $\mathfrak{h}=\operatorname{span}\{E_{1,1}, E_{2,2}, E_{3,3}\}$ and 
$$\mathfrak{n}_+^1=\operatorname{span}\{E_{1,2}, E_{2,3}, E_{1,3}\},\quad \mathfrak{n}_-^1=\operatorname{span}\{E_{2,1}, E_{3,2}, E_{3,1}\}.$$
Then $\C[N_+^1]=\C[x,\phi_1, \phi_2]$ with $x$ even and $\phi_i$ odd, and the canonical element $K_+^1$ given below.
The homomorphisms $\rho^R_1$ and $\rho^L_1$ are given by 
\begin{align*}
\begin{array}{cl}
    \rho^R_1\colon  &E_{1,2}\mapsto \partial_{\phi_1}
    ,\quad E_{2,3}\mapsto \partial_{x}+\phi_1 \partial_{\phi_2}, \quad E_{1,3}\mapsto \partial_{\phi_2},\\
    &E_{1,1}\mapsto -\left(\phi_1\partial_{\phi_1}+\phi_2\partial_{\phi_2}\right)+E_{1,1},\\
    &E_{2,2}\mapsto (\phi_1\partial_{\phi_1}-x\partial_{x})+E_{2,2},\\
    &E_{3,3}\mapsto (\phi_2\partial_{\phi_2}+x\partial_{x})+E_{3,3},\\
    &E_{2,1}\mapsto (-\phi_1\phi_2\partial_{\phi_2}+(\phi_2-x\phi_1)\partial_{x})+\phi_1(E_{1,1}+E_{2,2}),\\
    &E_{3,2}\mapsto (\phi_2\partial_{\phi_1}-x^2\partial_{x})+x(E_{2,2}-E_{3,3}),\\
    &E_{3,1}\mapsto (\phi_1\phi_2\partial_{\phi_1}+x(\phi_2-x\phi_1)\partial_x)+\phi_2(E_{1,1}+E_{3,3})+\phi_1x(E_{2,2}-E_{3,3}),\\
    &\\
    \rho^L_1\colon &  E_{1,2} \mapsto -(\partial_{\phi_1}+x\partial_{\phi_2}),\quad E_{2,3}\mapsto -\partial_x,\quad E_{1,3} \mapsto -\partial_{\phi_2}.
\end{array}
\end{align*}
(2) We take a triangular decomposition by $\mathfrak{h}=\operatorname{span}\{E_{1,1}, E_{2,2}, E_{3,3}\}$ and 
$$\mathfrak{n}_+^2=\operatorname{span}\{E_{2,1}, E_{2,3}, E_{1,3}\},\quad \mathfrak{n}_-^2=\operatorname{span}\{E_{1,2}, E_{3,2}, E_{3,1}\}.$$
Then $\C[N_+^2]=\C[x,\phi_1, \phi_2]$ with $x$ even and $\phi_i$ odd, and the canonical element $K_+^2$ given below.
The homomorphisms $\rho^R_2$ and $\rho^L_2$ are given by 
\begin{align*}
\begin{array}{cl}
    \rho^R_2\colon  &E_{2,1}\mapsto \partial_{\phi_1}
    ,\quad E_{2,3}\mapsto \partial_{x}, \quad E_{1,3}\mapsto \partial_{\phi_2}+\phi_1\partial_x,\\
    &E_{1,1}\mapsto \left(\phi_1\partial_{\phi_1}-\phi_2\partial_{\phi_2}\right)+E_{1,1},\\
    &E_{2,2}\mapsto -(\phi_1\partial_{\phi_1}+x\partial_{x})+E_{2,2},\\
    &E_{3,3}\mapsto (\phi_2\partial_{\phi_2}+x\partial_{x})+E_{3,3},\\
    &E_{1,2}\mapsto -\left((x+\phi_1\phi_2)\partial_{\phi_2}+\phi_1x\partial_{x}\right)+\phi_1(E_{1,1}+E_{2,2}),\\
    &E_{3,2}\mapsto -(x\phi_1\partial_{\phi_1}+x\phi_2\partial_{\phi_2}+x^2\partial_{x})+x(E_{2,2}-E_{3,3})-\phi_1\phi_2(E_{1,1}+E_{3,3}),\\
    &E_{3,1}\mapsto x \partial_{\phi_1}+\phi_2(E_{1,1}+E_{3,3}),\\
    &\\
    \rho^L_2\colon & E_{2,1} \mapsto -(\partial_{\phi_1}-\phi_2\partial_{x}),\quad E_{2,3}\mapsto -\partial_x,\quad E_{1,3}\mapsto -\partial_{\phi_2}.
\end{array}
\end{align*}}
\begin{align*}
K_{+}^1 =\left(
\begin{array}{ccc}
1 & \phi_1 & \phi_2 \\
0 & 1 & x \\
0 & 0 & 1
\end{array}
\right),\quad 
K_+^{2} = \left(
\begin{array}{ccc}
1 & 0 & \phi_2 \\
\phi_1 & 1 & x \\
0 & 0 & 1
\end{array}
\right)
\end{align*}
\end{example}

\subsection{Parabolic cases}\label{sec:parabolic_finite}
We may generalized the formula \eqref{eq:tilde_rhoL_formula} and Proposition \ref{prop:finite_injective} in the parabolic case as well. In the polarization \eqref{polarization}, let $\Pi$ denote the set of simple roots, i.e., consisting $\alpha\in \Delta_+$ such that $\alpha\neq \beta+\gamma$ for any $\beta,\gamma \in \Delta_+$. 
We take a subset $\Pi^0\subset \Pi$ and set $\Delta^0=\Delta \cap \Z\Pi^0$, $\Delta_\pm^0=\Delta_\pm\cap \Delta^0$ and $\Delta_\pm'=\Delta_\pm \backslash \Delta_\pm^0$. Then we have the decomposition $\Delta_\pm=\Delta_\pm^0\sqcup \Delta_\pm'$ and the corresponding decomposition 
$$\g=\mathfrak{r}_+\oplus \mathfrak{l}\oplus \mathfrak{r}_-,\quad \mathfrak{l}:=\mathfrak{h}\oplus \bigoplus_{\alpha\in \Delta^0}\g_\alpha,\quad \mathfrak{r}_\pm:=\bigoplus_{\alpha\in \Delta_\pm'} \g_\alpha$$
into Lie subalgebras.
Again $\mathfrak{r}_{\pm}$ are nilpotent Lie superalgebras and $\mathfrak{l}$ acts on $\mathfrak{r}_{\pm}$ by adjoint.
By \cite{FG,Gav}, there exist unique closed subgroups $R_\pm$ (resp.\ $L$, $P_\pm$) of $G$ such that $\Lie(R_{\pm})=\mathfrak{r}_\pm$ (resp.\ $\Lie(L)=\mathfrak{l}$, $\Lie(P_\pm)=\mathfrak{p}_\pm$) where $\mathfrak{p}_\pm=\mathfrak{l}\oplus \mathfrak{r}_\pm$.

Regareding $R_+$ as an open subscheme of $P_-\backslash G$, we have a homomorphism Lie superalgebras $\rho^R_{\mathfrak{p}}\colon U(\mathfrak{g})\to \mathcal{D}(R_+)$ induced by the right $G$-action on $P_-\backslash G$. We write $\rho^R_{\mathfrak{p}}$ as follows:
\begin{align}
\begin{array}{clll}
    \rho^R_\mathfrak{p}\colon & U(\g)&\longrightarrow &\mathcal{D}(R_+)\\
    &e_\alpha&\longmapsto &\partial_{x_\alpha}+\displaystyle{\sum_{\beta>\alpha}}P_{\alpha,\beta}^{\mathfrak{p}}(x)\partial_{x_\beta},\quad (\alpha \in \Delta_+'),\\
    &u&\longmapsto& \displaystyle{\sum_{\alpha, \beta \in \Delta_+'}}c_{\alpha,u}^\beta x_\beta\partial_{x_\alpha},\quad  (u\in \mathfrak{l}),\\
    &f_\alpha&\longmapsto& \displaystyle{\sum_{\beta\in \Delta_+'}} Q_{\alpha,\beta}^{\mathfrak{p}}(x)\partial_{x_\beta},\quad (\alpha \in \Delta_+'),
\end{array}
\end{align}
where $c_{\alpha, u}^\beta$ is the structure constant defined by $[e_\alpha, u]= \sum_{\beta \in \Delta_+'}c_{\alpha, u}^\beta e_\beta$ for $u \in \mathfrak{l}$ and $\alpha \in \Delta_+'$, and the polynomials appearing in $f_\alpha$ satisfy that
\begin{align}
\varepsilon \left(Q_{\alpha,\beta}^{\mathfrak{p}}(x)\right)=0
\end{align}
due to the weight consideration. Furthermore, by using the homogeneous space $R_-\backslash G$ and an open subscheme isomorphic to $R_+\times L$, we obtain the following in the same way:
\begin{proposition}\label{Finite, parabolic}
We have injective homomorphisms of $\C$-superalgebras
\begin{align*}
&\rho^R_\mathfrak{r} \colon U(\mathfrak{g})\longrightarrow \mathcal{D}(R_+)\otimes U(\mathfrak{l}),\quad 
\rho^L_\mathfrak{r} \colon U(\mathfrak{r}_+)\longrightarrow \mathcal{D}(R_+).
\end{align*}
\end{proposition}
As a generalization of \eqref{eq:tilde_rhoL_formula}, we have
\begin{align}\label{eq:rhoR_formula_parabolic}
\begin{array}{clll}
    \rho^R_\mathfrak{r}\colon & U(\g)&\longrightarrow & \mathcal{D}(R_+)\otimes U(\mathfrak{l})\\
     &e_\alpha&\longmapsto &\partial_{x_\alpha}+\displaystyle{\sum_{\beta>\alpha}}P_{\alpha,\beta}^{\mathfrak{p}}(x)\partial_{x_\beta},\quad (\alpha \in \Delta_+'),\\
     &u&\longmapsto& \displaystyle{\sum_{\alpha, \beta \in \Delta_+'}}c_{\alpha,u}^\beta x_\beta\partial_{x_\alpha}+u,\quad  (u\in \mathfrak{l}),\\
     & f_\alpha&\longmapsto& \displaystyle{\sum_{\beta\in \Delta_+'}} Q_{\alpha,\beta}^{\mathfrak{p}}(x)\partial_{x_\beta}+\sum_{j \in I'}F_{\alpha,j}^{\mathfrak{r}}(x)u_j,\quad (\alpha \in \Delta_+'),
\end{array}
\end{align}
where $\{u_i\}_{i\in I'}$ is a parity-homogeneous basis of $\mathfrak{l}$, and the polynomials appearing in $f_\alpha$ satisfy that
\begin{align}\label{evaluation of coefficients}
\varepsilon\left(F^{\mathfrak{r}}_{\alpha,i}(x)\right)=0
\end{align}
due to the weight consideration.

Moreover, the compatibility \eqref{eq:diag_lift2} implies that if we have inclusions $\Pi^1\subset \Pi^2\subset \Pi$ and thus the corresponding parabolic subalgebras 
$$\mathfrak{p}_-^1=\mathfrak{l}^1\oplus \mathfrak{r}_-^1 \supset \mathfrak{p}_-^2=\mathfrak{l}^2\oplus \mathfrak{r}_-^2\supset \mathfrak{b}_-,$$ we have 
the corresponding injective homomorphisms satisfying the following commutative diagram:
\begin{equation*}
\xymatrix@W10pt@H12pt@R20pt@C30pt{
&U(\mathfrak{g}) \ar[ld]_-{\rho^R_{\mathfrak{r}^1}} \ar[rd]^-{\rho^R_{\mathfrak{r}^2}}&\\ \mathcal{D}(R_+^1)\otimes U(\mathfrak{l}^1)\ar[rr]^-{\rho^R_{\mathfrak{l}^1,\mathfrak{l}^2}}& & \mathcal{D}(R_+^2)\otimes U(\mathfrak{l}^2).{\,}
}
\end{equation*}
\subsection{Coinduced module}
Let $\g=\mathfrak{r}_+\oplus \mathfrak{l} \oplus \mathfrak{r}_-$ be the decomposition as in the previous decomposition. Given a (left) $\mathfrak{l}$-module $M$, the $\mathcal{D}(R_+)\otimes U(\mathfrak{l})$ acts on $\C[R_+]\otimes M$, which induces a $\g$-module structure through $\rho^R_\mathfrak{r}$ by Proposition \ref{sec:parabolic_finite}. 
We identify the $\g$-module $\mathcal{D}(R_+)\otimes U(\mathfrak{l})$ with the coinduced module $\operatorname{Coind}_{\mathfrak{p}_-}^\g(M)$ defined in the following way:
$M$ has a right $\mathfrak{l}$-action $m.x=-(-1)^{\bar{x}\bar{m}}x.m$ ($x\in \mathfrak{l}$, $m\in M$) which is extended to a $\mathfrak{p}_-$-action so that $\mathfrak{r}_-$ acts trivially. Since $\mathfrak{p}_-$ on acts $U(\g)$ from the right, we have the superspace $\operatorname{Hom}_{\mathfrak{p}_-}(U(\g),M)$ of $\p_-$-homomorphisms between them. Then $\g$ acts on  $\operatorname{Hom}_{\mathfrak{p}_-}(U(\g),M)$ from the left by  $(x.\xi)(u)=-(-1)^{\bar{x}\bar{\xi}}\xi(xu)$. 
Then the PBW theorem implies $\operatorname{Hom}_{\mathfrak{p}_-}(U(\g),M)\simeq \operatorname{Hom}_\C(U(\mathfrak{r}_+),M)$ as $\C$-vector superspace. 
By using the weight space decomposition $U(\mathfrak{r}_+)=\bigoplus_{\alpha \in Q}U(\mathfrak{r}_+)_\alpha$, we define $\operatorname{Coind}_{\mathfrak{p}_-}^\g(M)$ to be the submodule 
$$\operatorname{Coind}_{\mathfrak{p}_-}^\g(M):=\bigoplus_{\alpha\in Q}\Hom_{\C}(U(\mathfrak{r}_+)_\alpha,M)\subset \Hom_{\mathfrak{p}_-}(U(\g),M).$$
\begin{lemma}\label{lem:coinduced_finite}
The $\C$-linear map $\widehat{\Psi}\colon \C[R_+]\otimes M\rightarrow \Hom_\C(T(\g),M)$ defined by 
$$\widehat{\Psi}(f\otimes m)(x_1\cdots x_n)=(-1)^\bullet\varepsilon\left(\rho^R_\mathfrak{r}(x_n\cdots x_1) f\otimes m\right)$$
induces an isomorphism of $\g$-modules 
$\Psi\colon \C[R_+]\otimes M\rightarrow \operatorname{Coind}_{\mathfrak{p}_-}^\g(M).$
Here $T(\g)$ is the tensor (super)algebra of $\g$ and 
$\bullet=n+(\bar{f}+\bar{m}) (\sum_{i=1}^n\bar{x}_i)+\sum_{i<j}\bar{x}_i\bar{x}_j$.
\end{lemma}
\begin{proof}
It is straightforward to show that $\widehat{\Psi}$ induces a $\g$-homomorphism $\Psi\colon \C[R_+]\otimes M\rightarrow \Hom_\C(U(\g),M)$. The image lies in $\Hom_{\mathfrak{p}_-}(U(\g),M)$ since for $u\in \mathfrak{l}$ and $f_\alpha\in \mathfrak{r}_-$ we have 
\begin{align*}
 &\Psi(f\otimes m)(x_1\cdots x_n u)
 =(-1)^{\bullet}\varepsilon\left(\rho_{\mathfrak{r}}^R(u)\rho_\mathfrak{r}^R(x_n\cdots x_1)f\otimes m\right)\\
     &\hspace{1cm}=(-1)^{\bullet}\sum_{\alpha,\beta \in \Delta_+' }\varepsilon\left(c_{\alpha, u}^\beta x_\beta \right)\varepsilon\left( \partial_{x_\alpha} \rho_\mathfrak{r}^R(x_n\cdots x_1)f\otimes m\right)\\
    &\hspace{1.5cm}+(-1)^{\bullet}u.\varepsilon\left(\rho_\mathfrak{r}^R(x_n\cdots x_1)f\otimes m\right)\\
    &\hspace{1cm}=(-1)^\bullet u.\Psi(f\otimes m)(x_1\cdots x_n)\\
    &\hspace{1cm}=\Psi(f\otimes m)(x_1\cdots x_n).u,\\
    &\Psi(f\otimes m)(x_1\cdots x_n f_\alpha)=(-1)^{\bullet}\varepsilon\left(\rho_{\mathfrak{r}}^R(f_\alpha)\rho_\mathfrak{r}^R(x_n\cdots x_1)f\otimes m\right)\\
    &\hspace{1cm}=(-1)^{\bullet}\sum_{\beta \in \Delta_+' }\varepsilon\left(Q_{\alpha,\beta}^{\mathfrak{p}}(x)\right)\varepsilon\left( \partial_{x_\alpha} \rho_\mathfrak{r}^R(x_n\cdots x_1)f\otimes m\right)\\
    &\hspace{1.5cm}+(-1)^{\bullet}\sum_{j \in I'}\varepsilon\left(F^{\mathfrak{r}}_{\alpha,j}(x)\right)\varepsilon\left( u_j \rho_\mathfrak{r}^R(x_n\cdots x_1)f\otimes m\right)\\
    &\hspace{1cm}=0
\end{align*}
by \eqref{eq:rhoR_formula_parabolic} and \eqref{evaluation of coefficients}. 
Here each $(-1)^\bullet$ means an appropriate sign which we omit for the detail.
By \eqref{eq:rhoR_formula_parabolic}, for each polynomial $f\in \C[N_+]$ there exists $a\in U(\mathfrak{r}_+)$ such that $\rho_\mathfrak{r}^R(a)f=1$ and $f\in \C[N_+]$ is killed by $\rho_\mathfrak{r}^{R}(a)$ for all $a\in U(\mathfrak{r}_+)_\alpha$ ($\alpha \gg 0$)
Then it follows that $\Psi$ is injective and the image $\operatorname{Im}\Psi$ is contained in $\operatorname{Coind}_{\mathfrak{p}-}^\mathfrak{g}(M)$. Now, the assertion follows since $\operatorname{Coind}_{\mathfrak{p}_-}^\g(M)\simeq \Hom_\C(U(\mathfrak{r}_+),\C)\otimes M$ and $\C[R_+]\twoheadrightarrow \Hom_\C(U(\mathfrak{r}_+),\C)$.
\end{proof}

\section{Wakimoto realization}
Let $\mathfrak{g}$ be as in \S\ref{sec:finitewakimoto} and fix a triangular decomposition $\mathfrak{g}=\mathfrak{n}_+\oplus \mathfrak{h} \oplus\mathfrak{n}_-$. We will use the notation in \S\ref{sec:finitewakimoto}.
\subsection{Main results}

Introduce a vertex superalgebra $M^\mathfrak{g}$ freely generated by fields 
$$a_\alpha(z)=\sum_{n\in \Z}a_{\alpha,n}z^{-n-1},\quad a^*_\alpha(z)=\sum_{n\in \Z}a_{\alpha,n}^*z^{-n},\quad (\alpha \in \Delta_+)$$
such that the parities are same as the root vector $e_\alpha$ and satisfy the OPE
\begin{align*}
a_\alpha(z)a^*_\beta(w) \sim \frac{\delta_{\alpha, \beta}}{z-w},\quad
a_\alpha(z)a_\beta(w) \sim 0 \sim a^*_\alpha(z)a^*_\beta(w),\quad (\alpha, \beta \in \Delta_+).
\end{align*}
Then $M^\mathfrak{g}$ is the tensor product of $\dim(\mathfrak{n}_+)_{\bar{0}}$-copies of $\beta\gamma$-system and $\dim(\mathfrak{n}_+)_{\bar{1}}$-copies of $bc$-system.
It has a Virasoro field
$$L_{M^\g}(z):=\sum_{\alpha\in\ \Delta_+}\NO{\partial a_{\alpha}^*(z)\ a_\alpha(z)}$$
of central charge $2 \mathrm{sdim}(\mathfrak{n}_+)$. Here $:A(z)B(z):$ denotes the normally ordered product of the fields $A(z)$ and $B(z)$ and $\partial$ the translation operator. Then $a_{\alpha,-1}$ (resp.\ $a_{\alpha,0}^*$) is primary of conformal grading 1 (resp.\  0). Here we omit the vacuum $\mathbf{1}$. Then $M^\g$ is $\Z_{\geq0}$-graded $M^\g=\oplus_{\Delta\geq0}M^\g[\Delta]$. Note that $M^\g[0]=\C[a_{\alpha,0}^*\mid \alpha\in \Delta_+]$ is identified with the coordinate ring $\C[N_+]$ by $a_{\alpha,0}^*\mapsto x_\alpha$.
Note that $M^\g$ itself is identified with the superpolynomial ring
$$M^\mathfrak{g}=\C[a_{\alpha,-n}^*,a_{\alpha,-n-1}\mid \alpha\in \Delta_+,n\geq0].$$
Then we have an increasing filtration $M^\mathfrak{g}_{\leq N}$ ($N\geq0$) spanned by the monomials in $a_{\alpha,-n}^*$'s and $a_{\alpha,-n-1}$'s such that $a_{\alpha,-n-1}$'s appear at most $N$ times in total.
 
Let $\kappa$ be an even non-degenerate supersymmetric invariant bilinear form on $\mathfrak{g}$ and $V^\kappa(\mathfrak{g})$ the affine vertex superalgebra of $\mathfrak{g}$ at level $\kappa$, which is generated by fields $u(z)$ ($u \in \mathfrak{g}$) satisfying the OPEs
\begin{align*}
u(z)v(w) \sim \frac{[u, v](w)}{z-w} + \frac{\kappa(u|v)}{(z-w)^2},\quad
(u, v \in \mathfrak{g}).
\end{align*}
Then $V^\kappa(\mathfrak{g})$ is $\mathbb{Z}_{\geq0}$-graded by setting $\Delta(u) = 1$ ($u \in \mathfrak{g}$) with $\Delta(\partial A) = \Delta(A) + 1$ and $\Delta(\NO{AB}) = \Delta(A) + \Delta(B)$ for $A, B \in V^\kappa(\mathfrak{g})$.
Let $\kappa_\mathfrak{g}$ denote the Killing form on $\mathfrak{g}$ and $\kappa_c = \kappa_{\mathfrak{g},c} = - \frac{1}{2}\kappa_\mathfrak{g}$, called the critical level of $\mathfrak{g}$. Then when $\kappa\neq \kappa_c$, the $\Z_{\geq0}$-grading is induced by the Virasoro field

$$L_{\mathrm{sug}}(z)=\frac{1}{2(k+h^\vee_{\kappa})}\sum_{i=1}^{\mathrm{dim}\mathfrak{g}}(-1)^{\overline{u}_i}\NO{u_i(z)u^i(z)}.$$

Let $\mathfrak{p} = \mathfrak{p}_+=\mathfrak{l}\oplus \mathfrak{r}_+$ be a parabolic subalgebra of $\mathfrak{g}$ and $\mathfrak{r}_+ = \bigoplus_{\alpha \in \Delta_+'}\mathfrak{g}_\alpha$ the decomposition into root spaces. Let $M^{\mathfrak{g}, \mathfrak{p}}$ be the vertex subalgebra of $M^\mathfrak{g}$ generated by $a_\alpha(z), a^*_\alpha(z)$  ($\alpha \in \Delta_+'$). Then $M^{\mathfrak{g},\mathfrak{p}}$ also has a filtration $M^{\mathfrak{g},\mathfrak{p}}_{\leq N}=M^{\mathfrak{g},\mathfrak{p}} \cap M^\mathfrak{g}_{\leq N}$ ($N\geq0$). In particular, we write $M^{\mathfrak{g}, \mathfrak{p}}_+=M^{\mathfrak{g}, \mathfrak{p}}_{\leq0}$, which is generated by $a^*_\alpha(z)$ ($\alpha \in \Delta_+'$).

\begin{theorem}\label{thm:Wakimoto_critical}
Let $\kappa_{c}'$ be the even invariant bilinear form on $\mathfrak{g}$ such that
\begin{align*}
\kappa_{c}'(u|v) = \kappa_{\mathfrak{g},c}(u|v) - \kappa_{\mathfrak{l},c}(u|v),\quad
u, v \in \mathfrak{l}.
\end{align*}
Then there exists a vertex superalgebra homomorphism
\begin{align*}
\widehat{\rho}_\mathfrak{p} \colon V^{\kappa_{c}'}(\mathfrak{g}) \rightarrow M^{\mathfrak{g},\mathfrak{p}}
\end{align*}
such that
\begin{align*}
&\widehat{\rho}_\mathfrak{p} (e_\alpha(z)) = a_{\alpha}(z) + \sum_{\beta > \alpha}\NO{P_{\alpha,\beta}^{\mathfrak{p}}(a^*(z))a_\beta(z)}\quad (\alpha \in \Delta_+'),\\
&\widehat{\rho}_\mathfrak{p}(u(z)) = \sum_{\alpha, \beta \in \Delta_+'}c_{\alpha, u}^\beta\NO{a^*_\beta(z)a_\alpha(z)}\quad (u \in \mathfrak{l}),\\
&\widehat{\rho}_\mathfrak{p} (f_\alpha(z)) = \sum_{\beta \in \Delta_+'}\NO{Q_{\alpha,\beta}^{\mathfrak{p}}(a^*(z))a_\beta(z)} + c_\alpha^\mathfrak{p}\partial a^*_\alpha(z) + \sum_{\beta < \alpha}B_{\alpha, \beta}^\mathfrak{p}(z)\partial a^*_\beta(z)\quad(\alpha \in \Delta_+'),
\end{align*}
for some $c_\alpha^\mathfrak{p} \in \C$ and $B_{\alpha, \beta}^\mathfrak{p}\in M^{\mathfrak{g},\mathfrak{p}}_+[0]$.
\end{theorem}

\subsection{Proof of Theorem~\ref{thm:Wakimoto_critical}}
In \cite{Frenkel, Fre07}, Theorem \ref{thm:Wakimoto_critical} is proven when $\g$ is a Lie algebra.
We will prove Theorem \ref{thm:Wakimoto_critical}, following the proof in \emph{loc.\ cit} with minor modification after some preparation.

For a superscheme $X$, we introduce its loop space, denoted by $\mathcal{L}X$, by
\[
    \mathcal{L}X(S)=X(S(\!(t)\!))
\]
for a supercommutative algebra $S$, where $t$ is even variavle. If $X$ is an affine superscheme of finite type over $\mathbb{C}$, $\mathcal{L}X$ is an ind-affine superscheme. In particular, for an affine superspace $X=\mathbb{A}^{k|l}=\Spec(\mathbb{C}[x_i])$, its loop space  $\mathcal{L}\mathbb{A}^{m|n}$ is represented by $\{\mathcal{L}_{N}\mathbb{A}^{k|l}\}_{N\leq 0}$, $\mathcal{L}_{N}\mathbb{A}^{k|l}=\Spec(\mathbb{C}[x_{i,n}]_{n\geq N})$, where $x_{i,n}$ is a variable with parity $\overline{x_i}$. We define a completed supercommutative algebra $\mathbb{C}[\mathcal{L}\mathbb{A}^{k|l}]$ by $\mathbb{C}[\mathcal{L}\mathbb{A}^{k|l}]=\varprojlim_{N\leq 0}\mathbb{C}[\mathcal{L}_N\mathbb{A}^{k|l}]$.

If a superderivation $\theta$ on $\mathbb{C}[\mathcal{L}\mathbb{A}^{k|l}]$ satisfies that for any $M\leq 0$, there exists $N\leq 0$ such that $\theta(x_{i,n})=0$ for $n\leq N$, then we call $\theta$ a \emph{continuous superderivation}. We denote the Lie superalgebra of continuous superderivations by $\mathrm{Vect}(\mathcal{L}\mathbb{A}^{k|l})$.

We now return to our settings. Set
\begin{align*}
    \rho^R_{\mathfrak{p}}(v)&=\sum_{\alpha}G_{v,\alpha}(x)\partial_\alpha,\\
    \rho^R_{\mathfrak{r}}(v)&=\sum_{\alpha}G_{v,\alpha}(x)\partial_\alpha+\sum_{i\in I'}F_{v,i}(x)u_i
\end{align*}
for $v\in\mathfrak{g}$, where $G_{v,\alpha}(x), F_{v,i}(x)\in\mathbb{C}[R_+]$

\begin{lemma}
    We define linear maps
    \begin{align}
    \rho^R_{\mathfrak{p},\mathrm{loop}}\colon\mathfrak{g}(\!(t)\!)&\longrightarrow \Vect(\mathcal{L}R_+),\label{eq:action on LP backslash G}\\
    \rho^R_{\mathfrak{r},\mathrm{loop}}\colon\mathfrak{g}(\!(t)\!)&\longrightarrow
    \Vect(\mathcal{L}R_+)\oplus \C[\mathcal{L}R_+]\widehat{\otimes}\mathfrak{l}(\!(t)\!)\label{eq:action on LR_- backslash G}
    \end{align}
    by
    \begin{align}
        \rho^R_{\mathfrak{p},\mathrm{loop}}(v(z))&=\sum_{\alpha\in\Delta'}G_{v,\alpha}(x(z))\partial_\alpha(z),
        \label{eq:expression of action on LP backslash G}\\
        \rho^R_{\mathfrak{r},\mathrm{loop}}(v(z))&=\sum_{\alpha\in\Delta'}G_{v,\alpha}(x(z))\partial_\alpha(z)+\sum_{i\in I'}F_{v,i}(x(z))u_i(z)
        \label{eq:expression of action on LR_- backslash G},
    \end{align}
    respectively, where $v(z)=\sum_{n}v_nz^{-n-1}$, $x_\alpha(z)=\sum_{n}x_{\alpha,n}z^n$, and $\partial_\alpha(z)=\sum_n\partial_{\alpha,n}z^{-n-1}$. Then, these are homomorphisms of Lie superalgebras.
\end{lemma}

\begin{proof}
    We only check that \eqref{eq:expression of action on LP backslash G} is a homomorphism of Lie superalgebras here. By definition, we have 
    \[
        [\partial_\alpha(z),x_\beta(w)]=\delta_{\alpha,\beta}\delta(z-w),
    \]
    where $\delta(z-w)$ is a formal delta function $\delta(z-w)=\sum_{n\in\mathbb{Z}}z^nw^{-n-1}$. Thus, we obtain
    \[
        \begin{split}
            &[\rho^R_{\mathfrak{p},\mathrm{loop}}(v(z)),\rho^R_{\mathfrak{p},\mathrm{loop}}(u(w))]\\
            &=[\sum_{\alpha\in\Delta'}G_{v,\alpha}(z)\partial_\alpha(z),\sum_{\beta\in\Delta'}G_{u,\beta}(w)\partial_\beta(w)]\\
            &=\sum_{\alpha,\beta\in\Delta'}
            \left(
            G_{v,\alpha}(z)\frac{\partial G_{u,\beta}}{\partial x_\alpha}(w)\partial_\beta(w)-(-1)^{\overline{u}\overline{v}}G_{u,\beta}(w)\frac{\partial G_{v,\alpha}}{\partial x_\beta}(z)\partial_\alpha(z)
            \right)\delta(z-w)\\
            &=\sum_{\alpha,\beta\in\Delta'}
            \left(
            G_{v,\alpha}(w)\frac{\partial G_{u,\beta}}{\partial x_\alpha}(w)\partial_\beta(w)-(-1)^{\overline{v}\overline{u}}G_{u,\beta}(w)\frac{\partial G_{v,\alpha}}{\partial x_\beta}(w)\partial_\alpha(w)
            \right)\delta(z-w),
        \end{split}
    \]
    where we abbreviate $G_{v,\alpha}(z)$ for $G_{v,\alpha}(x(z))$. On the other hand, since $\rho^R_\mathfrak{p}$ is homomorphism of Lie superalgebras, we have
    \[
        G_{[v,u],\alpha}=\sum_{\beta\in\Delta'}G_{v,\beta}\frac{\partial G_{u,\alpha}}{\partial x_\beta}-(-1)^{\overline{v}\overline{u}}G_{u,\beta}\frac{\partial G_{v,\alpha}}{\partial x_\beta}.
    \]
    Therefore, we obtain
    \[
        \begin{split}
            &\sum_{\alpha,\beta\in\Delta'}
            \left(
            G_{v,\alpha}(w)\frac{\partial G_{u,\beta}}{\partial x_\alpha}(w)\partial_\beta(w)-(-1)^{\overline{v}\overline{u}}G_{u,\beta}(w)\frac{\partial G_{v,\alpha}}{\partial x_\beta}(w)\partial_\alpha(w)
            \right)\delta(z-w)\\
            &=\sum_{\alpha\in\Delta'}G_{[v,u],\alpha}(w)\partial_\alpha(w)\delta(z-w)=\rho^R_{\mathfrak{p},\mathrm
            {loop}}([v,u](w))\delta(z-w),
        \end{split}
    \]
    which completes the proof.
\end{proof}

Now we consider the Lie superalgebra of continuous superderivations $\mathrm{Vect}(\mathcal{L}\mathbb{A}^{k|l})$. For simplicity, we assume that $(k,l)=(1,0)$ or $(k,l)=(0,1)$. By definition, a continuous superderivation $\theta$ is written as
\[
    \theta=\sum_{m>0}x_{-m}P_m(x,\partial)+\sum_{n>0}Q_n(x)\partial_n+R(x,\partial),
\]
where $P_m(x,\partial)$, $R(x,\partial)$ are superderivations containing only finitely many $x_k$ and $\partial_k$, and $Q_n(x)$ is a superpolynomial containing only finitely many $x_k$. By the above observaion, $\Vect(\mathcal{L}X)$ has a completed Lie superalgebra structure with a topology for which a basis of open neiborhood of $0$ is geven by the subspace $\overline{I}_{M,N}$ consisting of $\sum_{m>M}x_{-m}P_m(x,\partial)+\sum_{n>N}Q_n(x)\partial_n$.

Let $\mathcal{A}$ be an algebra generated by $a_n$ and $a^*_n$ ($n\in\mathbb{Z}$), whose parities are $\overline{a_n}=\overline{a^*_n}=\overline{x}$, with relations given by
\[
    [a_n,a^*_m]=\delta_{n+m,0},
    \quad
    [a_n,a_m]=0=[a^*_n,a^*_m]
\]
for $n,m\in\mathbb{Z}$. Let $I_{M,N}=\sum_{m>M}a^*_m\mathcal{A}+\sum_{n>N}\mathcal{A}a_n$. Then, $\mathcal{A}$ has a topological algebra structure with a topology for which a basis of open neighborhood of $0$ is $\{I_{M,N}\}$. Let $\mathcal{A}^\natural$ be its completion. Let $\mathcal{A}^\natural_0$ be a subalgebra topologically generated by $a^*_n$ ($n\in\mathbb{Z}$) and let $\mathcal{A}^\natural_{\leq 1}$ be the completion of $\sum_{n\in\mathbb{Z}}\mathcal{A}^\natural_0a_n$. By construction, $\mathcal{A}^\natural_0$ and $\mathcal{A}^\natural_{\leq 1}/\mathcal{A}^\natural_{0}$ are isomorphic to $\C[\mathcal{L}X]$ and $\Vect(\mathcal{L}X)$, respectively. Thus, we have an exact sequence:
        \begin{equation}
            \begin{tikzcd}
            0 \ar[r] &\C[\mathcal{L}X] \ar[r] &\mathcal{A}^\natural_{\leq 1} \ar[r] &\Vect(\mathcal{L}X) \ar[r] &0 
            \end{tikzcd}
            .
        \end{equation}

We introduce another topology on $\mathcal{A}$. Let $J_{M,N}$ be a subspace consisting of $\sum_{m>M}\mathcal{A}a^*_m+\sum_{n>N}\mathcal{A}a_n$. Then, $\mathcal{A}$ is a topological algebra with respect to a topology for which a basis of open neighborhood of $0$ is given by $\{J_{M,N}\}$. Let $\widetilde{\mathcal{A}}$ be its completion. Let $\widetilde{\mathcal{A}}_0$ be a subalgebra topologically generated by $a^*_n$ ($n\in\mathbb{Z}$), and let $\widetilde{\mathcal{A}}_{\leq 1}$ be the completion of $\sum_{n\in\mathbb{Z}}\widetilde{\mathcal{A}}_0a_n$. 

\begin{lemma}\label{lem:comp Weyl alg and vect fld}
    For the completed Weyl algbera $\widetilde{\mathcal{A}}$, we have
    \begin{enumerate}
        \item 
        $\widetilde{\mathcal{A}}_{\leq 1}$ is a Lie subsuperalgbera of $\widetilde{\mathcal{A}}$,
        \item 
        $\widetilde{\mathcal{A}}_0$ is an ideal of $\widetilde{\mathcal{A}}_{\leq 1}$ and $\widetilde{\mathcal{A}}_0$ is isomorphic to $\C[\mathcal{L}X]$,
        \item 
        $\widetilde{\mathcal{A}}_{\leq 1}/\widetilde{\mathcal{A}}_0$ is isomorphic to $\Vect(\mathcal{L}X)$.
    \end{enumerate}
    Thus, we have an exact sequence of Lie superalgebras:
    \begin{equation}\label{eq:key exact sequence}
        \begin{tikzcd}
            0 \ar[r] &\C[\mathcal{L}X] \ar[r] &\widetilde{\mathcal{A}}_{\leq 1} \ar[r] & \Vect(\mathcal{L}X) \ar[r] &0
        \end{tikzcd},
    \end{equation}
\end{lemma}

\begin{proof}
    (1) and (2) are clear by construction. We have only to prove (3). Let $\mathcal{A}^{\natural,M,N}_{\leq 1}$ and $\widetilde{\mathcal{A}}^{M,N}_{\leq 1}$ be $\mathcal{A}/I_{M,N}$ and $\mathcal{A}/J_{M,N}$, respectively. Let $\Vect^{M,N}(\mathcal{L}X)$ be $\Vect(\mathcal{L}X)/\overline{I}_{M,N}$. Then, we have an isomorphism $\widetilde{\mathcal{A}}^{M,N}_{\leq 1}\to\mathcal{A}^{\natural,M,N}_{\leq 1}$ given by
    \begin{align*}
        &\sum_{0<m\leq M}P_m(a^*,a)a^*_m+\sum_{0<n\leq N}Q_n(a^*,a)a_n+R(a^*,a)\\
        &\longmapsto
        \sum_{0<m\leq M}(-1)^{\overline{a^*_m}\,\overline{P_m}}a^*_mP_m(a^*,a)+\sum_{0<n\leq N}Q_n(a^*,a)a_n+R(a^*,a)\\
        &\phantom{\longmapsto}+\sum_{0<m\leq M}[P_m(a^*,a),a^*_m].
    \end{align*}
    Note that this isomorphism is not compatible with the projective systems. However, the composition of $\widetilde{\mathcal{A}}^{M,N}_{\leq 1}\to \mathcal{A}^{\natural,M,N}_{\leq 1}$ and $\mathcal{A}^{\natural,M,N}_{\leq 1}\to \Vect^{M,N}(\mathcal{L}X)$ is compatible with the projective systems. Thus, we have an exact sequence
    \[
        \begin{tikzcd}
            0 \ar[r] &\C[\mathcal{L}_{-M}X] \ar[r] &\widetilde{\mathcal{A}}^{M,N}_{\leq 1} \ar[r] & \Vect^{M,N}(\mathcal{L}X) \ar[r] &0
        \end{tikzcd}
    \]
    for $M,N$. Since these exact sequences are compatible with the project systems, we obtain the exact sequence \eqref{eq:key exact sequence}. It completes the proof.
\end{proof}

Let $\widetilde{U}(M^{\mathfrak{g},\mathfrak{p}})$ denotes the completed associative algebra attached to $M^{\mathfrak{g},\mathfrak{p}}$ (\cite[\S~4.3]{FBZ04}). $\widetilde{U}(M^{\mathfrak{g},\mathfrak{p}})$ is topologically generated by the Fourier coefficients of the formal siries $Y[A,Z]=\sum_{n\in\mathbb{Z}} A_{[n]}z^{-n-1}$ for $A\in M^{\mathfrak{g},\mathfrak{p}}$ such that
    \begin{align*}
        &Y[\partial A,z]=\partial_z Y[A,z],\quad Y[:AB:,z]=:Y[A,z]Y[B,z]:,\\
        &\left[Y[A,z],Y[B,w]\right]=\sum_{n\geq0}Y[A_{(j)}B,w]\partial_w^{(n)}\delta(z-w)
    \end{align*}
where $\delta(z-w)=\sum_{n\in\Z}z^nw^{-n-1}$ and $\partial_w^{(n)}=\frac{1}{n!}\partial_w^n$. 
In particular, the formal series $a_\alpha[z]=Y[a_{\alpha,-1},z]$ and $a_\alpha^*[z]=Y[a_{\alpha,0}^*,z]$ ($\alpha\in \Delta_+$) satisfy the relation
    \begin{align}
        [a_\alpha[z],a^*_\beta[w]]=\delta_{\alpha, \beta}\delta(z-w),
        \quad
        [a_\alpha[z],a_\beta[w]]= 0 = [a^*_\alpha[z],a^*_\beta[w]].
    \end{align}

Introduce the following subspaces of $\widetilde{U}(M^{\mathfrak{g},\mathfrak{p}})$:
\begin{align*}
&\widetilde{U}(M^{\mathfrak{g},\mathfrak{p}})_0=\left\{\int P[z]z^ndz\mid P\in M^{\mathfrak{g},\mathfrak{p}}_+,\ n\in \Z\right\}\simeq \widetilde{U}(M^{\mathfrak{g},\mathfrak{p}}_+),\\ 
&\widetilde{U}(M^{\mathfrak{g},\mathfrak{p}})_{\leq 1}=\left\{\int P[z]z^ndz\mid P\in M^{\mathfrak{g},\mathfrak{p}}_{\leq1},\ n\in \Z\right\}.    
\end{align*}

Let $\widetilde{\mathcal{A}}^{\mathfrak{g},\mathfrak{p}}$ be the completed Weyl algebra corresponding to $R_+\subset P\backslash G$, i.\ e.\ topologically generated $a_{\alpha,n}, a^*_{\alpha,n}$ ($\alpha\in\Delta'_+$, $n\in\mathbb{Z}$) with relations given by
\[
    [a_{\alpha,n},a^*_{\beta,m}]=\delta_{\alpha,\beta}\delta_{n+m,0},
    \quad
    [a_{\alpha,n},a_{\beta,m}]=0=[a^*_{\alpha,n},a^*_{\beta,m}].
\]
In the same way as \cite[Lemma~4.3.2]{FBZ04}, we have the following statement:
\begin{lemma}
There is a unique isomorphism $\widetilde{U}(M^{\mathfrak{g},\mathfrak{p}})\to \widetilde{\mathcal{A}}^{\mathfrak{g},\mathfrak{p}}$ such that $a_{\alpha,[n]}\mapsto a_{\alpha,n}$, $a^*_{\alpha,[n]}\mapsto a^*_{\alpha,n}$ for $\alpha\in\Delta_+'$, $n\in\mathbb{Z}$. Furthermore, restricting this isomorphim, we have $\widetilde{U}(M^{\mathfrak{g},\mathfrak{p}}_+)=\widetilde{U}(M^{\mathfrak{g},\mathfrak{p}})_{0}\simeq \widetilde{\mathcal{A}}^{\mathfrak{g},\mathfrak{p}}_0$ and $\widetilde{U}(M^{\mathfrak{g},\mathfrak{p}})_{\leq 1}\simeq\widetilde{\mathcal{A}}^{\mathfrak{g},\mathfrak{p}}_{\leq 1}$.
\end{lemma}

Combining \eqref{eq:action on LP backslash G} and \eqref{eq:key exact sequence}, we have a diagram:
\begin{equation}\label{eq:desired commutative diagram}
    \begin{tikzcd}
        0 \ar[r] &\C[\mathcal{L}R_+] \ar[r] &\widetilde{\mathcal{A}}^{\mathfrak{g},\mathfrak{p}}_{\leq 1} \ar[r] &\Vect(\mathcal{L}R_+) \ar[r] &0\\
        0 \ar[r] &\mathbb{C} \ar[r]\ar[u,"i"] &\widehat{\mathfrak{g}}_{\kappa'_c} \ar[r]\ar[u,dashed] &\mathfrak{g}(\!(t)\!) \ar[r]\ar[u,"{\rho^R_{\mathfrak{p},\mathrm{loop}}}"] &0
    \end{tikzcd},
\end{equation}
where $\widehat{\mathfrak{g}}_{\kappa'_c}$ is the central extension of $\mathfrak{g}(\!(t)\!)$ by $\mathbb{C}$ through $\kappa'_c$ and $i$ is a natural embedding.

Recall that for a Lie superalgebra $L$ and a $L$-module $M$, isomorphism classes of extensions of $L$ by $M$ is in one-to-one correspondence with the second coohomology classes $H^2(L,M$) of $L$ with coefficients in $M$. 
Let $\sigma\in H^2(\g(\!(t)\!),\C)$ denote the cohomology class corresponding to the central extension of $\g(\!(t)\!)$ by $\C$ in the second row of \eqref{eq:desired commutative diagram} and $\omega\in H^2(\Vect(\mathcal{L}R_+),\C[\mathcal{L}R_+])$ the one in the first row. 
Then the existence of lift in \eqref{eq:desired commutative diagram} is equivalent to $[i_*(\sigma)]=[(\rho^R_{\mathfrak{p},\mathrm{loop}})^*(\omega)]$ in $H^2(\mathfrak{g}(\!(t)\!),\C[\mathcal{L}R_+])$. $(\rho^R_{\mathfrak{p},\mathrm{loop}})^*$ the pull-back induced by $\rho^R_{\mathfrak{p},\mathrm{loop}}$.

To show $[i_*(\sigma)]=[(\rho^R_{\mathfrak{p},\mathrm{loop}})^*(\omega)]$, we consider the Chevalley-Eilenberg complex  $C^\bullet(\mathfrak{g}(\!(t)\!),\C[\mathcal{L}R_+])$ and rewrite it in terms of vertex superalgebras.

Fix a parity homogeneous basis $\{u_i\}_{i=1}^{\mathrm{dim}\mathfrak{g}}$ of $\mathfrak{g}$ compatible with the decomposition $\mathfrak{g}=\mathfrak{r}_+\oplus \mathfrak{l}\oplus \mathfrak{r}_-$ and $c_{i,j}^k$ the structure constants $[u_i,u_j]=\sum_k c_{i,j}^k u_k$. 
Let $\Lambda^\mathfrak{g}$ be the vertex superalgebra freely generated by fields 
$$\psi_i(z)=\sum_{n\in \Z}\psi_{i,n}z^{-n-1},\quad \psi_i^*(z)=\sum_{n\in \Z}\psi^*_{i,n}z^{-n},\quad (i=1,\ldots,\mathrm{dim}\mathfrak{g})$$ of opposite parity to $u_i$ satisfying the OPEs
\begin{align*}
\psi_i(z)\psi^*_j(w) \sim \frac{\delta_{i,j}}{z-w},\quad
\psi_i(z)\psi_j(w) \sim 0 \sim \psi^*_i(z)\psi^*_j(w).
\end{align*}
Set $\Lambda^\mathfrak{g}_+\subset \Lambda^\mathfrak{g}$ the vertex subalgebra generated by $\psi^*_i(z)$'s.
By regarding the Fourier coefficient $\psi^*_{i,-n}$ to be the dual of $u_{i}t^n\in \mathfrak{g}(\!(t)\!)$, we find that $C^\bullet(\mathfrak{g}(\!(t)\!), \C[\mathcal{L}R_+])$ is topologically spanned by elements of the form
\[
    \psi_{i_1,n_1}^*\cdots \psi_{i_j,n_j}^* \otimes f,\quad (f\in \C[\mathcal{L}R_+])
\]
and thus $C^\bullet(\mathfrak{g}(\!(t)\!), \C[\mathcal{L}R_+])$ is regarded as a subspace of $\widetilde{U}(\Lambda^\mathfrak{g}_+\otimes M^{\mathfrak{g},\mathfrak{p}}_+)$.
Moreover, the differential is expressed as 
\[
    Q=\int \left( \sum_i (-1)^{\overline{u}_i}\rho^R_{\mathfrak{p},\mathrm{loop}}(u_i(z))\psi^*_{i}[z]-\frac{1}{2}\sum_{i,j,k}(-1)^{\overline{u}_i+\overline{u}_k}c_{i,j}^k \NO{\psi_{k}[z]\psi_{i}^*[z]\psi_{j}^*[z]}\right)dz.
\]

Under this identification, $i_*(\sigma)$ and $ (\rho^R_{\mathfrak{p},\mathrm{loop}})^*(\omega)$ have the following expression, respectively.
\begin{lemma}\label{lem:local cocycles}
The cocycles $i_*(\sigma)$ and $(\rho^R_{\mathfrak{p},\mathrm{loop}})^*(\omega)$ are expressed as:
\begin{align*}
    i_*(\sigma)
    &=\sum_{i,j}\kappa'_c(u_i,u_j)\int(\partial\psi^*_i[z])\psi^*_j[z]dz,\\(\rho^R_{\mathfrak{p},\mathrm{loop}})^*(\omega)
    &=-\sum_{i,j}\sum_{\alpha,\beta}(-1)^{(\overline{\alpha}+\overline{G_{i,\alpha}}+\overline{G_{j,\beta}})\overline{\beta}}\int
    \left(
    \psi^*_i[z]\psi^*_j[z]\left(\partial\frac{\partial G_{\alpha,i}}{\partial a^*_{\beta,0}}[z]\right)\frac{\partial G_{\beta,i}}{\partial a^*_{\alpha,0}}[z]
    \right.
    \\
    &
    \left.
    \phantom{=-\sum_{i,j}\sum_{\alpha,\beta}(-1)^{(\overline{\alpha}+\overline{G_{i,\alpha}}+\overline{G_{j,\beta}})\overline{\beta}}\int
    }
    +(\partial\psi^*_i[z])\psi^*_j[z]\frac{\partial G_{\alpha,i}}{\partial a^*_{\beta,0}}[z]\frac{\partial G_{\beta,j}}{\partial a^*_{\alpha,0}}[z]
    \right)dz.
\end{align*}
\end{lemma}

\begin{proof}
    For simplicity, we abbreviate $Y[P,z]$ to $P[z]$ for a polynomial $P$ in $a^*_{\alpha,-n}$'s and $Y[a_{\alpha,-1},z]$ to $a_\alpha[z]$. Note the Wick formula:
    \begin{align*}
        \NO{P[z]a_\alpha[z]}\NO{Q[w]a_\beta[w]}=
        &\NO{P[z]a_\alpha[z]Q[w]a_\beta[w]}\\
        &+ \sum_{n=0}^\infty \frac{1}{(z-w)^{n+1}}\NO{P[z]\frac{\partial Q}{\partial a^*_{\alpha,-n}}[w]a_\beta[w]}\\
        &- \sum_{n=0}^\infty \frac{(-1)^{(\overline{\alpha}+\overline{P}+\overline{Q})\overline{\beta}}}{(z-w)^{n+1}}\NO{\frac{\partial P}{\partial a^*_{\beta,-n}}[z]a_\alpha[z]Q[w]}\\
        &- \sum_{m, n=0}^\infty \frac{(-1)^{(\overline{\alpha}+\overline{P}+\overline{Q})\overline{\beta}}}{(z-w)^{m+n+2}}\NO{\frac{\partial P}{\partial a^*_{\beta,-m}}[z]\frac{\partial Q}{\partial a^*_{\alpha,-n}}[w]}
    \end{align*}
for polynomials $P$, $Q$ in $a^*_{\alpha, -n}$'s.
Here the rational functions $1/(z-w)^N$ are expanded on the domain $|z|>|w|$. By this formula, we have
    \begin{align*}
        &(\rho^R_{\mathfrak{p},\mathrm{loop}})^*(\omega)(u_i(z),u_j(w))\\
        &=-\sum_{\alpha,\beta\in\Delta'_+}(-1)^{(\overline{\alpha}+\overline{G_{i,\alpha}}+\overline{G_{j,\beta}})\overline{\beta}}
        \left(
        \left(
        \partial_w\frac{\partial G_{i,\alpha}}{\partial a^*_{\beta,0}}[w]
        \right)
        \frac{\partial G_{j,\beta}}{\partial a^*_{\alpha,0}}[w]\delta(z-w)
        \right.\\
        &\left.
        \phantom{=-\sum_{\alpha,\beta\in\Delta'_+}(-1)^{(\overline{\alpha}+\overline{G_{i,\alpha}}+\overline{G_{j,\beta}})\overline{\beta}}}
        +\frac{\partial G_{i,\alpha}}{\partial a^*_{\beta,0}}[w]\frac{\partial G_{j,\beta}}{\partial a^*_{\alpha,0}}[w]\partial_w\delta(z-w)
        \right).
    \end{align*}
    It corresponds to the element of the form:
    \begin{align*}
        (\rho^R_{\mathfrak{p},\mathrm{loop}})^*(\omega)
        &=-\sum_{i,j}\sum_{\alpha,\beta\in\Delta'_+}(-1)^{(\overline{\alpha}+\overline{G_{i,\alpha}}+\overline{G_{j,\beta}})\overline{\beta}}
        \int
        \left(
        \psi^*_i[z]\psi^*_j[z]
        \left(\partial_z\frac{\partial G_{i,\alpha}}{\partial a^*_{\beta,0}}[z]\right)\frac{\partial G_{j,\beta}}{\partial a^*_{\alpha,0}}[z]\right.\\
        &\left.
        \phantom{=-\sum_{i,j}\sum_{\alpha,\beta\in\Delta'_+}(-1)^{(\overline{\alpha}+\overline{G_{i,\alpha}}+\overline{G_{j,\beta}})\overline{\beta}}
        \int}
        +(\partial\psi^*_i[z])\psi^*_j[z]\frac{\partial G_{i,\alpha}}{\partial a^*_{\beta,0}}[z]\frac{\partial G_{j,\beta}}{\partial a^*_{\alpha,0}}[z]
        \right)dz.
    \end{align*}

    On the other hand, since $i_*(\sigma)$ is written as
    \[
        i_*(\sigma)(u_i(z),u_j(w))=\kappa'_c(u_i,u_j)\partial_w\delta(z-w),
    \]
    we have
    \[
        i_*(\sigma)=\sum_{i,j}\kappa'_c(u_i,u_j)\int (\partial\psi^*_i[z])\psi^*_j[z]dz.
    \]
\end{proof}
By the above lemma, it suffices to consider the subcomplex 
\begin{align*}
    C^\bullet_\mathrm{loc}(\mathfrak{g}(\!(t)\!), \C[\mathcal{L}R_+])
    &=\left\{ \int Y[P,z]dz  \mid P \in \Lambda^\mathfrak{g}_+\otimes M^{\mathfrak{g}}_+\right\}\\
    &\simeq M^{\mathfrak{g},\mathfrak{p}}_+\otimes\Lambda^{\mathfrak{g},\mathfrak{p}}_+/(\mathrm{Im}\partial + \C).
\end{align*}
We denote its cohomology group by $H_{\mathrm{loc}}^\bullet(\mathfrak{g}[\![t]\!],\C[\mathcal{L}R_+])$. Note that $M^{\mathfrak{g},\mathfrak{p}}_+$ is a $\mathfrak{g}[\![t]\!]$-module by $J_\infty\rho^R_\mathfrak{p}$, and $M^{\mathfrak{g},\mathfrak{p}}_+\otimes\Lambda^{\mathfrak{g},\mathfrak{p}}_+$ can be identified with the Chevalley--Eilenberg cochain complex of $\mathfrak{g}[\![t]\!]$ with coefficients in $M^{\mathfrak{g},\mathfrak{p}}_+$. Thus, the cohomology groups $H^\bullet_{\mathrm{loc}}(\mathfrak{g}(\!(t)\!),\C[\mathcal{L}R_+])$ is $E_2$-term of the spectral sequence associated with the double complex: 
\[
    \begin{tikzcd}
        0 \ar[r] &\mathbb{C} \ar[r] &C^\bullet(\mathfrak{g}[\![t]\!],M^{\mathfrak{g},\mathfrak{p}}_+) \ar[r,"\partial"] & C^\bullet(\mathfrak{g}[\![t]\!],M^{\mathfrak{g},\mathfrak{p}}_+) \ar[r] &\mathbb{C} \ar[r] &0
    \end{tikzcd}.
\]
Since this spectral sequence degenerates at $E_2$-page, we have
\begin{equation}\label{eq:qism}
    H^\bullet_{\mathrm{loc}}(\mathfrak{g}(\!(t)\!),\C[\mathcal{L}R_+])\simeq H^\bullet(\mathfrak{g}[\![t]\!],M^{\mathfrak{g},\mathfrak{p}}_+)/(\mathrm{Im}\partial+\mathbb{C}).
\end{equation}

Replacing $\mathfrak{g}, \mathfrak{r}_+$ by $\mathfrak{g}[\![t]\!], \mathfrak{r}_+[\![t]\!]$, respectively in the proof of Lemma~\ref{lem:coinduced_finite}, we have $M^{\mathfrak{g},\mathfrak{p}}_+\simeq \operatorname{Coind}^{\mathfrak{g}[\![t]\!]}_{\mathfrak{p}_-[\![t]\!]}(\C)$ as $\mathfrak{g}[\![t]\!]$-modules. By using Shapiro's lemma (see e.g. \cite[Section 1.5.4]{Fuchs}), we obtain
\[
    H^\bullet(\mathfrak{g}[\![t]\!],M^{\mathfrak{g},\mathfrak{p}}_+)
    \simeq H^\bullet(\mathfrak{g}[\![t]\!],\operatorname{Coind}^{\mathfrak{g}[\![t]\!]}_{\mathfrak{p}_-[\![t]\!]}(\C))
    \simeq H^\bullet(\mathfrak{p}_-[\![t]\!],\C).
\]

Now consider the Hochschild--Serre spectral:
\[
    E^{p,q}_2=H^p(\mathfrak{l}[\![t]\!],H^q(\mathfrak{r}_-[\![t]\!],\C))\Longrightarrow H^{p+q}(\mathfrak{p}_-[\![t]\!],\C).
\]
Let $\mathfrak{h}^\perp_{\Delta^0}$ be an abelian Lie subalgebra of $\mathfrak{h}$ defined by
\[
    \mathfrak{h}^\perp_{\Delta^0}=\{h\in\mathfrak{h}\mid \alpha(h)=0\ (\forall\alpha\in\Delta^0)\},
\]
Since $\mathfrak{h}^\perp_{\Delta^0}$ defines an inner grading (\cite[Chapter~1, \S~5.2]{Fuchs}) on $\mathfrak{l}[\![t]\!]$ and $H^q(\mathfrak{r}_-[\![t]\!],\C)$, we obtain
\[
    H^p(\mathfrak{l}[\![t]\!],H^q(\mathfrak{r}_-[\![t]\!],\C))\simeq H^p(\mathfrak{l}[\![t]\!],H^q(\mathfrak{r}_-[\![t]\!],\C))_0,
\]
where the right hand side is the $p$-th cohomology group of the subcomplex on which $\mathfrak{h}^\perp_{\Delta^0}$ acts as $0$. By construction, we have $\mathfrak{l}[\![t]\!]_0=\mathfrak{l}[\![t]\!]$ and $H^q(\mathfrak{r}_-[\![t]\!],\C)_0=\C\delta_{q,0}$. Thus, this spectral sequence collapses at the $E_2$-page, and hence
\[
    H^p(\mathfrak{p}_-[\![t]\!],\C)\simeq H^p(\mathfrak{l}[\![t]\!],\C).
\]

The resulting isomorphism $\mu\colon H^\bullet(\mathfrak{g}[\![t]\!],M^{\mathfrak{g},\mathfrak{p}}_+)\to H^\bullet(\mathfrak{l}[\![t]\!],\mathbb{C})$ is induced by the composition of natural morphisms 
$$\mathrm{Sym}^\bullet(\Pi \mathfrak{l}[\![t]\!])\hookrightarrow \mathrm{Sym}^\bullet(\Pi \mathfrak{g}[\![t]\!])\rightarrow M^{\mathfrak{g},\mathfrak{p}}_+\twoheadrightarrow \C.$$

The following statement will be more useful in what follows:
\begin{lemma}\label{lem:comparison}
    If a cocycle $\varphi\in C^\bullet_{\mathrm{loc}}(\mathfrak{g}(\!(t)\!),\C[\mathcal{L}R_+])$ vaniches on $\mathfrak{l}(\!(t)\!)$, then its cohomology class $[\varphi]$ equals to $0$.
\end{lemma}

\begin{proof}
     Assume a cocycle $\varphi\in C^\bullet_\mathrm{loc}(\mathfrak{g}(\!(t)\!),\C[\mathcal{L}R_+])$ vanishes on $\mathfrak{l}(\!(t)\!)$. By \eqref{eq:qism}, there exists a cocycle $A\in C^\bullet(\mathfrak{g}[\![t]\!],M^{\mathfrak{g},\mathfrak{p}}_+)$ such that $\int Y(A,z)dz=\varphi$. The restriction of $A$ to $\mathfrak{l}[\![t]\!]$ is denoted by $\overline{A}$. Then, since $\int Y(\overline{A},z)dz=\varphi|_{\mathfrak{l}(\!(t)\!)}=0$, we have $\overline{A}\in\mathrm{Im} \partial$. Since $\mu$ preserves $\partial$, we have $\mu(A)=\partial h$ for some $h\in C^\bullet(\mathfrak{l}[\![t]\!],\mathbb{C})$. Since $\partial$ and $d$ commute and $\mu(A)$ is a cocycle, we have $\partial(dh)=0$. Furthermore, since the kernel of $\partial$ is $\mathbb{C}=C^0(\mathfrak{l}[\![t]\!],\mathbb{C})$, $dh$ must be $0$, that is, $h$ is a cocycle. Then since $\mu$ is quasi-isomorphism, there exists some cocycle $B\in C^\bullet(\mathfrak{g}[\![t]\!],M^{\mathfrak{g},\mathfrak{p}}_+)$ such that the cohomology class of $\mu(B)$ is equal to that of $h$. Thus, $A$ and $\partial B$ are equivalent, and hence the cohomology class of $\varphi$ is equal to $0$.
\end{proof}

For $u_1,u_2\in\mathfrak{l}$ and $m,n\in\mathbb{Z}$, we have 
\begin{align*}
(\rho^R_{\mathfrak{p},\mathrm{loop}})^*(\omega)(u_1 t^m, u_2 t^n) &= m\delta_{m+n,0}\sum_{\alpha \in \Delta_+'}(-1)^{\overline{\alpha}}c_{\alpha, u_1}^\beta c_{\beta, u_2}^\alpha\\
&= m\delta_{m+n,0}\operatorname{Str}_{\mathfrak{r}_+}(\operatorname{ad}u_1\operatorname{ad}u_2)\\
&=m\delta_{m+n,0}\kappa_c'(u_1|u_2)\\
&=i_*(\sigma)(u_1t^m,u_2t^n)
\end{align*}
since
\begin{align*}
\kappa_\mathfrak{g}(u_1|u_2) = \kappa_\mathfrak{l}(u_1|u_2) + 2 \operatorname{Str}_{\mathfrak{r}_+}(\operatorname{ad}u_1\operatorname{ad}u_2).
\end{align*}
Therefore, by Lemma \ref{lem:comparison}, we have obtained a lift in the middle of \eqref{eq:desired commutative diagram} and thus a vertex superalgebra homomorphism $V^{\kappa_c'}(\mathfrak{g}) \rightarrow M^{\mathfrak{g},\mathfrak{p}}$, which we denote by $\widehat{\rho}_\mathfrak{p}$. 

Then there exist $B_u^\mathfrak{p} \in M^{\mathfrak{g},\mathfrak{p}}_+[1]$ ($u \in \mathfrak{g}$) such that 
$$\widehat{\rho}_\mathfrak{p} (u(z))=\ \NO{\rho^R_{\mathfrak{p},\mathrm{loop}}(u(z))}+B^\mathfrak{p}_u(z).$$
Define the root lattice grading on $C^\bullet_\mathrm{loc}(\mathfrak{g}(\!(t)\!), \C[\mathcal{L}R_+])$ by
\begin{align}\label{eq:wt_degree}
\deg a^*_{\alpha,n} = -\alpha,\quad
\deg \psi^*_{\alpha,n} = -\alpha,\quad
\deg1 = 0.
\end{align}
Then we can check that the differential preserves this grading and $\omega, i_*(\sigma)$ are homogeneous. Thus $\deg B_{e_\alpha}^\mathfrak{p} = \alpha$, $\deg B_{u}^\mathfrak{p} = 0$ and $\deg B_{f_\alpha}^\mathfrak{p} = -\alpha$. The conformal grading condition forces that $B_{e_\alpha}^\mathfrak{p} = B_{u}^\mathfrak{p}  = 0$ for $\alpha \in \Delta_+'$ and $u \in \mathfrak{l}$, and $B_{f_\alpha}^\mathfrak{p}$ has the form
\begin{align*}
B_{f_\alpha}^\mathfrak{p} = c_\alpha^\mathfrak{p}\partial a^*_\alpha + \sum_{\beta < \alpha}B_{\alpha, \beta}^\mathfrak{p}\partial a^*_\beta
\end{align*}
for some $c_\alpha^\mathfrak{p} \in \C$ and polynomials $B_{\alpha, \beta}^\mathfrak{p}$ in $a^*_\gamma$ ($\gamma \in \Delta_+'$) such that $\deg B_{\alpha, \beta}^\mathfrak{p} = \beta - \alpha >0$. Therefore $\widehat{\rho}_\mathfrak{p}$ satisfies the desired properties. This completes the proof of Theorem~\ref{thm:Wakimoto_critical}.  

Applying Theorem~\ref{thm:Wakimoto_critical} to the case of $\mathfrak{p}=\mathfrak{b}$, we have the following:
\begin{corollary}\label{cor:Wakimoto_critical}
There exists a vertex superalgebra homomorphism
\begin{align*}
\widehat{\rho} \colon V^{\kappa_c}(\mathfrak{g}) \rightarrow M^{\mathfrak{g}}
\end{align*}
such that
\begin{align*}
&\widehat{\rho}(e_i(z)) = a_{\alpha_i}(z) + \sum_{\beta > \alpha_i}\NO{P_{\alpha_i, \beta}(a^*(z))a_\beta(z)},\\
&\widehat{\rho}(h_i(z)) = -\sum_{\beta \in \Delta_+}\beta(h_i)\NO{a^*_\beta(z)a_\beta(z)},\\
&\widehat{\rho}(f_i(z)) = \sum_{\beta \in \Delta_+}\NO{Q_{\alpha_i,\beta}(a^*(z))a_\beta(z)} + c_i\partial a^*_{\alpha_i}(z)
\end{align*}
for some $c_i \in \C$, where $\{e_i, h_i, f_i\}_{i \in I}$ is the Chevalley generators of $\mathfrak{g}$.
\begin{proof}
In Theorem \ref{thm:Wakimoto_critical} for $\mathfrak{p} = \mathfrak{b}$, $\kappa_c'$ is equal to $\kappa_c = \kappa_{\mathfrak{g}, c}$ since $\kappa_\mathfrak{h} = 0$. Moreover, the conditions on $B_{f_i}^{\mathfrak{b}}$ in the proof of Theorem \ref{thm:Wakimoto_critical} forces that $B_{f_i}^{\mathfrak{b}}$ is proportional to $\partial a^*_{\alpha_i}$. This proves the assertion.
\end{proof}
\end{corollary}

\subsection{Deforming to other levels}
In this subsection, we deform the homomorphism $\hat{\rho}^{\kappa_c'}_\mathfrak{p}$ in \ref{thm:Wakimoto_critical} to any levels $\kappa$. The homomorphism $\hat{\rho}^{\kappa_c'}_\mathfrak{p}$ can be viewed as an affinization of the infinitesimal action $\rho_\mathfrak{p}$ on $P_-\backslash G$. The following discussion develops its counterpart for that $\rho_\mathfrak{r}$ on $R_-\backslash G$, which provides a level deformation.

\begin{theorem}
Let $\kappa$ be an even invariant bilinear form on $\mathfrak{g}$. There exists a vertex superalgebra homomorphism
\begin{align*}
\widehat{\rho}^{\kappa}_\mathfrak{r} \colon V^{\kappa}(\mathfrak{g}) \rightarrow M^{\mathfrak{g},\mathfrak{p}} \otimes V^{\kappa-\kappa_c'}(\mathfrak{l}) 
\end{align*}
such that
\begin{equation}\label{eq:para_Wakimoto_formulae}
\begin{array}{l}
\displaystyle \widehat{\rho}^\kappa_\mathfrak{r} (e_\alpha(z)) = a_{\alpha}(z) + \sum_{\beta > \alpha}\NO{P_{\alpha,\beta}^{\mathfrak{p}}(a^*(z))a_\beta(z)},\\
\displaystyle \widehat{\rho}^\kappa_\mathfrak{r}(u(z)) = \sum_{\alpha, \beta \in \Delta_+'}c_{\alpha, u}^\beta\NO{a^*_\beta(z)a_\alpha(z)} + \widetilde{u}(z),\\
\displaystyle \widehat{\rho}^\kappa_\mathfrak{r} (f_\alpha(z)) = \sum_{\beta \in \Delta_+'}\NO{Q_{\alpha,\beta}^{\mathfrak{p}}(a^*(z))a_\beta(z)} + (c_\alpha^\mathfrak{p} + (\kappa-\kappa_c)(e_\alpha|f_\alpha))\partial a^*_\alpha(z)\\
\displaystyle \hspace{20mm}+ \sum_{\beta < \alpha}\widetilde{B}_{\alpha, \beta}^\mathfrak{r}(z)\partial a^*_\beta(z) + \sum_{j \in I'}F_{\alpha, j}^{\mathfrak{r}}(a^*(z))\widetilde{u}_j(z)
\end{array}
\end{equation}
for some polynomials $\widetilde{B}_{\alpha,\beta}^\mathfrak{p}$ in $a^*_\gamma$ ($\gamma \in \Delta_+'$), where $\{u_j\}_{j \in I'}$ is a basis of $\mathfrak{l}$ and $\widetilde{u}(z)$ denotes the field on $V^{\kappa-\kappa_c'}(\mathfrak{l}) $ corresponding to $u(z)$ for $u \in \mathfrak{l}$.

\end{theorem}

\begin{proof}
    We already have the homomorphism $\rho^R_{\mathfrak{r},\mathrm{loop}}\colon\mathfrak{g}(\!(t)\!)\to\Vect(\mathcal{L}R_+)\oplus\mathbb{C}[\mathcal{L}R_+]\widehat{\otimes}\mathfrak{l}(\!(t)\!)$ of Lie superalgebras in \eqref{eq:action on LR_- backslash G}. Consider the completed mode algebra
    \[
        \widetilde{U}(M^{\mathfrak{g},\mathfrak{p}}\otimes V^{\kappa-\kappa_c'}(\mathfrak{l}))
        \simeq
        \widetilde{\mathcal{A}}^{\mathfrak{g},\mathfrak{p}}\widehat{\otimes}\widetilde{U}(\widehat{\mathfrak{l}})_{\kappa-\kappa_c'},
    \]
    where $\widetilde{U}(\mathfrak{l})_{\kappa-\kappa'_c}$ denotes the quotient of the completed universal enveloping algebra by the ideal generated by $\mathbf{1}-1$ and $\widehat{\otimes}$ denotes the completed tensor product. We equip $M^{\mathfrak{g},\mathfrak{p}}\otimes V^{\kappa-\kappa_c'}(\mathfrak{l})$ with the conformal grading induced by those of its tensor factors. We denote by $(M^{\mathfrak{g},\mathfrak{p}}\otimes V^{\kappa-\kappa_c'}(\mathfrak{l}))_0$ and $(M^{\mathfrak{g},\mathfrak{p}}\otimes V^{\kappa-\kappa_c'}(\mathfrak{l}))_{\leq 1}$ the subspaces of conformal weights zero and at most one, respectively. Then we introduce the Lie subsuperalgebras of $\widetilde{U}(M^{\mathfrak{g},\mathfrak{p}}\otimes V^{\kappa-\kappa'_c}(\mathfrak{l}))$ by 
    
    \begin{align*}
    &\widetilde{U}(M^{\mathfrak{g},\mathfrak{p}}\otimes V^{\kappa-\kappa'_c}(\mathfrak{l}))_0=\left\{\int P[z]z^ndz\mid P\in M^{\mathfrak{g},\mathfrak{p}}_+,\ n\in \Z\right\}\simeq \widetilde{U}(M^{\mathfrak{g},\mathfrak{p}}_+),\\ 
    &\widetilde{U}(M^{\mathfrak{g},\mathfrak{p}}\otimes V^{\kappa-\kappa'_c}(\mathfrak{l}))_{\leq 1}=\left\{\int P[z]z^ndz\mid P\in \bigl(M^{\mathfrak{g},\mathfrak{p}}\otimes V^{\kappa-\kappa'_c}(\mathfrak{l})\bigr)_{\leq1},\ n\in \Z\right\}.    
    \end{align*}

    Then $\widetilde{U}(M^{\mathfrak{g},\mathfrak{p}}\otimes V^{\kappa-\kappa'_c}(\mathfrak{l}))_0$ is isomorphic to $\mathbb{C}(\mathcal{L}R_+)$ and $\widetilde{U}(M^{\mathfrak{g},\mathfrak{p}}\otimes V^{\kappa-\kappa'_c}(\mathfrak{l}))_{\leq 1}$ is isomorphic to the quotient of $\widetilde{\mathcal{A}}^{\mathfrak{g},\mathfrak{p}}_{\leq 1}\oplus \mathbb{C}[\mathcal{L}R_+]\widehat{\otimes}\widehat{\mathfrak{l}}$ by the ideal $\mathbb{C}[\mathcal{L}R_+]$, that is, $\widetilde{U}(M^{\mathfrak{g},\mathfrak{p}}\otimes V^{\kappa-\kappa'_c}(\mathfrak{l}))_{\leq 1}\simeq \widetilde{\mathcal{A}}^{\mathfrak{g},\mathfrak{p}}_{\leq 1}\otimes \mathbb{C}[\mathcal{L}R_+]\widehat{\otimes}\mathfrak{l}(\!(t)\!)$ as a vector superspace. Thus, we have the following diagram:
    \[
        \begin{tikzcd}[column sep=1.5em]
            0 \ar[r] &\mathbb{C}[\mathcal{L}R_+] \ar[r] & 
            \widetilde{U}(M^{\mathfrak{g},\mathfrak{p}}\otimes V^{\kappa-\kappa'_c}(\mathfrak{l}))_{\leq 1}
            \ar[r] & \Vect(\mathcal{L}R_+)\oplus\mathbb{C}[\mathcal{L}R_+]\widehat{\otimes}\mathfrak{l}(\!(t)\!) \ar[r] &0\\
            0  \ar[r] &\mathbb{C} \ar[r]\ar[u,"i"] & \widehat{\mathfrak{g}}_\kappa \ar[r]\ar[u,dashed] & \mathfrak{g}(\!(t)\!) \ar[r]\ar[u,"\rho^R_{\mathfrak{r},\mathrm{loop}}"] & 0,
        \end{tikzcd}
    \]
    where the first row is an exact sequence of Lie superalgebras and the second row is an exact sequence by definition.
    
    Let $\omega_\kappa$ (resp.\ $\sigma_\kappa$) be the $2$-cocycle corresponding to the first row (resp.\ the second row). To begin with, we show that $[(\rho^R_{\mathfrak{r},\mathrm{loop}})^*\omega_\kappa]=[i_*\sigma_\kappa]$. In the same way to Lemma~\ref{lem:local cocycles}, we can check that $[(\rho^R_{\mathfrak{r},\mathrm{loop}})^*\omega_\kappa]$ and $[i_*\sigma_\kappa]$ are contained in $C^\bullet_\mathrm{loc}(\mathfrak{g}(\!(t)\!),\mathbb{C}[\mathcal{L}R_+])$. Thus, by Lemma~\ref{lem:comparison}, it suffices to show that $(\rho^R_{\mathfrak{r},\mathrm{loop}})^*\omega_\kappa=i_*\sigma_\kappa$ on $\mathfrak{l}(\!(t)\!)$.
    \begin{align*}
        (\rho^R_{\mathfrak{r},\mathrm{loop}})^*\omega_\kappa(u_1t^m,u_2t^n)
        &=m\delta_{m+n,0}(\kappa_c'(u_1|u_2) + (\kappa-\kappa_c')(u_1|u_2))\\
        &=m\delta_{m+n,0}\kappa(u_1|u_2)\\
        &=i_*\sigma_\kappa(u_1(z),u_2(w))
    \end{align*}
    for $u_1,u_2\in\mathfrak{l}$ and $m,n\in\mathbb{Z}$.
    
    Thus, there exists $\gamma\in C^1_\mathrm{loc}(\mathfrak{g}(\!(t)\!),\mathbb{C}[\mathcal{L}R_+])$ such that $i_*\sigma_\kappa=(\rho^R_{\mathfrak{r},\mathrm{loop}})^*\omega_\kappa+d\gamma$. By considering the conformal weights and root lattice degrees, we have
    \[
        \gamma(e_\alpha(z))=\gamma(u(z))=0,\quad \gamma(f_\alpha(z))=c^\mathfrak{r}_\alpha\partial a^*_\alpha[z]+\sum_{\beta<\alpha}\NO{\widetilde{B}^\mathfrak{r}_{\alpha,\beta}[z]\partial a^*_\beta[z]},
    \]
    for some $c^\mathfrak{r}_\alpha\in\mathbb{C}$ and polynomials $\widetilde{B}^\mathfrak{r}_{\alpha,\beta}$ in $a^*_{\gamma,0}$ ($\gamma\in\Delta'_+$) such that $\deg\widetilde{B}^\mathfrak{r}_{\alpha,\beta}=\beta-\alpha$. Now, we determine the constants $c^\mathfrak{r}_\alpha$. By Theorem~\ref{thm:Wakimoto_critical}, we have
    \[
        (\rho^R_{\mathfrak{r},\mathrm{loop}})^*\omega_\kappa(e_\alpha(z),f_\alpha(w))=(\kappa'_c(e_\alpha,f_\alpha)-c^\mathfrak{p}_\alpha)\partial_w\delta(z-w).
    \]
    Since $\widetilde{B}^\mathfrak{r}_{\alpha,\beta}$ consists of $a^*_{\gamma,0}$ for $\gamma<\alpha$, we have $\rho^R_{\mathfrak{r},\mathrm{loop}}(e_\alpha(z))\widetilde{B}^\mathfrak{r}_{\alpha,\beta}[w]=0$, and hence $\rho^R_{\mathfrak{r},\mathrm{loop}}(e_\alpha(z))\gamma(f_\alpha(w))=c^\mathfrak{r}_\alpha\partial_w\delta(z-w)$. By the above argument, we have
    \begin{align*}
        \bigl((\rho^R_{\mathfrak{r},\mathrm{loop}})^*\omega_\kappa+d\gamma\bigr)(e_\alpha(z),f_\alpha(w))
        =(\kappa'_c(e_\alpha,f_\alpha)-c^\mathfrak{p}_\alpha+c^\mathfrak{r}_\alpha)\partial_w\delta(z-w).
    \end{align*}
    Thus, we have $c^\mathfrak{r}_\alpha=c^\mathfrak{p}_\alpha+(\kappa-\kappa'_c)(e_\alpha,f_\alpha)$. It follows that $\widehat{\rho}^\kappa_{\mathfrak{r}}(v(z))=\NO{\rho^R_{\mathfrak{r},\mathrm{loop}}(v(z))}+\gamma(v(z))$ ($v\in\mathfrak{g}$) is the desired homomorphism of Lie superalgebras.
\end{proof}

Let $\pi^\kappa$ be the Heisenberg vertex algebra generated by $b_i(z)$ for $i = 1, \ldots, \dim\mathfrak{h}$ with the OPE relations
\begin{align*}
b_i(z)b_j(w) \sim \frac{\kappa(h_i|h_j)}{(z-w)^2},\quad
i, j = 1, \ldots, \dim\mathfrak{h}.
\end{align*}

\begin{corollary}\label{cor:Wakimoto_general}
There exists a vertex superalgebra homomorphism
\begin{align*}
\widehat{\rho}^\kappa \colon V^\kappa(\mathfrak{g}) \rightarrow M^\mathfrak{g} \otimes \pi^{\kappa-\kappa_c}
\end{align*}
such that
\begin{align*}
&\widehat{\rho}^\kappa(e_i(z)) = a_{\alpha_i}(z) + \sum_{\beta > \alpha_i}\NO{P_i^{\beta}(a^*(z))a_\beta(z)},\\
&\widehat{\rho}^\kappa(h_i(z)) = -\sum_{\beta \in \Delta_+}\beta(h_i)\NO{a^*_\beta(z)a_\beta(z)} + b_i(z),\\
&\widehat{\rho}^\kappa(f_i(z)) = \sum_{\beta \in \Delta_+}\NO{Q_i^\beta(a^*(z))a_\beta(z)} + (c_i+(\kappa-\kappa_c)(e_i|f_i))\partial a^*_{\alpha_i}(z) + a^*_{\alpha_i}(z)b_i(z).
\end{align*}
\end{corollary}

Given $\xi \in \mathfrak{h}^*$, let $\pi^\kappa_\xi$ be the Fock $\pi^\kappa$-module generated by $|\xi\rangle$ with the relations
\begin{align*}
b_{i, (n)}|\xi\rangle = \delta_{n, 0}\,(\alpha_i|\xi)\,|\xi\rangle,\quad
n \geq 0,
\end{align*}
where $(\cdot|\cdot)$ is the inner product of $\mathfrak{h}^*$ induced from the normalized invariant bilinear form on $\mathfrak{g}$ such that the length of longest roots in $\mathfrak{g}$ is equal to $2$. By Theorem \ref{cor:Wakimoto_general},
\begin{align*}
\mathbb{W}^\kappa(\xi) \coloneqq M^\mathfrak{g} \otimes \pi^{\kappa-\kappa_c}_\xi
\end{align*}
has a structure of $V^\kappa(\mathfrak{g})$-module, which we call the Wakimoto module of $V^\kappa(\mathfrak{g})$ with the highest weight $\xi$. More generally, given any $V^{\kappa-\kappa_c'}(\mathfrak{l})$-module $N$,
\begin{align*}
\mathbb{W}^\kappa_\mathfrak{p}(N) \coloneqq M^{\mathfrak{g}, \mathfrak{p}} \otimes N
\end{align*}
has a structure of $V^\kappa(\mathfrak{g})$-module, which we call the generalized Wakimoto module of $V^\kappa(\mathfrak{g})$ corresponding to $N$. Set $\mathbb{W}^\kappa = \mathbb{W}^\kappa(0)$ and $\mathbb{W}^\kappa_\mathfrak{p} = \mathbb{W}^\kappa_\mathfrak{p}(V^{\kappa-\kappa_c'}(\mathfrak{l}))$.

\begin{proposition}\label{prop:Wakimoto_inj}
The map $\widehat{\rho}^\kappa_\mathfrak{r} \colon V^\kappa(\mathfrak{g}) \rightarrow \mathbb{W}^\kappa_\mathfrak{p}$ is injective for any $\kappa$.
\begin{proof}
Suppose that $V$ is a $\Z_{\geq0}$-graded vertex superalgebra PBW generated by a subset $S(V)$ which consists of finitely many homogeneous elements with respect to the conformal grading on $V$. Denote by $S(V)_n = \{A \in S(V)\mid \Delta(A) = n\}$ for $n \in \Z$ and set $R(V)_n = \sum_{A \in S(V)_n}\C[\partial]\otimes A \subset V$. Define a filtration on $V$ by
\begin{align*}
F_n(V) = \sum_{m_1 + \cdots + m_s \leq n}\NO{R(V)_{m_1} \cdots R(V)_{m_s}},\quad
n \in \Z.
\end{align*}
Then $\{F_n(V)\}_n$ induces a Poisson vertex superalgebra structure \cite{Li, Arakawa12-2} on the associated graded superspace
\begin{align*}
\operatorname{gr}_F(V) = \bigoplus_{n \in \Z} F_n(V)/F_{n-1}(V).
\end{align*}
Apply for $V = V^\kappa(\mathfrak{g}), \mathbb{W}^\kappa_\mathfrak{p}$ with $S(V) = \{u\}_{u \in \mathfrak{g}}, \{a_\alpha, a^*_\alpha\}_{\alpha \in \Delta_+'}\sqcup\{u\}_{u \in \mathfrak{l}}$ respectively. Then $\widehat{\rho}^\kappa_\mathfrak{r}$ yields the maps between the associated Poisson vertex superalgebras
\begin{align*}
\operatorname{gr}_F\widehat{\rho}^\kappa_\mathfrak{r} \colon \operatorname{gr}_F(V^\kappa(\mathfrak{g})) \rightarrow \operatorname{gr}_F(\mathbb{W}^\kappa_\mathfrak{p}).
\end{align*}
We can prove the injectivity of $\operatorname{gr}_F\widehat{\rho}^\kappa_\mathfrak{r}$ in the same way as in the proof of Proposition \ref{prop:finite_injective}: Define a partial order on the generating set of $\operatorname{gr}_F(\mathbb{W}^\kappa_\mathfrak{p})$ by
\begin{align*}
u > a_\alpha> a_\beta > a^*_\beta > a^*_\alpha,\quad
u \in \mathfrak{l},\quad
\alpha > \beta
\end{align*}
and extend these orders to monomials in $\operatorname{gr}_F(\mathbb{W}^\kappa_\mathfrak{p})$ lexicographically. Then the leading terms of $\operatorname{gr}_F\widehat{\rho}^\kappa_\mathfrak{r}(e_\alpha)$, $\operatorname{gr}_F\widehat{\rho}^\kappa_\mathfrak{r}(u)$, $\operatorname{gr}_F\widehat{\rho}^\kappa_\mathfrak{r}(f_\alpha)$ ($\alpha \in \Delta_+', u \in \mathfrak{l}$) are equal to $a_\alpha$, $u$, $a^*_\alpha h_\alpha$ respectively. Thus $\operatorname{gr}_F\widehat{\rho}^\kappa_\mathfrak{r}$ is injective and so is $\widehat{\rho}^\kappa_\mathfrak{r}$.
\end{proof}
\end{proposition}

\subsection{Examples}\label{sec:Wakimoto_examples}
We give the Wakimoto realizations corresponding to Example \ref{sec:finite_examples}.\\
(1) $\mathfrak{g} = \mathfrak{sl}_2$. Let $k = \frac{1}{2}\kappa(\alpha|\alpha)$ and set $a(z) = a_{\alpha}(z)$, $a^*(z) = a^*_{\alpha}(z)$ and $b(z) = b_1(z)$. Then $\widehat{\rho}^\kappa \colon V^\kappa(\mathfrak{sl}_2) \rightarrow \mathbb{W}^\kappa$ is given by
\begin{align*}
&e(z)\mapsto a(z),\quad
h(z)\mapsto -2\NO{a^*(z)a(z)} + b(z),\\
&f(z)\mapsto -\NO{a^*(z)^2 a(z)} + k\partial_z a^*(z) + a^*(z)b(z).
\end{align*}
This realization is obtained in \cite{Wakimoto}. For $k\neq -2$, we have
\begin{align*}
L_\mathrm{sug}(z)\mapsto \ \NO{\partial_z a^*(z) a(z)} + \frac{1}{2(k+2)}\left(\frac{1}{2}\NO{b(z)^2} - \partial_z b(z)\right).
\end{align*}
(2) $\mathfrak{g} = \mathfrak{gl}_{1|1}$. There exist $k, k' \in \C$ such that $\kappa = k \kappa_1 + k' \kappa_2$ where we set
\begin{align*}
\kappa_1(u|v) = \operatorname{Str}_{\C^{1|1}}(u v),\quad
\kappa_2(u|v) = -\frac{1}{2}\operatorname{Str}_{\mathfrak{gl}_{1|1}}(\operatorname{ad}u\operatorname{ad}v).
\end{align*}
Set $\phi(z) = a_{\alpha}(z)$ and $\phi^*(z) = a^*_{\alpha}(z)$. Then $\widehat{\rho}^\kappa \colon V^\kappa(\mathfrak{gl}_{1|1}) \rightarrow \mathbb{W}^\kappa$ is given by
\begin{align*}
&e(z)\mapsto \phi(z),\quad
f(z)\mapsto k \partial_z \phi^*(z) + \phi^*(z)(b_1(z)+b_2(z)),\\
&h_1(z)\mapsto = -\NO{\phi^*(z)\phi(z)} + b_1(z),\quad
h_2(z)\mapsto \ \NO{\phi^*(z)\phi(z)} + b_2(z),
\end{align*}
This realization is obtained in \cite[Proposition 2.1]{CGN}. For $k\neq0$, we have
\begin{align*}
\L_\mathrm{sug}(z)\mapsto& \NO{\partial_z \phi^*(z) \phi(z)} + \frac{1-k'}{k}\NO{\left(b_1(z) + b_2(z)\right)^2}\\
&\hspace{1cm}+\frac{1}{2k}\left(\NO{b_1(z)^2} - \NO{b_2(z)^2} + \partial_z b_1(z)+ \partial_z b_2(z)\right).
\end{align*}
(3) $\mathfrak{g} = \mathfrak{osp}_{1|2}$. Let $k=\frac{1}{2}\kappa(2\alpha|2\alpha)$ and set $\phi(z) = a_{\alpha}(z)$, $\phi^*(z) = a^*_{\alpha}(z)$, $a(z) = a_{2\alpha}(z)$, $a^*(z) = a^*_{2\alpha}(z)$ and $b(z) = 2 b_1(z)$. Then $\widehat{\rho}^\kappa \colon V^\kappa(\mathfrak{osp}_{1|2}) \rightarrow \mathbb{W}^\kappa$ is given by
\begin{align}\label{eq: Wakimoto for osp12}
\begin{split}
&e_{\alpha}(z)\mapsto \phi(z) - \phi^*(z)a(z),\quad
e_{2\alpha}(z)\mapsto  a(z)\\
&h(z)\mapsto  -\NO{\phi^*(z)\phi(z)}-2\NO{a^*(z)a(z)} + b(z),\\
&f_{\alpha}(z)\mapsto a^*(z)\phi(z)-\NO{\phi^*(z)a^*(z)a(z)} + (2k+1)\partial_z \phi^*(z) + \phi^*(z)b(z),\\
&f_{2\alpha}(z)\mapsto -\NO{a^*(z)^2 a(z)} -\NO{a^*(z)\phi^*(z)\phi(z)} + k\partial_z a^*(z) \\
&\hspace{20mm}-(k+1)\NO{\phi^*(z)\partial_z \phi^*(z)} + a^*(z)b(z),
\end{split}
\end{align}
This realization is obtained in \cite{BO, ERS}. For $k\neq-\frac{3}{2}$, we have 
\begin{align*}
L_\mathrm{sug}(z)\mapsto\ \NO{\partial \phi^*(z) \phi(z)} + \NO{\partial a^*(z) a(z)} + \frac{1}{2(2k+3)}\left(\NO{b(z)^2} - \partial_z b(z)\right).
\end{align*}

\subsection{Conformal structure}
In this subsection, we determine the imege of the Virasoro field $L_\mathrm{sug}(z)$ under $\widehat{\rho}^\kappa$.

\begin{proposition}\label{prp:conformal vector}
    For $\kappa\neq \kappa_c$, we have
    \[
        \widehat{\rho}^{\kappa}(L_{\mathrm{sug}}(z))=\sum_{\alpha\in\Delta_+}\NO{(\partial a^*_\alpha(z))a_\alpha(z)}+\frac{1}{2}\sum_i b_i(z)b^i(z)-\partial\rho(z),
    \]
    where $\{b_i\}$ is a basis of $\mathfrak{h}$ and $\{b^i\}$ is the basis of $\mathfrak{h}$ determined by $(\kappa-\kappa_c)(b_i,b^j)=\delta^j_i$, and $\rho$ is an element of $\mathfrak{h}$ corresponding to the Weyl vector via $\kappa-\kappa_c$.
\end{proposition}

Before proving this claim, we prepare the following lemma:
\begin{lemma}\label{lem:commutants}
    The subspace of $\mathbb{W}^\kappa$ invariant under the subalgebra $\mathfrak{n}[\![t]\!]\oplus\mathfrak{h}\subset\widehat{\mathfrak{g}}_\kappa$ coincides with $\pi^{\kappa-\kappa_c}$.
\end{lemma}

\begin{proof}
    The proof is same as \cite[Lemma~9.1]{Frenkel}.
\end{proof}

\begin{proof}[Proof of Proposition~\ref{prp:conformal vector}]
    Note that $V^\kappa(\mathfrak{g})$ and $\mathbb{W}^\kappa$ have $\mathbb{Z}_{\geq 0}$-grading and the root lattice grading, and $\widehat{\rho}^\kappa$ preserves these gradings.
    
    For simplicity, we omit $\widehat{\rho}^\kappa$ here. First, we prove that $e_{\alpha,-1}$ is primary of weight $1$ with respect to $L_{M^\mathfrak{g}}(z)$. Since the $\mathbb{Z}_{\geq 0}$-grading of $e_{\alpha,-1}$ is $1$, we have
    \[
        L_{M^\mathfrak{g},0}e_{\alpha,-1}=e_{\alpha,-1},
        \quad
        L_{M^\mathfrak{g},n}e_{\alpha,-1}=0\quad (n\geq 2).
    \]
    Since the $\mathbb{Z}_{\geq 0}$-grading of $L_{M^\mathfrak{g},1}$ is $-1$, $L_{M^\mathfrak{g},1}e_{\alpha,-1}$ is contained in $M^\mathfrak{g}_+=\mathbb{C}[a^*_{\alpha,0}]_{\alpha\in\Delta_+}$. But since the root lattice grading of $L_{M^\mathfrak{g}}(z)$ is $0$, that of $L_{M^\mathfrak{g},1}e_{\alpha,-1}$ is $\alpha$. Thus, we have $L_{M^\mathfrak{g},1}e_{\alpha,-1}=0$. 

    It is known that $e_{\alpha,-1}$ is primaty of weight $1$ with respect to $L_{\mathrm{sug}}(z)$. Thus, we find that $L_{\mathrm{sug},-2}-L_{M^\mathfrak{g},-2}$ is $\mathfrak{n}[\![t]\!]$-invariant. Furthermore, both root lattice gradings of $L_{\mathrm{sug},-2}$ and $L_{M^\mathfrak{g},-2}$ are $0$ and hence $L_{\mathrm{sug},-2}-L_{M^\mathfrak{g},-2}$ is $\mathfrak{h}$-invariant. Therefore, by Lemma~\ref{lem:commutants}, we have
    \[
        L_{\mathrm{sug},-2}-L_{M^\mathfrak{g},-2}\in\pi^{\kappa-\kappa_c}.
    \]
    Next we determine the remaining terms of $L_\mathrm{sug}(z)$.
     Recall that $h_i(z)$ is of the form
    \[
        h_i(z)=-\sum_{\alpha\in\Delta_+}\alpha(h_i)\NO{a^*_\alpha(z)a_\alpha(z)}+b_i(z).
    \]
    Using the OPE:
    \begin{align*}
        &\NO{(\partial a^*_\alpha(z))a_\alpha(z)}\NO{a^*_\beta(w)a_\beta(w)}\\
        &\sim \delta_{\alpha,\beta}
        \left(
        \frac{1}{z-w}\NO{(\partial a^*_\alpha(z))a_\alpha(w)}+
        \frac{(-1)^{\bar{\alpha}}}{(z-w)^2}\NO{a_\alpha(z)a^*_\alpha(w)}+\frac{(-1)^{\bar{\mathrm{\alpha}}}}{(z-w)^3}\right)\\
        &\sim \delta_{\alpha,\beta}
        \left(
        \frac{1}{z-w}\partial\NO{a^*_\alpha(w)a_\alpha(w)}
        +\frac{1}{(z-w)^2}\NO{a^*_\alpha(w)a_\alpha(w)}
        +\frac{(-1)^{\bar{\alpha}}}{(z-w)^3}
        \right),
    \end{align*}
    we have
    \begin{align*}
        L_{M^{\mathfrak{g}}}(z)h_i(w)
        &\sim \frac{1}{z-w}\partial h_i(w)+\frac{1}{(z-w)^2}h_i(w)\\
        &\quad -\frac{1}{z-w}\partial b_i(w)-\frac{1}{(z-w)^2}b_i(w)+\sum_{\alpha\in\Delta_+}\frac{(-1)^{\bar{\alpha}}\alpha(h_i)}{(z-w)^3}.
    \end{align*}
    Thus, we obtain
    \[
        L_{\mathrm{sug}}(z)=L_{M^{\mathfrak{g}}}(z)+\frac{1}{2}\sum_i\NO{b_i(z)b^i(z)}-\partial\rho(z).
    \]
\end{proof}

\section{Screening operators}\label{sec:screening operators}

Let $\kappa$ be an even invariant bilinear form on $\mathfrak{g}$. Set $k \in \C$ such that $\kappa(\theta|\theta) = 2k$ for a longest even root $\theta$ of $\mathfrak{g}$ unless $\mathfrak{g} = \mathfrak{gl}_{1|1}$. If $\mathfrak{g} = \mathfrak{gl}_{1|1}$, set $k, k' \in \C$ such that $\kappa = k \kappa_1 + k' \kappa_2$. Let $\Pi$ be the set of simple roots in $\Delta_+$ and $h^\vee$ be the dual Coxeter number of $\mathfrak{g}$, which satisfies that
\begin{align*}
(\kappa - \kappa_c)(\alpha_i|\lambda) = (k + h^\vee)(\alpha_i|\lambda),\quad
\alpha_i \in \Pi,\quad
\lambda \in \mathfrak{h}^*.
\end{align*}
Suppose that $k + h^\vee \neq 0$. Let $\mathrm{e}^{-\frac{b_i}{k+h^\vee}}(z)$ be an intertwining operator in $\binom{\pi_{\lambda-\alpha_i}}{\pi_{-\alpha_i}, \pi_\lambda}$ for $\alpha_i \in \Pi$ and $\lambda \in \mathfrak{h}^*$ defined by
\begin{align*}
\mathrm{e}^{-\frac{b_i}{k+h^\vee}}(z) = Y(|-\alpha_i\rangle, z) = T_{\alpha_i} \exp\left(\frac{1}{k+h^\vee}\sum_{n < 0}b_{i (n)}\frac{z^{-n}}{n}\right)\exp\left(\frac{1}{k+h^\vee}\sum_{n > 0}b_{i (n)}\frac{z^{-n}}{n}\right),
\end{align*}
where $T_{\alpha_i}$ is the shift operator such that $[T_{\alpha_i}, b_{j(n)}] = 0$ for all $j$ and $n \neq 0$. Define the screening operator $S_{\alpha_i} = \int S_{\alpha_i}(z)\ dz \colon \mathbb{W}^\kappa(\lambda) \rightarrow \mathbb{W}^\kappa(\lambda-\alpha_i)$ by
\begin{align}\label{eq:def_screening}
S_{\alpha_i}(z) = e^L_{\alpha_i}(z) \mathrm{e}^{-\frac{b_i}{k+h^\vee}}(z),
\end{align}
where
\begin{align*}
e^L_{\alpha_i}(z) = - a_{\alpha_i}(z) + \sum_{\beta > \alpha_i}\NO{P_{\alpha_i, \beta}^L(a^*)(z)a_\beta(z)}
\end{align*}
and $P_{\alpha_i, \beta}^L(x)$ is the polynomial in $\C[N_+]$ defined by \eqref{eq:left inverse action}. In case $\mathfrak{g} = \mathfrak{sl}_2$, using notations in Section \ref{sec:Wakimoto_examples}, we have
\begin{align*}
S_{\alpha}(z) = -a(z)\mathrm{e}^{-\frac{b}{k+2}}(z).
\end{align*}
Then it follows from \cite{Frenkel} that
\begin{align*}
0 \rightarrow V^\kappa(\mathfrak{sl}_2) \xrightarrow{\widehat{\rho}^\kappa} \mathbb{W}^\kappa \xrightarrow{S_\alpha} \mathbb{W}^\kappa(-\alpha) \rightarrow 0
\end{align*}
for $k +2 \notin \Q_{\geq0}$. In case $\mathfrak{g} = \mathfrak{gl}_{1|1}$, we have
\begin{align*}
S_{\alpha}(z) = -\phi(z)\mathrm{e}^{-\frac{b}{k}}(z)
\end{align*}
under the notations given in Section \ref{sec:Wakimoto_examples}. Then it follows from \cite{CGN} that
\begin{align*}
0 \rightarrow V^\kappa(\mathfrak{gl}_{1|1}) \xrightarrow{\widehat{\rho}^\kappa}{\rightarrow} \mathbb{W}^\kappa \xrightarrow{S_\alpha} \mathbb{W}^\kappa(-\alpha) \xrightarrow{S_\alpha} \mathbb{W}^\kappa(-2\alpha) \xrightarrow{S_\alpha} \cdots
\end{align*}
for $k \neq 0$. In case $\mathfrak{g}= \mathfrak{osp}_{1|2}$ with notations in Section \ref{sec:Wakimoto_examples}, we have
\begin{align*}
S_\alpha(z) = -\left(\phi(z) + \phi^*(z)a(z)\right)\mathrm{e}^{-\frac{2b}{2k+3}}(z).
\end{align*}
Then we also have:

\begin{proposition}
If $k + \frac{3}{2} \notin \Q_{\geq0}$, there exists a short exact sequence
\begin{align}\label{short exact sequence of wakimoto for osp}
0 \rightarrow V^k(\mathfrak{osp}_{1|2}) \xrightarrow{\widehat{\rho}^k} \mathbb{W}^k \xrightarrow{S_\alpha} \mathbb{W}^k(-\alpha) \rightarrow 0.
\end{align}
\end{proposition}
\proof
By using \eqref{eq: Wakimoto for osp12}, it is straightforward to show $S_\alpha\circ \widehat{\rho}^k=0$. Since $\widehat{\rho}^k$ is injective for all $k\in \C$ by Proposition \ref{prop:Wakimoto_inj}, it remains to show that $S_\alpha$ is surjective for $k + \frac{3}{2} \notin \Q_{\geq0}$.
Note that if $\mathbb{W}^k(\lambda)$ ($\lambda\in P$) contains a submodule $\mathcal{N}$, then $\mathcal{N}$ contains a highest weight vector $v$ of the affine Lie superalgebra $\widehat{\mathfrak{osp}}_{1|2,k}$ at level $k$. 
Then by considering the conformal weight $v$, we conclude that when $k + \frac{3}{2} \notin \Q_{\geq0}$, $\mathbb{W}^k(\lambda)$ is almost simple, i.e., an arbitrary nonzero submomodule $\mathcal{N}$ intersects with the lowest conformal weight subspace of $\mathbb{W}^k(\lambda)$ nontrivially.
On the other hand, the lowest conformal weight subspace of \eqref{short exact sequence of wakimoto for osp} is 
\begin{align}\label{finite}
0 \rightarrow \C \rightarrow \C[a_\alpha^*,a_{2\alpha}^*] \xrightarrow{S_\alpha} \C[a_\alpha^*,a_{2\alpha}^*]\otimes \C |-\alpha\rangle \rightarrow 0.
\end{align}
It is a short exact sequence of $\mathfrak{osp}_{1|2}$-modules and $S_\alpha$ acts as 
$$S_\alpha\colon G(a_\alpha^*,a_{2\alpha}^*)\mapsto \left(\frac{\partial}{\partial a_{\alpha}^*}+a_{\alpha}^*\frac{\partial}{\partial a_{2\alpha}^*}\right)G(a_\alpha^*,a_{2\alpha}^*)\otimes |-\alpha\rangle.$$
Then it is clear that the restriction $S_\alpha$ in \eqref{finite} is surjective and so is $S_\alpha$ in \eqref{short exact sequence of wakimoto for osp} for $k + \frac{3}{2} \notin \Q_{\geq0}$.
\endproof
\begin{theorem}\label{thm:injective_screening}
Let $\kappa$ be an even invariant bilinear form on $\mathfrak{g}$ and $k \in \C$ as above. Suppose that $k + h^\vee \neq 0$. Then $S_{\alpha_i} \colon \mathbb{W}^\kappa(\lambda) \rightarrow \mathbb{W}^\kappa(\lambda-\alpha_i)$ for all $\alpha_i \in \Pi$ and $\lambda \in \mathfrak{h}^*$ are $V^\kappa(\mathfrak{g})$-module homomorphisms along $\widehat{\rho}^\kappa$. In particular, we have
\begin{align*}
\Img \widehat{\rho}^\kappa \subset \bigcap_{\alpha_i \in \Pi}\Ker \left(S_{\alpha_i} \colon \mathbb{W}^\kappa \rightarrow \mathbb{W}^\kappa(-\alpha_i)\right).
\end{align*}
\begin{proof}
It suffices to show that the image of $\widehat{\rho}^\kappa$ lies in the kernel of $S_{\alpha_i} \colon \mathbb{W}^\kappa \rightarrow \mathbb{W}^\kappa(-\alpha_i)$ for all $\alpha_i \in \Pi$. Let $\mathfrak{p}_i$ be a parabolic subalgebra of $\mathfrak{g}$ generated by $\mathfrak{b}_+$ and $f_{\alpha_i}$, and $\mathfrak{l}_i$ be the Levi subalgebra of $\mathfrak{p}_i$. Then $\mathfrak{l}_i = \mathfrak{h}_i \oplus \mathfrak{g}_i$, where $\mathfrak{h}_i$ is the centralizer of $f_{\alpha_i}$ in $\mathfrak{h}$ and $\mathfrak{g}_i$ is isomorphic to one of $\mathfrak{sl}_2$, $\mathfrak{gl}_{1|1}$, $\mathfrak{osp}_{1|2}$ corresponding to the cases that $\alpha_i$ is even, isotropic odd, non-isotropic odd, respectively. Let $\widehat{\rho}^\kappa_{\mathfrak{p}_i} \colon V^\kappa(\mathfrak{g}) \rightarrow \mathbb{W}^\kappa_{\mathfrak{p}_i}$ be the generalized Wakimoto module of $V^\kappa(\mathfrak{g})$ for $\mathfrak{p} = \mathfrak{p}_i$, $\pi^{\kappa-\kappa_c'}_i$ be the Heisenberg vertex algebra associated to $\mathfrak{h}_i$ and $\widehat{\rho}_{i}^{\kappa_i} \colon V^{\kappa_i}(\mathfrak{g}_i) \rightarrow \mathbb{W}_i^{\kappa_i}$ be the Wakimoto module of $V^{\kappa_i}(\mathfrak{g}_i)$ as in Section \ref{sec:Wakimoto_examples}, where $\kappa_i$ is the restriction of $\kappa-\kappa_c'$ to $\mathfrak{g}_i$. Then $\mathbb{W}^\kappa_{\mathfrak{p}_i}(\pi^{\kappa-\kappa_c'}_i \otimes \mathbb{W}_i^{\kappa_i}) = M^{\mathfrak{g}, \mathfrak{p}_i} \otimes \pi^{\kappa-\kappa_c'}_i \otimes \mathbb{W}_i^{\kappa_i}$ has a structure of $V^\kappa(\mathfrak{g})$-module via
\begin{align*}
(\widehat{\rho}^\kappa)' \coloneqq (\operatorname{id} \otimes \widehat{\rho}_{i}^{\kappa_i}) \circ \widehat{\rho}^\kappa_{\mathfrak{p}_i} \colon V^\kappa(\mathfrak{g}) \rightarrow \mathbb{W}^\kappa_{\mathfrak{p}_i}(\pi^{\kappa-\kappa_c'}_i \otimes \mathbb{W}_i^{\kappa_i}).
\end{align*}
By Proposition \ref{prop:Wakimoto_inj}, both of $\widehat{\rho}^\kappa_{\mathfrak{p}_i}$ and $\widehat{\rho}_{i}^{\kappa_i}$ are injective, and so is $(\widehat{\rho}^\kappa)'$. Now, we have an isomorphism of vertex superalgebras $\mathbb{W}^\kappa_{\mathfrak{p}_i}(\pi^{\kappa-\kappa_c'}_i \otimes \mathbb{W}_i^{\kappa_i}) \simeq M^{\mathfrak{g}} \otimes \pi^{\kappa-\kappa_c} = \mathbb{W}^\kappa$, and thus $\mathbb{W}^\kappa$ contains two $V^\kappa(\mathfrak{g})$'s as subalgebras through $\widehat{\rho}^\kappa$ and $(\widehat{\rho}^\kappa)'$. Hence we have an isomorphism $\Img\widehat{\rho}^\kappa \simeq \Img (\widehat{\rho}^\kappa)'$. By construction, this isomorphism is induced by changing the coordinate systems on $N_+$ and then the left action $e^L_{\alpha_i}(z)$ on the LHS will be replaced by $(e^L_i)'(z)$ on the RHS, where
\begin{align*}
(e^L_{\alpha_i})'(z) \coloneqq
\begin{cases}
-a_{\alpha_i}(z) & \mathrm{if}\ \mathfrak{g}_i \simeq \mathfrak{sl}_2,\ \mathfrak{gl}_{1|1},\\
-\left(a_{\alpha_i}(z) + a^*_{\alpha_i}(z)a_{2\alpha_i}(z)\right)& \mathrm{if}\ \mathfrak{g}_i \simeq \mathfrak{osp}_{1|2}
\end{cases}
\end{align*}
due to the computations of the screening operators for $\mathfrak{sl}_2, \mathfrak{gl}_{1|1}, \mathfrak{osp}_{1|2}$ above. Using the fact that $S_{\alpha_i}' \coloneqq \int (e^L_{\alpha_i})'(z)\mathrm{e}^{-\frac{b_i}{k+h^\vee}}(z) dz$ commutes with $(\widehat{\rho}^\kappa)'$, it follows that $S_{\alpha_i}$ also commutes with $\widehat{\rho}^\kappa$. Therefore $\Img \widehat{\rho}^\kappa \subset \Ker \left(S_{\alpha_i} \colon \mathbb{W}^\kappa \rightarrow \mathbb{W}^\kappa(-\alpha_i)\right)$ for all $\alpha_i \in \Pi$. This completes the proof.
\end{proof}
\end{theorem}

\section{Screening descriptions at generic levels}

The goal of this section is to prove the following theorem:

\begin{theorem}\label{thm:screening operators generic}
The image of $\widehat{\rho}^\kappa$ in Theorem \ref{thm:injective_screening} coincides with the intersection of the kernels of the screening operators $S_{\alpha_i}$ for generic $\kappa$.
Therefore, if $\kappa$ is generic,
\begin{align*}
    V^\kappa(\mathfrak{g}) \simeq \bigcap_{\alpha_i \in \Pi}\Ker S_{\alpha_i}.
\end{align*}
\end{theorem}

\subsection{$\lambda$-brackets for Wakimoto modules}

We summarize the fundamental results on $\lambda$-brackets for vertex superalgebras \cite{BK, Kac98}
and their modules \cite{Villarreal}.

Let $V$ be a vertex superalgebra.
The $\lambda$-bracket
$[\cdot{}_\lambda\cdot] \colon V \times V \rightarrow V[\lambda]$
of $V$ is defined by
\begin{align*}
[a{}_\lambda b] = \sum_{n=0}^\infty(a_{(n)}b)\frac{\lambda^n}{n!},\quad
a, b\in V.
\end{align*}
Then the $\lambda$-bracket satisfies \cite{BK, Kac98} the following formulae for $a, b, c \in V$:
\begin{itemize}
\item (sesquilinearlity) $\displaystyle [\partial a{}_\lambda b] = -\lambda[a{}_\lambda b],\quad
[a{}_\lambda \partial b] = (\partial + \lambda)[a{}_\lambda b]$.
\item (skewsymmetry) $\displaystyle [a{}_\lambda b] = -(-1)^{\bar{a}\bar{b}}[b{}_{-\lambda-\partial}a]$.
\item (Jacobi identity) $\displaystyle [a{}_\lambda[b{}_\mu c]]=[[a{}_{\lambda}b]_{\lambda+\mu}c] + (-1)^{\bar{a}\bar{b}}[b{}_\mu[a{}_\lambda c]]$.
\item (noncommutative Wick formula) $\displaystyle [a{}_\lambda\NO{bc}] =\,\NO{[a{}_\lambda b]c} + (-1)^{\bar{a}\bar{b}}\NO{b[a{}_\lambda c]}
+ \int_0^\lambda[[a{}_\lambda b]_\mu c]d\mu$.
\item (noncommutative right Wick formula) $\displaystyle [\NO{ab}{}_\lambda c] =\, \NO{(\mathrm{e}^{\partial\frac{d}{d\lambda}}a)[b{}_\lambda c]}
+ (-1)^{\bar{a}\bar{b}}\NO{(\mathrm{e}^{\partial\frac{d}{d\lambda}}b)[a{}_\lambda c]}
+ (-1)^{\bar{a}\bar{b}}\int_0^\lambda[b{}_\mu[a{}_{\lambda-\mu} c]]d\mu$.
\item (normal order commutator) $\displaystyle \NO{ab} - (-1)^{\bar{a}\bar{b}}\NO{ba} \,= \int_{-\partial}^0[a{}_\lambda b]d\lambda$.
\end{itemize}

Let $M$ be a $V$-module equipped with the action of $\partial$.
The $\lambda$-bracket for $M$
$[\cdot{}_\lambda\cdot] \colon V \times M \rightarrow M[\lambda]$
is defined by
\begin{align*}
[a{}_\lambda m] = \sum_{n=0}^\infty(a_{(n)}m)\frac{\lambda^n}{n!},\quad
a, \in V,\ m \in M.
\end{align*}
Then the $\lambda$-bracket for $M$ satisfies \cite{Villarreal}
the sesquilinearlity for $a \in V$ and $b \in M$,
the Jacobi identity, and noncommutative (right) Wick formula
for $a, b \in V$ and $c \in M$.
We may also define the $\lambda$-bracket
$[\cdot{}_\lambda\cdot] \colon M \times V \rightarrow M[\lambda]$
by the skewsymmetry
\begin{align*}
[m{}_\lambda a] = -(-1)^{\bar{a}\bar{m}}[a{}_{-\lambda-\partial}m]
\end{align*}
for $a \in V$, $m \in M$, and the normally ordered product
$M \times V \rightarrow M$
by the normal order commutator
\begin{align*}
\NO{ma}\, = (-1)^{\bar{a}{\bar{m}}}\NO{am}+\int^0_{-\partial}[m_\lambda a]d\lambda.
\end{align*}

Recall that $\mathbb{W}^\kappa(\xi)$ is the Wakimoto module of the highest weight $\xi \in \mathfrak{h}^*$,
which is generated by the highest weight vector $|\xi\rangle$ as a $\mathbb{W}^\kappa$-module.
As in Section \ref{sec:screening operators},
set $k \in \C$ such that $\kappa(\alpha|\alpha) = 2k$ for any longest even root $\alpha$ of $\mathfrak{g}$.
Suppose $k+h^\vee \neq 0$.
Define the action of $\partial$ on $\mathbb{W}^\kappa(\xi)$ as $L_{-1}$.
That is, the action of $\partial$ is defined by
$[\partial, A_{(n)}] = -n A_{(n-1)}$ for all $A \in \mathbb{W}^\kappa$ and $n \in \Z$,
and
\begin{align*}
\partial|\xi\rangle = \frac{1}{k+h^\vee}\sum_{i=1}^{\dim\mathfrak{h}}c_i b_i{}_{(-1)}|\xi\rangle,
\end{align*}
where $c_i \in \C$ is determined by $\xi = \sum_{i=1}^{\dim\mathfrak{h}}c_i \alpha_i \in \mathfrak{h}^*$.

Recall that 
the screening operator
$S_{\alpha_i} = \int S_{\alpha_i}(z)\ dz \colon \mathbb{W}^\kappa \rightarrow \mathbb{W}^\kappa(-\alpha_i)$
is defined by
\begin{align*}
S_{\alpha_i}(z) = e^L_{\alpha_i}(z) \mathrm{e}^{-\frac{b_i}{k+h^\vee}}(z),
\end{align*}
where
\begin{align*}
e^L_{\alpha_i}(z) = - a_{\alpha_i}(z) + \sum_{\beta > \alpha_i}\NO{P_{\alpha_i, \beta}^L(a^*)(z)a_\beta(z)}
\end{align*}
and $P_{\alpha_i, \beta}^L(x)$ is the polynomial in $\C[N_+]$ defined by \eqref{eq:left inverse action}.
Apply for the $\lambda$-bracket for $\mathbb{W}^\kappa(\xi)$.
Since
\begin{align*}
\mathrm{e}^{-\frac{b_i}{k+h^\vee}}(z) A = \mathrm{e}^{z\partial}Y(A,-z)|\!-\alpha_i\rangle
\end{align*}
for $A \in \mathbb{W}^\kappa$, we have
\begin{align*}
S_{\alpha_i}\cdot A = \left.[e_{\alpha_i}^L{}_{(-1)}|\!-\alpha_i\rangle{}_\lambda A]\right|_{\lambda=0}.
\end{align*}

\subsection{Classical limits}

Define a new parameter $\nu \in \C$ by
\begin{align*}
\nu = \frac{1}{k+h^\vee}
\end{align*}
provided that $k+h^\vee \neq 0$.
Set
\begin{align*}
&\widehat{u} = \nu u\quad
\text{in}\ V^\kappa(\mathfrak{g})
\ \text{for}\ u \in \mathfrak{g},\\
&\widehat{a}_\alpha = \nu a_\alpha,\quad
\widehat{a}^*_\alpha = a^*_\alpha,\quad
\widehat{b}_i = \nu b_i\quad
\text{in}\ \mathbb{W}^\kappa.
\end{align*}
Then
\begin{align*}
&[\widehat{u}_\lambda \widehat{v}] = \nu\widehat{[u,v]} + \nu(1-h^\vee \nu)(u|v)\lambda,\quad
u, v \in \mathfrak{g},\\
&[\widehat{a}_\alpha{}_\lambda\widehat{a}^*_\beta] = \nu\delta_{\alpha,\beta},\quad
[\widehat{a}_\alpha{}_\lambda\widehat{a}_\beta] = 0 = [\widehat{a}^*_\alpha{}_\lambda\widehat{a}^*_\beta],\quad
[\widehat{b}_i{}_\lambda\widehat{b}_j] = \nu(\alpha_i|\alpha_j)\lambda.
\end{align*}
Recall that $\{e_i, h_i, f_i\}_{i=1}^{\dim\mathfrak{h}}$ denotes the Chevalley generators of $\mathfrak{g}$.
Using these generators, the image of $\widehat{\rho}^\kappa$ can be written as follows:
\begin{align*}
&\widehat{\rho}^\kappa(\widehat{e_i}(z))
= \widehat{a}_{\alpha_i}(z) + \sum_{\beta > \alpha_i}\NO{P_i^{\beta}(\widehat{a}^*(z))\widehat{a}_\beta(z)},\\
&\widehat{\rho}^\kappa(\widehat{h_i}(z))
= -\sum_{\beta \in \Delta_+}\beta(h_i)\NO{\widehat{a}^*_\beta(z)\widehat{a}_\beta(z)} + \widehat{b}_i(z),\\
&\widehat{\rho}^\kappa(\widehat{f_i}(z))
= \sum_{\beta \in \Delta_+}\NO{Q_i^\beta(\widehat{a}^*(z))\widehat{a}_\beta(z)} + (c_i\nu+(e_i|f_i))\partial \widehat{a}^*_{\alpha_i}(z) + \widehat{a}^*_{\alpha_i}(z)\widehat{b}_i(z).
\end{align*}

We will use $\nubf$ when $\nu$ is considered a formal parameter.
Define $V^\nubf(\mathfrak{g})$ as a vertex superalgebra over $\C[\nubf]$
generated by $\widehat{u}(z)$ for $u \in \mathfrak{g}$,
and $\mathbb{W}^\nubf$ as a vertex superalgebra over $\C[\nubf]$
generated by $\widehat{a}_\alpha(z), \widehat{a}^*_\alpha(z), \widehat{b}_i(z)$
 for $\alpha \in \Delta_+$ and $i = 1, \ldots, \dim\mathfrak{h}$,
with the OPE relations
\begin{align*}
&[\widehat{u}_\lambda \widehat{v}] = \nubf \widehat{[u,v]} + \nubf (1-h^\vee \nubf )(u|v)\lambda,\quad
\text{for}\ u, v \in \mathfrak{g},\\
&[\widehat{a}_\alpha{}_\lambda\widehat{a}^*_\beta] = \nubf \delta_{\alpha,\beta},\quad
[\widehat{b}_i{}_\lambda\widehat{b}_j] = \nubf (\alpha_i|\alpha_j)\lambda,\quad
[\widehat{a}_\alpha{}_\lambda\widehat{a}_\beta] = [\widehat{a}^*_\alpha{}_\lambda\widehat{a}^*_\beta]
=[\widehat{a}_\alpha{}_\lambda \widehat{b}_i] = [\widehat{a}^*_\alpha{}_\lambda \widehat{b}_i]=0,\\
&\quad\text{for}\ \alpha,\beta \in \Delta_+,\ 
i, j = 1, \ldots, \dim\mathfrak{h}.
\end{align*}
Similarly, we define the $\widehat{\mathbb{W}}^\nubf$-module $\widehat{\mathbb{W}}^\nubf(\xi)$ for $\xi \in \mathfrak{h}^*$
and the screening operators
$S_{\alpha_i}^\nubf = \int S_{\alpha_i}^\nubf(z)\ dz \colon \widehat{\mathbb{W}}^\nubf \rightarrow \widehat{\mathbb{W}}^\nubf(-\alpha_i)$
by
\begin{align*}
S_{\alpha_i}^\nubf(z) = \frac{1}{\nubf}\widehat{e}^L_{\alpha_i}(z) \mathrm{e}^{-\widehat{b}_i}(z).
\end{align*}
Here $S_{\alpha_i}^\nubf(z)$ has the factor $1/\nubf$, but it is well-defined
because $[\widehat{e}_{\alpha_i}^L{}_{(-1)}|\!-\alpha_i\rangle{}_\lambda \widehat{A}]$
has the factor $\nubf$ for any $\widehat{A} \in \widehat{\mathbb{W}}^\nubf$.
By Proposition \ref{prop:Wakimoto_inj} and Theorem \ref{thm:injective_screening},
we can also prove that there exists an injective morphism of vertex superalgebras over $\C[\nubf]$
\begin{align*}
\widehat{\rho}_\nubf \colon \widehat{V}^\nubf(\mathfrak{g}) \rightarrow \widehat{\mathbb{W}}^\nubf
\end{align*}
such that
\begin{align*}
\mathrm{Im}\widehat{\rho}_\nubf  \subset \bigcap_{\alpha_i \in \Pi}\mathrm{Ker}S_{\alpha_i}^\nubf.
\end{align*}

Now, we consider the specialization of the parameter $\nubf$.
Denote by
\begin{align*}
\widehat{V}^\nu(\mathfrak{g}) = V^\nubf(\mathfrak{g}) \underset{\C[\nubf]}{\otimes}\C_\nu,\quad
\widehat{\mathbb{W}}^\nu = \mathbb{W}^\nubf\underset{\C[\nubf]}{\otimes}\C_\nu,
\end{align*}
where $\C_\nu$ is the one-deimensional $\C[\nubf]$-module defined by $\nubf \mapsto \nu \in \C$.
Since all of $V^\kappa(\mathfrak{g})$, $\widehat{V}^\nu(\mathfrak{g})$, $\mathbb{W}^\kappa$ and $\widehat{\mathbb{W}}^\nu$
have PBW bases, we have vertex superalgebra isomorphisms
\begin{align*}
\widehat{V}^\nu(\mathfrak{g}) \simeq V^\kappa(\mathfrak{g}),\quad
\widehat{\mathbb{W}}^\nu \simeq \mathbb{W}^\kappa\quad
\text{if}\ \nu = (k+h^\vee)^{-1}.
\end{align*}
Notice that the isomorphisms just above don't contain the case when $\nu=0$.
Using the specialization functor $? \underset{\C[\nubf]}{\otimes}\C_\nu$,
we also obtain the injective map
\begin{align*}
\widehat{\rho}^{(\nu)} = \widehat{\rho}_\nubf\underset{\C[\nubf]}{\otimes}\C_\nu
\colon \widehat{V}^\nu(\mathfrak{g}) \rightarrow \widehat{\mathbb{W}}^\nu
\end{align*}
and the screening operators
\begin{align*}
S_{\alpha_i}^{(\nu)} = S_{\alpha_i}^\nubf\underset{\C[\nubf]}{\otimes}\C_\nu
\colon \widehat{\mathbb{W}}^\nu \rightarrow \widehat{\mathbb{W}}^\nu(-\alpha_i)
\end{align*}
such that
\begin{align*}
\mathrm{Im}\widehat{\rho}^{(\nu)} \subset \bigcap_{\alpha_i \in \Pi}\mathrm{Ker}S_{\alpha_i}^{(\nu)}.
\end{align*}
Similarly, we have $\widehat{\rho}^{(\nu)} = \widehat{\rho}^\kappa$ and $S_{\alpha_i}^{(\nu)} = S_{\alpha_i}$
if $\nu=(k+h^\vee)^{-1}$.

We apply to the case when $\nu=0$.
Since it corresponds to $k\rightarrow \infty$,
the case $\nu=0$ is called  the \textit{classical limit}.
Denote by
\begin{align*}
V^\infty(\mathfrak{g}) = \widehat{V}^0(\mathfrak{g}),\quad
\mathbb{W}^\infty = \widehat{\mathbb{W}}^0,\quad
\mathbb{W}^\infty(\xi) = \widehat{\mathbb{W}}^0(\xi),\quad
\widehat{\rho}^\infty = \widehat{\rho}^{(0)},\quad
S_{\alpha_i}^\infty = S_{\alpha_i}^{(0)}.
\end{align*}
Both $V^\infty(\mathfrak{g})$ and $\mathbb{W}^\infty$ are commutative vertex superalgebras,
and have the Poisson $\lambda$-brackets defined by
\begin{align*}
\{A_\lambda B\} = \frac{1}{\nubf}[\widehat{A}_\lambda \widehat{B}]|_{\nubf=0},\quad
A, B \in V^\infty(\mathfrak{g})\ \text{or}\ 
A, B \in \mathbb{W}^\infty,
\end{align*}
where $\widehat{A}$ is any preimage of $A$ for the specialization map.
Thus, both $V^\infty(\mathfrak{g})$ and $\mathbb{W}^\infty$ are Poisson vertex superalgebras.
It is also clear that $\widehat{\rho}^\infty$ is an injective Poisson vertex superalgebra homomorphism.
Moreover, $\mathbb{W}^\infty(\xi)$ is a Poisson vertex superalgebra module of $\mathbb{W}^\infty$ by
\begin{align*}
\{A_\lambda m\} = \frac{1}{\nubf}[\widehat{A}_\lambda \widehat{m}]|_{\nubf=0},
\end{align*}
where $\widehat{A}$, $\widehat{m}$ are preimages for the specialization map.
Then it follows from the Jacobi identity that
\begin{align*}
S_{\alpha_i}^\infty \cdot \{A_\lambda B\}
= \left\{(S_{\alpha_i}^\infty\cdot A){}_\lambda B\right\}
+ (-1)^{\bar{\alpha}_i\bar{A}} \left\{A_\lambda (S_{\alpha_i}^\infty\cdot B)\right\},\quad
A, B \in \mathbb{W}^\infty.
\end{align*}
The following proposition will be proved later.

\begin{proposition}\label{prop:screening operators infty}
$\displaystyle \mathrm{Im}\widehat{\rho}^\infty
= \bigcap_{\alpha_i \in \Pi}\mathrm{Ker}S_{\alpha_i}^\infty$.
\end{proposition}

\subsection{Proof of Theorem \ref{thm:screening operators generic}}\label{sec:proof of thm screening op generic}

We prove Theorem \ref{thm:screening operators generic} by using Proposition \ref{prop:screening operators infty}.

Define the $Q$-grading on $\widehat{V}^\nu(\mathfrak{g})$ by
\begin{align*}
\deg_Q |0\rangle = 0,\quad
\deg_Q \widehat{u} = \alpha\ \text{if}\ u \in \mathfrak{g}_\alpha,
\end{align*}
and on $\widehat{\mathbb{W}}^\nu(\xi)$ by
\begin{align*}
\deg_Q|\xi\rangle = 0,\quad
\deg_Q \widehat{a}_\alpha{}_{(n)} = \alpha,\quad
\deg_Q \widehat{a}^*_\alpha{}_{(n)} = -\alpha,\quad
\deg_Q \widehat{b}_i{}_{(n)} = 0
\end{align*}
for all $\alpha \in \Delta_+$, $i=1,\ldots,\dim\mathfrak{h}$, $\lambda \in \mathfrak{h}^*$
and $n \in \Z$.
Then $\widehat{\rho}^{(\nu)}$ is a homogeneous operator of the $Q$-degree $0$,
while $S_{\alpha_i}^{(\nu)}$ is a homogeneous operator of the $Q$-degree $\alpha_i$.
Let $\widehat{\mathbb{W}}^\nu(\xi)(\Delta, \gamma)$
be the homogeneous subspace of $\widehat{\mathbb{W}}^\nu(\xi)$
of the conformal degree $\Delta + \Delta_\xi \in \Z$ and $Q$-degree $\gamma$,
where $\Delta_\xi$ is the conformal degree of the highest vector $|\xi\rangle$.
We have
$\widehat{\mathbb{W}}^\nu(\xi) = \bigoplus_{\Delta \in \Z, \gamma \in Q}\widehat{\mathbb{W}}^\nu(\xi)(\Delta, \gamma)$.
Since each subspace $\widehat{\mathbb{W}}^\nu(\xi)(\Delta, \gamma)$ is finite-dimensional,
the restriction map
\begin{align*}
S_{\alpha_i}^{(\nu)} \colon \widehat{\mathbb{W}}^\nu(\Delta, \gamma) \rightarrow \widehat{\mathbb{W}}^\nu(-\alpha_i)(\Delta, \gamma-\alpha_i)
\end{align*}
is a linear map between finite dimensional vector spaces.
Using the semi-continuity theorem for the algebraic parameter $\nu$,
we have for generic $\nu$
\begin{align*}
\dim\mathrm{Im}\widehat{\rho}^{(\nu)} \cap \widehat{\mathbb{W}}^\nu(\Delta, \gamma) 
\leq \dim \bigcap_{\alpha_i \in \Pi}\mathrm{Ker}_{\widehat{\mathbb{W}}^\nu(\Delta, \gamma)}S_{\alpha_i}^{(\nu)}
\leq \dim \bigcap_{\alpha_i \in \Pi}\mathrm{Ker}_{\widehat{\mathbb{W}}^\nu(\Delta, \gamma)}S_{\alpha_i}^{(0)}.
\end{align*}
By Proposition \ref{prop:screening operators infty}, we have
\begin{align*}
\mathrm{Im}\widehat{\rho}^{(0)} \cap \widehat{\mathbb{W}}^\nu(\Delta, \gamma)
= \bigcap_{\alpha_i \in \Pi}\mathrm{Ker}_{\widehat{\mathbb{W}}^\nu(\Delta, \gamma)}S_{\alpha_i}^{(0)}.
\end{align*}
Hence
\begin{align}\label{eq:isom for homogeneous subspaces}
\bigcap_{\alpha_i \in \Pi}\mathrm{Ker}_{\widehat{\mathbb{W}}^\nu(\Delta, \gamma)}S_{\alpha_i}^\nu
\simeq \bigcap_{\alpha_i \in \Pi}\mathrm{Ker}_{\widehat{\mathbb{W}}^\nu(\Delta, \gamma)}S_{\alpha_i}^0
\end{align}
since $\mathrm{Im}\widehat{\rho}^{(\nu)} \simeq \widehat{V}^\nu(\mathfrak{g}) \simeq \mathrm{Im}\widehat{\rho}^{(0)}$
as conformal-$Q$-bigraded vector spaces for all $\nu \in \C$.

Again by the semi-continuity theorem, \eqref{eq:isom for homogeneous subspaces} must be true for $\nu$ that belongs to some Zariski open dense subset in $\C$ containing $0$,
which we denote by $U(\Delta,\gamma)$.
Then the intersection
$U=\bigcap_{\Delta \in \Z, \gamma \in Q}U(\Delta, \gamma)$ is a nonempty uncountable set.
Therefore, the equation
\begin{align*}
\mathrm{Im}\widehat{\rho}^{(\nu)}
\simeq \bigcap_{\alpha_i \in \Pi}\mathrm{Ker}S_{\alpha_i}^{(0)}
\simeq \bigcap_{\alpha_i \in \Pi}\mathrm{Ker}S_{\alpha_i}^{(\nu)}
\end{align*}
is true for all $\nu \in U$.
We call $\nu$ generic when $\nu \in U$.
As a consequence, we complete the proof of Theorem \ref{thm:screening operators generic}.

\subsection{Special coordinate systems on $N_+$}

Following \cite{FF99}, we introduce the special coordinate system on $N_+$.
Define $\rho^\vee \in \mathfrak{h}$ by $\rho^\vee(\alpha_i) = 1$ for all $i =1, \ldots, \dim\mathfrak{h}$.
The element $\rho^\vee$ is called the Weyl covector of $\mathfrak{g}$.
Choose root vectors $e_\alpha \in \mathfrak{g}_\alpha$, $f_\alpha \in \mathfrak{g}_{-\alpha}$ for $\alpha \in \Delta_+$
such that $(e_\alpha|f_\alpha)=1$.
Then $e_i = e_{\alpha_i}$ and $f_i = f_{\alpha_i}$.
The coordinate system $\{x_\alpha\}_{\alpha \in \Delta_+}$ on $N_+$ is called special if
\begin{align*}
x_\alpha = -\left(K_+(x)\rho^\vee K_+(x)^{-1} \middle| f_\alpha \right),
\end{align*}
where $K_+(x)$ is the canonical element in $N_+(\C[N_+])$,
and $K_+(x)\rho^\vee K_+(x)^{-1}$ is the left adjoint action of $K_+(x) \in N_+(\C[N_+]) \subset G(\C[N_+])$ on $\rho^\vee \in \mathfrak{g}$.
For $G=GL_{m|n}$, we can check the existence of the special coordinate system on $N_+$ by direct calculations.
In general $G$, we can also confirm the special coordinate system on $N_+$ using a suitable faithful representation $G \hookrightarrow \mathrm{GL}_{m|n}$.

Notice that the supertrace on $\mathrm{GL}_{m|n}$ essentially provides the normalized invariant form on $\mathfrak{g}$.
For $P=(a_{ij})\in \mathrm{GL}_{m|n}(A)$ with $A \in \mathsf{SAlg}$,
the supertrace is defined by
\begin{align*}
\mathrm{str}(P) = \sum_{i=1}^{m+n}(-1)^{p(i)}a_{ii},
\end{align*}
where $p(i) = \bar{0}$ if $i \leq m$, and $p(i)=\bar{1}$ otherwise.
Recall that
\begin{align*}
PQ = (a_{ij})\cdot (b_{ij})
= \left(
\sum_{k=1}^{m+n}b_{kj}a_{ik}
\right)
\end{align*}
for $P=(a_{ij}), Q=(b_{ij})\in \mathrm{GL}_{m|n}(A)$.
Then
\begin{align*}
\mathrm{str}(P Q) = \sum_{i,j=1}^{m+n}(-1)^{p(i)}b_{ji}a_{ij},\quad
\mathrm{str}(Q P) = \sum_{i,j=1}^{m+n}(-1)^{p(i)}a_{ji}b_{ij}.
\end{align*}
Since $\bar{a}_{ij} = \bar{b}_{ij} = p(i) + p(j)$,
we have
\begin{align*}
\mathrm{str}(P Q) 
=\sum_{i,j=1}^{m+n}(-1)^{p(i)+\bar{a}_{ij}\bar{b}_{ji}}a_{ij}b_{ji}
=\sum_{i,j=1}^{m+n}(-1)^{p(j)}a_{ij}b_{ji}
=\mathrm{str}(Q P).
\end{align*}
Therefore, we obtain $(PaP^{-1}|b) = (a|P^{-1}bP)$ for
$a, b \in \mathfrak{g}$ and $P \in G(A)$.

Let $c_{\alpha, \beta} \in \C$ be the structure constant defined by
$[e_\alpha, e_\beta] = c_{\alpha, \beta}e_{\alpha+\beta}$ for $\alpha, \beta \in \Delta_+$.
If $\alpha \neq \alpha_i$, we have $[e_i, f_\alpha] = c_{\alpha-\alpha_i, \alpha_i}f_{\alpha-\alpha_i}$
since
$(e_{\alpha-\alpha_i}|[e_{\alpha_i}, f_\alpha])
=([e_{\alpha-\alpha_i}, e_{\alpha_i}]|f_\alpha)
=c_{\alpha-\alpha_i, \alpha_i}$.
Let $\epsilon$ be an even indeterminate such that $\epsilon^2=0$ and $\varphi$ an indeterminate of parity equal to $e_{i}$.
Then
\begin{align*}
\mathrm{e}^{-\epsilon\varphi e_{i}}\cdot x_\alpha
=&-\left(\mathrm{e}^{-\epsilon\varphi e_{i}}K_+(x)\rho^\vee K_+(x)^{-1}\mathrm{e}^{\epsilon\varphi e_{i}} \middle| f_\alpha \right)\\
=&-\left(K_+(x)\rho^\vee K_+(x)^{-1} \middle|  \mathrm{e}^{\epsilon\varphi e_{i}}f_\alpha \mathrm{e}^{-\epsilon\varphi e_{i}} \right)\\
=&-\left(K_+(x)\rho^\vee K_+(x)^{-1} \middle|  f_\alpha+\epsilon\varphi[e_{i}, f_\alpha] \right)\\
=&
\begin{cases}
-\left( K_+(x)\rho^\vee K_+(x)^{-1} \middle| f_\alpha+\epsilon\varphi h_i \right) & \text{if}\ \alpha = \alpha_i,\\
-\left( K_+(x)\rho^\vee K_+(x)^{-1} \middle| f_\alpha+\epsilon\varphi\,c_{\alpha-\alpha_i, \alpha_i}f_{\alpha-\alpha_i} \right)& \text{if}\ \alpha \neq \alpha_i,
\end{cases}\\
=&
\begin{cases}
x_{\alpha_i}-\epsilon\varphi & \text{if}\ \alpha = \alpha_i,\\
x_\alpha-\epsilon\varphi\,c_{\alpha-\alpha_i, \alpha_i}x_{\alpha-\alpha_i}& \text{if}\ \alpha \neq \alpha_i.
\end{cases}
\end{align*}
Thus, we obtain that
\begin{align*}
\rho^L(e_i) = -\partial_{x_{\alpha_i}} - \sum_{\beta \in \Delta_+}c_{\beta, \alpha_i} x_\beta\partial_{x_{\alpha_i+\beta}}.
\end{align*}
Hence,
\begin{align*}
\widehat{e}_i^L(z) = - \widehat{a}_{\alpha_i}(z) - \sum_{\beta \in \Delta_+}c_{\beta, \alpha_i}\NO{\widehat{a}^*_\beta(z)\widehat{a}_{\alpha_i+\beta}(z)}.
\end{align*}
Using these explicit formulae, we will prove Proposition \ref{prop:screening operators infty} in this special setting.
See Section \ref{sec:proof of screening operators infty for special} for the proof of the following proposition:

\begin{proposition}\label{prop:screening operators infty for special}
Proposition \ref{prop:screening operators infty} is true for the special coordinate system on $N_+$.
\end{proposition}

\subsection{Proof of Proposition \ref{prop:screening operators infty}}

We prove Proposition \ref{prop:screening operators infty} for general coordinate systems on $N_+$ by using
Proposition \ref{prop:screening operators infty for special}.

Let $\{x_\alpha\}_{\alpha \in \Delta_+}$ be an arbitrary coordinate system on $N_+$.
Set
\begin{align*}
y_\alpha = -\left(K_+(x)\rho^\vee K_+(x)^{-1} \middle| f_\alpha \right),\quad
\alpha \in \Delta_+.
\end{align*}
Then $\{y_\alpha\}_{\alpha \in \Delta_+}$ forms the special coordinate system on $N_+$,
and we have the coordinate change:
\begin{align*}
y_\alpha = x_\alpha+R_{\alpha}(x),\quad
R_\alpha(x) \in \C[N_+],\quad
\alpha \in \Delta_+,
\end{align*}
where $R_\alpha(x)$ consists of $x_\beta$ with $\beta <\alpha$.
The coordinate change also induces that on the derivatives:
\begin{align*}
\partial_{y_\alpha} = \partial_{x_\alpha} + \sum_{\beta>\alpha}C_{\alpha,\beta}(x)\partial_{x_\beta},\quad
C_{\alpha,\beta}(x) \in \C[N_+],\quad
\alpha \in \Delta_+.
\end{align*}
Then both $y_\alpha$ and $\partial_{y_\alpha}$ have the same parity as $e_\alpha$.
Define a $Q$-grading on $\mathcal{D}_{N_+}$ by
$\deg_Q \partial_{x_\alpha}=\alpha$ and $\deg_Q x_\alpha =-\alpha$.
Then $\deg_Q \partial_{y_\alpha}=\alpha$ and $\deg y_\alpha=-\alpha$ for all $\alpha \in \Delta_+$.
We obtain an automorphism $\sigma$ of a vertex superalgebra $\widehat{\mathbb{W}}^\nu$ defined by
\begin{align*}
\sigma(\widehat{a}_\alpha) = \widehat{a}_\alpha + \sum_{\beta>\alpha}\NO{C_{\alpha,\beta}(\widehat{a}^*)\widehat{a}_\beta},\quad
\sigma(\widehat{a}^*_\alpha) = \widehat{a}^*_\alpha + R_\alpha(\widehat{a}^*),\quad
\sigma(\widehat{b}_i) = \widehat{b}_i
\end{align*}
for all $\alpha \in \Delta_+$ and $i=1,\ldots,\dim\mathfrak{h}$,
and also induces an automorphism of $\widehat{\mathbb{W}}^\nu$-module $\widehat{\mathbb{W}}^\nu(\xi)$,
which we denote by $\sigma$ by abuse of notation, such that
\begin{align*}
\sigma(A)_{(n)}\sigma(m) = \sigma(A_{(n)}m),\quad
A \in \widehat{\mathbb{W}}^\nu,\ 
m \in \widehat{\mathbb{W}}^\nu(\xi),\ 
n \in \Z.
\end{align*}
Using the two coordinate systems
$\{x_\alpha\}_{\alpha \in \Delta_+}$ and $\{y_\alpha\}_{\alpha \in \Delta_+}$,
we derive two injective vertex algebra homomorphisms
\begin{align*}
\widehat{\rho}^{(\nu)}_x \colon \widehat{V}^{\nu}(\mathfrak{g}) \rightarrow \widehat{\mathbb{W}}^\nu,\quad
\widehat{\rho}^{(\nu)}_y \colon \widehat{V}^{\nu}(\mathfrak{g}) \rightarrow \widehat{\mathbb{W}}^\nu,
\end{align*}
respectively, 
and
the associated screening operators
\begin{align*}
S^{(\nu)}_{\alpha_i}{}_x \colon \widehat{\mathbb{W}}^\nu \rightarrow \widehat{\mathbb{W}}^\nu(-\alpha_i),\quad
S^{(\nu)}_{\alpha_i}{}_y \colon \widehat{\mathbb{W}}^\nu \rightarrow \widehat{\mathbb{W}}^\nu(-\alpha_i),
\end{align*}
respectively, such that
\begin{align*}
\widehat{\rho}^{(\nu)}_x = \sigma \circ \widehat{\rho}^{(\nu)}_y,\quad
S^{(\nu)}_{\alpha_i}{}_x = \sigma \circ S^{(\nu)}_{\alpha_i}{}_y.
\end{align*}
By Proposition \ref{prop:screening operators infty for special},
we have
\begin{align*}
\Img\widehat{\rho}^{(\nu)}_y = \bigcap_{\alpha_i \in \Pi}\Ker S^{(\nu)}_{\alpha_i}{}_y
\end{align*}
for generic $\nu$. Therefore,
\begin{align*}
\Img\widehat{\rho}^{(\nu)}_x =
\sigma\left(
\Img\widehat{\rho}^{(\nu)}_y
\right)
=
\sigma\left(
\Ker S^{(\nu)}_{\alpha_i}{}_y
\right)
=
\bigcap_{\alpha_i \in \Pi}\Ker S^{(\nu)}_{\alpha_i}{}_x
\end{align*}
for generic $\nu$. This completes the proof of Proposition \ref{prop:screening operators infty}.

\subsection{Separating variables on $\mathbb{W}^\infty$}

We prepare several results on $\mathbb{W}^\infty$ to prove Proposition \ref{prop:screening operators infty for special}.

Suppose that $N_+$ is equipped with the special coordinate system.
Define a linear map $G_i \colon \mathbb{W}^\infty \rightarrow \mathbb{W}^\infty$
for $i = 1, \ldots, \dim\mathfrak{h}$ by
\begin{align*}
G_i = T_{\alpha_i} \circ S_{\alpha_i}^\infty,
\end{align*}
where we recall that $T_{\alpha_i}$ is the shift operator defined by
$T_{\alpha_i}|-\alpha_i\rangle = |0\rangle$.
By direct calculations, it follows that
\begin{align}\label{eq:G_i cdot aa^*}
G_i \cdot \widehat{a}_\alpha &= -c_{\alpha_i, \alpha}\widehat{a}_{\alpha+\alpha_i},\quad
G_i \cdot \widehat{a}^*_\alpha = -\delta_{\alpha,\alpha_i}-c_{\alpha-\alpha_i,\alpha_i}\widehat{a}^*_{\alpha-\alpha_i},\\
G_i \cdot \widehat{b}_j &= (\alpha_i|\alpha_j)\widehat{e}_i^L
\end{align}

Let $\varpi^\vee_i \in \mathfrak{h}$ be the $i$-th fundamental coweight for $i=1,\ldots,\dim\mathfrak{h}$,
that is,
\begin{align*}
\alpha_i(\varpi^\vee_j) =\delta_{ij}.
\end{align*}
Then $\displaystyle \xi = \sum_{i=1}^{\dim\mathfrak{h}}\xi(\varpi^\vee_i)\alpha_i$ for any $\xi \in \mathfrak{h}^*$.
Define the vector $\widehat{b}_\xi \in \widehat{\mathbb{W}}^{\nu}$ corresponding to $\xi \in \mathfrak{h}^*$ by
\begin{align*}
\widehat{b}_\xi = \sum_{i=1}^{\dim\mathfrak{h}}\xi(\varpi^\vee_i)\widehat{b}_i.
\end{align*}
Let $\theta$ be the highest root of $\mathfrak{g}$.
Then the set of the union $\{\alpha_0\} \sqcup \Pi$ with $\alpha_0 = \delta -\theta$, $\delta$ being an imaginary root,
forms simple roots of  $\widehat{\mathfrak{g}}$.
Set
\begin{align}\label{eq:def-h0}
h_0 = -\sum_{j=1}^{\dim\mathfrak{h}}\theta(\varpi^\vee_j)h_j \in \mathfrak{h}.
\end{align}
Deifne the $0$-th screening operator
$S^{(\nubf)}_{\alpha_0} = \int S^{(\nubf)}_{\alpha_0}(z)dz \colon \widehat{\mathbb{W}}^{\nubf} \rightarrow \widehat{\mathbb{W}}^{\nubf}(\theta)$
by
\begin{align*}
S^{(\nubf)}_{\alpha_0}(z) = -\frac{1}{\nubf}\widehat{a}^*_\theta(z)\mathrm{e}^{\widehat{b}_\theta}(z).
\end{align*}
Then we get a linear map $G_0 \colon \mathbb{W}^\infty \rightarrow \mathbb{W}^\infty$ by
\begin{align*}
G_0 = T_{-\theta} \circ S_{\alpha_0}^{(0)}.
\end{align*}
We have
\begin{align}\label{eq:G_0 cdot aa^*}
G_0 \cdot \widehat{a}_\alpha &= (-1)^{\bar{\theta}}\delta_{\alpha,\theta},\quad
G_0 \cdot \widehat{a}_\alpha^* =0,\\
G_0\cdot \widehat{b}_j &= (\alpha_j|\theta)\widehat{a}_\theta^*.
\end{align}
Note that each $G_i$ defines a derivation of the parity $\bar{\alpha}_i$ on $\mathbb{W}^\infty$:
\begin{align*}
G_i \cdot (AB) = G_i(A) B + (-1)^{\bar{\alpha}_i\bar{A}}A\,G_i(B),\quad
A, B \in \mathbb{W}^\infty.
\end{align*}

Define the vectors $\widehat{c}_i \in \mathbb{W}^\infty$ for $i=1, \ldots, \dim\mathfrak{h}$
by
\begin{align*}
\widehat{c}_i = \widehat{\rho}^\infty(h_i) = \widehat{b}_i -\sum_{\beta \in \Delta_+}\beta(h_i)\widehat{a}^*_\beta\widehat{a}_\beta
\end{align*}
and the linear operators $D_i \colon \mathbb{W}^\infty \rightarrow \mathbb{W}^\infty$ by
\begin{align*}
D_i(A) = \left.\{\widehat{\rho}^\infty(\varpi_i^\vee){}_\lambda A\}\right|_{\lambda=0},\quad
A \in \mathbb{W}^\infty.
\end{align*}
By definition,
\begin{align}\label{eq:G_i cdot c}
G_i \cdot \widehat{c}_j =0,\quad
i=1,\ldots,\dim\mathfrak{h},
\end{align}
and it follows from direct calculations that
\begin{align}\label{eq:G_0 cdot c}
G_0 \cdot \widehat{c}_j = 0.
\end{align}
We also have
\begin{align*}
D_i \cdot \widehat{a}_\alpha = \alpha(\varpi_i^\vee)\widehat{a}_\alpha,\quad
D_i \cdot \widehat{a}_\alpha^* = -\alpha(\varpi_i^\vee)\widehat{a}_\alpha,\quad
D_i \cdot \widehat{b}_j = 0.
\end{align*}
Since they commute with $\partial$, all $D_i$ are diagonal operators on $\mathbb{W}^\infty$
such that $D_i(AB) = D_i(A)B+A\,D_i(B)$ for all $A, B \in \mathbb{W}^\infty$.

Define an even derivation $\widetilde{\partial}$ on $\mathbb{W}^\infty$ by
\begin{align*}
\widetilde{\partial} = \partial - \sum_{i=1}^{\dim\mathfrak{h}}\widehat{c}_i D_i.
\end{align*}
Then $\mathbb{W}^\infty$ is generated by
\begin{align*}
\widetilde{\partial}^n \widehat{a}_\alpha,\quad
\widetilde{\partial}^n \widehat{a}_\alpha^*,\quad
\widetilde{\partial}^n \widehat{c}_i
\end{align*}
for all $n \in \Z_{\geq0}$, $\alpha \in \Delta_+$, $i=1,\ldots, \dim\mathfrak{h}$
as a differential superalgebra with the derivation $\widetilde{\partial}$.

\begin{lemma}\label{lem:[G_i, tilde_partial]}
For $i=0,1,\ldots,\dim\mathfrak{h}$,
we have
\begin{align*}
[G_i, \widetilde{\partial}]
= -\left(\sum_{\beta \in \Delta_+}\beta(h_i)\widehat{a}^*_\beta\widehat{a}_\beta\right)G_i
\end{align*}
on $\mathbb{W}^\infty$, where $h_0$ is defined by \eqref{eq:def-h0}.
\end{lemma}
\begin{proof}
Let $A \in \mathbb{W}^\infty$,
$S_i = \widehat{e}_i^L |-\alpha_i\rangle \in \mathbb{W}^\infty(-\alpha_i)$ for $i=1,\ldots,\dim\mathfrak{h}$
and $S_0 = -\widehat{a}^*_\theta|\theta\rangle \in \mathbb{W}^\infty(\theta)$.
Then we have
\begin{align*}
G_i \cdot A
&= (T_{\alpha_i} \circ S^\infty_{\alpha_i})(A)
= T_{\alpha_i}
\left(
\left.\{S_i{}_\lambda A\}\right|_{\lambda=0}\right),\quad
i=1,\ldots,\dim\mathfrak{h},\\
G_0 \cdot A
&= (T_{-\theta} \circ S^\infty_{\theta})(A)
= T_{-\theta}
\left(
\left.\{S_0{}_\lambda A\}\right|_{\lambda=0}\right).
\end{align*}
By noting that
$\partial|\xi\rangle = \widehat{b}_\xi|\xi\rangle$ for any $\xi \in \mathfrak{h}^*$,
the following hold:
\begin{align*}
G_i \cdot \partial A
&=T_{\alpha_i}
\left(
\left.\{S_i{}_\lambda \partial A\}\right|_{\lambda=0}\right)\\
&=T_{\alpha_i}
\left(\partial
\left.\{S_i{}_\lambda A\}\right|_{\lambda=0}\right)\\
&=\partial\,T_{\alpha_i}
\left(
\left.\{S_i{}_\lambda A\}\right|_{\lambda=0}\right)
+T_{\alpha_i}
\left(-\widehat{b}_i
\left.\{S_i{}_\lambda A\}\right|_{\lambda=0}\right)\\
&=\partial\,(G_i \cdot A) -\widehat{b}_i G_i \cdot A
\end{align*}
for $i=1,\ldots,\dim\mathfrak{h}$,
and
\begin{align*}
G_0 \cdot \partial A
&=T_{-\theta}
\left(
\left.\{S_0{}_\lambda \partial A\}\right|_{\lambda=0}\right)\\
&=T_{-\theta}
\left(\partial
\left.\{S_0{}_\lambda A\}\right|_{\lambda=0}\right)\\
&=\partial\,T_{-\theta}
\left(
\left.\{S_0{}_\lambda A\}\right|_{\lambda=0}\right)
+T_{-\theta}
\left(\widehat{b}_\theta
\left.\{S_0{}_\lambda A\}\right|_{\lambda=0}\right)\\
&=\partial\,(G_0 \cdot A) +\widehat{b}_\theta G_0 \cdot A.
\end{align*}
Hence $[G_i, \partial] = -\widehat{b}_i G_i $
and
$[G_0, \partial] = \widehat{b}_\theta G_0$.
Similarly, using the facts that
\begin{align*}
\left.\{S_i{}_\lambda \widehat{\rho}^\infty(h)\}\right|_{\lambda=0} =0,\quad
\left.\{\widehat{\rho}^\infty(h){}_\lambda |\xi\rangle\}\right|_{\lambda=0}
=\xi(h)|\xi\rangle\
\end{align*}
for $i=0,1,\ldots,\dim\mathfrak{h}$, $h \in \mathfrak{h}$ and $\xi \in \mathfrak{h}^*$,
we have
\begin{align*}
G_i \cdot D_j(A)
&= T_{\alpha_i}\left(
\left.\{S_i{}_\lambda \{\widehat{\rho}^\infty(\varpi^\vee_j){}_\mu A\}\}\right|_{\lambda=\mu=0}
\right)\\
&= T_{\alpha_i}\left(
\left.\{
\{S_i{}_\lambda\widehat{\rho}^\infty(\varpi^\vee_j)\}_{\lambda+\mu}A\}\right|_{\lambda=\mu=0}
+\left.\{\widehat{\rho}^\infty(\varpi^\vee_j){}_\mu\{S_i{}_\lambda A\}\}\right|_{\lambda=\mu=0}
\right)\\
&= T_{\alpha_i} \left(
D_j\left(
\left.\{S_i{}_\lambda A\}\right|_{\lambda=0}
\right)\right)\\
&= D_j(G_i \cdot A) -\alpha_i(\varpi^\vee_j)G_i \cdot A\\
&= D_j(G_i \cdot A) -\delta_{ij}G_i \cdot A,
\end{align*}
\begin{align*}
G_0 \cdot D_j(A)
&= T_{-\theta}\left(
\left.\{S_0{}_\lambda \{\widehat{\rho}^\infty(\varpi^\vee_j){}_\mu A\}\}\right|_{\lambda=\mu=0}
\right)\\
&= T_{-\theta} \left(
D_j\left(
\left.\{S_0{}_\lambda A\}\right|_{\lambda=0}
\right)\right)\\
&= D_j(G_0 \cdot A) +\theta(\varpi^\vee_j)G_0 \cdot A
\end{align*}
for $j=1,\ldots,\dim\mathfrak{h}$.
Hence
$[G_i, D_j] = -\delta_{ij}G_i$ and
$[G_0, D_j] = \theta(\varpi^\vee_j)G_0$.
Therefore, we obtain that
\begin{align*}
[G_i, \widetilde{\partial}]
&= [G_i, \partial] - \sum_{j=1}^{\dim\mathfrak{h}}\widehat{c}_j[G_i, D_j]
= (-\widehat{b}_i+\widehat{c}_i)G_i
= -\left(
\sum_{\beta \in \Delta_+}\beta(h_i)\widehat{a}^*_\beta\widehat{a}_\beta
\right)G_i,\\
[G_0, \widetilde{\partial}]
&= [G_0, \partial] - \sum_{j=1}^{\dim\mathfrak{h}}\widehat{c}_j[G_0, D_j]
= \left(\widehat{b}_\theta- \sum_{j=1}^{\dim\mathfrak{h}}\theta(\varpi^\vee_j)\widehat{c}_j\right)G_0\\
&= -\left(
\sum_{\beta \in \Delta_+}\beta(h_0)\widehat{a}^*_\beta\widehat{a}_\beta
\right)G_0.
\end{align*}
This completes the proof.
\end{proof}

Let $\mathbb{M}$ be the subalgebra of $\mathbb{W}^\infty$ generated by
$\widetilde{\partial}^n \widehat{a}_\alpha$ and
$\widetilde{\partial}^n \widehat{a}_\alpha^*$
for all $n \in \Z_{\geq0}$ and $\alpha \in \Delta_+$,
and
$\mathbb{H}$ be the subalgebra of $\mathbb{W}^\infty$ generated by
$\widetilde{\partial}^n \widehat{c}_i$
for all $n \in \Z_{\geq0}$ and $i=1,\ldots,\dim\mathfrak{h}$.
We have
\begin{align*}
\mathbb{W}^\infty \simeq \mathbb{M} \otimes \mathbb{H}
\end{align*}
as superspaces.

\begin{corollary}\label{cor:separating variables}
For $i=0, 1,\ldots,\dim\mathfrak{h}$,
$\mathbb{M}$ is closed under the action of $G_i$.
Moreover, $G_i$ acts on $\mathbb{H}$ trivially.
\end{corollary}
\begin{proof}
The statement follows from \eqref{eq:G_i cdot aa^*}\eqref{eq:G_0 cdot aa^*}\eqref{eq:G_i cdot c}\eqref{eq:G_0 cdot c}
and Lemma \ref{lem:[G_i, tilde_partial]}.
\end{proof}

As a consequence of Corollary \ref{cor:separating variables},
we get an isomorphism of superspaces:
\begin{align}\label{eq:reduction to M}
\bigcap_{\alpha_i \in \Pi}\Ker S_{\alpha_i}^\infty
= \bigcap_{i=1}^{\dim\mathfrak{h}}\Ker G_i
\simeq \bigcap_{i=1}^{\dim\mathfrak{h}}\Ker_{\mathbb{M}} G_i \otimes \mathbb{H}.
\end{align}

\subsection{Geometric constructions of $\mathbb{M}$}\label{sec:geometric M}

The idea of this section comes from \cite[Sec.7 and Sec.8]{FF99}.

Recall that $\mathcal{L}G$ is the loop space of $G$, whose Lie superalgebra is isomorphic to 
the loop algebra $\mathfrak{g}(\!(t)\!)$.
Let $\widehat{\mathfrak{n}}_+$,
$L_{+}(\mathfrak{h})$,
$L_{+}(\mathfrak{n}_-)$,
$L_{\geq0}(\mathfrak{n}_+)$ be subalgebras of $\mathfrak{g}(\!(t)\!)$ defined by
\begin{align*}
\widehat{\mathfrak{n}}_+
&=\mathfrak{n}_+ \oplus \mathfrak{g}[\![t]\!]t
= L_{+}(\mathfrak{h})  \oplus L_{+}(\mathfrak{n}_-) \oplus L_{\geq0}(\mathfrak{n}_+),\\
L_{+}(\mathfrak{h}) &= \mathfrak{h}[\![t]\!]t,\quad
L_{+}(\mathfrak{n}_-) = \mathfrak{n}_-[\![t]\!]t,\quad
L_{\geq0}(\mathfrak{n}_+) = \mathfrak{n}_+[\![t]\!],
\end{align*}
respectively.
Recall that $H$, $N_-$, $N_+$ are subgroups of $G$ whose Lie superalgebras are
$\mathfrak{h}$, $\mathfrak{n}_-$, $\mathfrak{n}_+$, respectively.
Denote by $\widehat{N}_+$,
$\mathcal{L}_+ H$,
$\mathcal{L}_+ N_-$,
$\mathcal{L}_{\geq0} N_+$,
the pronilpotent subgroups of $\mathcal{L}G$
corresponding to $\widehat{\mathfrak{n}}_+$,
$L_{+}(\mathfrak{h})$,
$L_{+}(\mathfrak{n}_-)$,
$L_{\geq0}(\mathfrak{n}_+)$,
respectively.

Set the canonical element $K_A(x)$ of $A$ in $A(\C[A])$ for $A=H, N_-, N_+$.
Denote by $\widehat{K}_H(x,t)$, $\widehat{K}_{N_-}(x,t)$
the canonical elements of $\mathcal{L}_+ H$, $\mathcal{L}_+ N_-$ in
\begin{align*}
&(\mathcal{L}_{+}H)\left(\C[\mathcal{L}_+ H]\right) = H\left(\C[\mathcal{L}_+ H][\![t]\!]t\right),\\
&(\mathcal{L}_{+}N_-)\left(\C[\mathcal{L}_+ N_-]\right) = N_-\left(\C[\mathcal{L}_+ N_-][\![t]\!]t\right),
\end{align*}
respectively,
and by $\widehat{K}_{N_+}(x,t)$
the canonical element of $\mathcal{L}_{\geq0} N_+$ in
\begin{align*}
(\mathcal{L}_{\geq0}N_+)\left(\C[\mathcal{L}_{\geq0} N_+]\right) = N_+\left(\C[\mathcal{L}_{\geq0}N_+][\![t]\!]\right)
\end{align*}
Then
\begin{align*}
\widehat{K}_+(x, t) = \widehat{K}_H(x, t) \cdot \widehat{K}_{N_-}(x ,t) \cdot \widehat{K}_{N_+}(x, t) \in N_+\left(\C[\widehat{N}_+][\![t]\!]\right)
\end{align*}
forms a canonical element of $\widehat{N}_+$.
Set $\rho^\vee_{-1} = \rho^\vee t^{-1} \in \widehat{\mathfrak{h}}_-$.
Define the elements $p_\alpha, q_\alpha \in \C[\widehat{N}_+]$ for $\alpha \in \Delta_+$ by
\begin{align*}
\varphi_\alpha p_\alpha &= -\int(\varphi_\alpha e_\alpha|\widehat{K}_+(x, t)^{-1}\rho^\vee_{-1}\widehat{K}_+(x, t))\,t^{-1}\,dt,\\
\varphi_\alpha q_\alpha &= -\int(\varphi_\alpha f_\alpha|\widehat{K}_+(x,t)^{-1}\rho^\vee_{-1}\widehat{K}_+(x,t))\,dt.
\end{align*}
where $\varphi_\alpha$ is an indeterminate of the same parity as $\alpha$,
and $\int P(t)\,dt$ denotes the formal residue of $P(t)$, evaluating the coefficient of $t^{-1}$.
Since $\mathfrak{h}(\!(t)\!)$ is commutative in $\mathfrak{g}(\!(t)\!)$, we have
\begin{align*}
&\widehat{K}_+(x,t)^{-1}\rho^\vee_{-1}\widehat{K}_+(x,t)\\
&=\widehat{K}_{N_+}(x, t)^{-1} \cdot \widehat{K}_{N_-}(x ,t)^{-1} \cdot \widehat{K}_H(x, t)^{-1} \cdot
\rho^\vee_{-1}
\cdot \widehat{K}_H(x, t) \cdot \widehat{K}_{N_-}(x ,t) \cdot \widehat{K}_{N_+}(x, t)\\
&=\widehat{K}_{N_+}(x, t)^{-1} \cdot \widehat{K}_{N_-}(x ,t)^{-1} \cdot \widehat{K}_H(x, t)^{-1} \cdot
\widehat{K}_H(x, t) \cdot
\rho^\vee_{-1}
\cdot \widehat{K}_{N_-}(x ,t) \cdot \widehat{K}_{N_+}(x, t)\\
&= \widehat{K}_{N_+}(x, t)^{-1} \cdot \widehat{K}_{N_-}(x ,t)^{-1} \cdot
\rho^\vee_{-1}
\cdot \widehat{K}_{N_-}(x ,t) \cdot \widehat{K}_{N_+}(x, t).
\end{align*}
Thus, we may regard $p_\alpha, q_\alpha$ as regular functions on
the quotient superscheme
\begin{align*}
\mathcal{L}_+H\backslash\widehat{N}_+.
\end{align*}

Induced from the right $\widehat{N}_+$-action on $\mathcal{L}_+H\backslash\widehat{N}_+$,
we have the left $\widehat{\mathfrak{n}}_+$-module structure on $\C[\mathcal{L}_+H\backslash\widehat{N}_+]$.
By abuse of notation, we denote by $u^R$ the action of $u \in \widehat{\mathfrak{n}}_+$ on $\C[\mathcal{L}_+H\backslash\widehat{N}_+]$.
Then
\begin{align*}
\varphi_\alpha(p_\alpha \cdot \mathrm{e}^{\epsilon\varphi_i e_i})
&= -\int(\varphi_\alpha e_\alpha|\mathrm{e}^{-\epsilon\varphi_i e_i}\widehat{K}_+(x, t)^{-1}\rho^\vee_{-1}\widehat{K}_+(x, t)\mathrm{e}^{\epsilon\varphi_i e_i})\,t^{-1}\,dt\\
&= -\int(\mathrm{e}^{\epsilon\varphi_i e_i}\varphi_\alpha e_\alpha\mathrm{e}^{-\epsilon\varphi_i e_i}|\widehat{K}_+(x, t)^{-1}\rho^\vee_{-1}\widehat{K}_+(x, t))\,t^{-1}\,dt\\
&= -\int(\varphi_\alpha e_\alpha + \epsilon\varphi_\alpha\varphi_i[e_i, e_\alpha]|\widehat{K}_+(x, t)^{-1}\rho^\vee_{-1}\widehat{K}_+(x, t))\,t^{-1}\,dt\\
&= \varphi_\alpha(p_\alpha + \epsilon\varphi_ic_{\alpha_i,\alpha}p_{\alpha+\alpha_i}),
\end{align*}
\begin{align*}
\varphi_\alpha(q_\alpha \cdot \mathrm{e}^{\epsilon\varphi_i e_i})
&= -\int(\varphi_\alpha f_\alpha|\mathrm{e}^{-\epsilon\varphi_i e_i}\widehat{K}_+(x, t)^{-1}\rho^\vee_{-1}\widehat{K}_+(x, t)\mathrm{e}^{\epsilon\varphi_i e_i})\,dt\\
&= -\int(\mathrm{e}^{\epsilon\varphi_i e_i}\varphi_\alpha f_\alpha\mathrm{e}^{-\epsilon\varphi_i e_i}|\widehat{K}_+(x, t)^{-1}\rho^\vee_{-1}\widehat{K}_+(x, t))\,dt\\
&= -\int(\varphi_\alpha f_\alpha + \epsilon\varphi_\alpha\varphi_i[e_i, f_\alpha]|\widehat{K}_+(x, t)^{-1}\rho^\vee_{-1}\widehat{K}_+(x, t))\,dt,\\
&= \begin{cases}
\displaystyle -\int(\varphi_\alpha f_\alpha + \epsilon\varphi_\alpha\varphi_ih_i|\widehat{K}_+(x, t)^{-1}\rho^\vee_{-1}\widehat{K}_+(x, t))\,dt, & \text{if}\ \alpha = \alpha_i,\\
\displaystyle -\int(\varphi_\alpha f_\alpha + \epsilon\varphi_\alpha\varphi_ic_{\alpha-\alpha_i,\alpha_i}f_{\alpha-\alpha_i}|\widehat{K}_+(x, t)^{-1}\rho^\vee_{-1}\widehat{K}_+(x, t))\,dt, & \text{if}\ \alpha \neq \alpha_i,
\end{cases}\\
&= \begin{cases}
\varphi_\alpha(q_\alpha+\epsilon\varphi_i) & \text{if}\ \alpha = \alpha_i,\\
\varphi_\alpha(q_\alpha + \epsilon\varphi_ic_{\alpha-\alpha_i,\alpha_i}q_{\alpha-\alpha_i}), & \text{if}\ \alpha \neq \alpha_i.
\end{cases}
\end{align*}
Thus, we obtain that
\begin{align}\label{eq:action of ei}
e_i^R \cdot p_\alpha = c_{\alpha_i,\alpha}p_{\alpha+\alpha_i},\quad
e_i^R \cdot q_\alpha = \delta_{\alpha,\alpha_i} + c_{\alpha-\alpha_i,\alpha_i}q_{\alpha-\alpha_i}
\end{align}
for $i=1,\ldots,\dim\mathfrak{h}$.
Let $e_0 = f_\theta \otimes t$. By similar computations, we also obtain that
\begin{align}\label{eq:action of e0}
e_0^R \cdot p_\alpha = -(-1)^{\bar{\theta}\bar{\alpha}}(\rho^\vee(\theta)\delta_{\alpha,\theta}+c_{\theta-\alpha,\alpha}q_{\theta-\alpha}),\quad
e_0^R \cdot q_\alpha =0.
\end{align}

Next, consider the the left action of $H(At^{-1})$ on $\widehat{N}_+(A)$ by
\begin{align*}
H(At^{-1}) \times \widehat{N}_+(A) \rightarrow \widehat{N}_+(At^{-1}) \twoheadrightarrow \widehat{N}_+(At^{-1})/(H(A) \cdot N_-(A) \cdot (N_+(At^{-1})) \simeq \widehat{N}_+(A),
\end{align*}
where the first map is the multiplication, and
the last isomorphism is induced from
\begin{align*}
\widehat{\mathfrak{n}}_+ t^{-1}/(\mathfrak{h} \oplus \mathfrak{n}_- \oplus \mathfrak{n}_+t^{-1}) \simeq \widehat{\mathfrak{n}}_+.
\end{align*}
Differentiating the left action of $H(At^{-1})$,
we obtain the action of $\mathfrak{h}t^{-1}$ on $\C[\mathcal{L}_+H\backslash\widehat{N}_+]$,
which we denote by $u^L$ for $u \in \mathfrak{h}t^{-1}$.
Set
\begin{align*}
p_\alpha^{(n)} = ((\rho^\vee_{-1})^L)^n \cdot p_\alpha,\quad
q_\alpha^{(n)} = ((\rho^\vee_{-1})^L)^n  \cdot q_\alpha
\end{align*}
for all $n \in \Z_{\geq0}$ and $\alpha \in \Delta_+$.

Recall that $\mathbb{M}$ is generated by
$\widetilde{\partial}^n \widehat{a}_\alpha$ and
$\widetilde{\partial}^n \widehat{a}_\alpha^*$
for all $n \in \Z_{\geq0}$ and $\alpha \in \Delta_+$.
Set
\begin{align*}
&\widehat{p}_\alpha = \rho^\vee(\alpha)\widehat{a}_\alpha + \sum_{\beta \in \Delta_+}c_{\beta,\alpha}\widehat{a}^*_\beta\widehat{a}_{\alpha+\beta},\quad
\widehat{q}_\alpha = \widehat{a}^*_\alpha,\quad
\widehat{p}_\alpha^{(n)} = \widetilde{\partial}^n\widehat{p}_\alpha,\quad
\widehat{q}_\alpha^{(n)} = \widetilde{\partial}^n\widehat{q}_\alpha
\end{align*}
for $n \in \Z_{\geq0}$ and $\alpha \in \Delta_+$.
Then it is clear that $\mathbb{M}$ is generated by
$\widehat{p}_\alpha^{(n)}$ and $\widehat{q}_\alpha^{(n)}$
for all $n \in \Z_{\geq0}$ and $\alpha \in \Delta_+$.
Define a linear map
\begin{align*}
\psi\colon\mathbb{M} \rightarrow \C[\mathcal{L}_+H\backslash\widehat{N}_+],\quad
\widehat{p}_\alpha^{(n)} \mapsto p_\alpha^{(n)},\quad
\widehat{q}_\alpha^{(n)} \mapsto q_\alpha^{(n)}.
\end{align*}

We will prove the following lemma in the next section:

\begin{lemma}\label{lem:[e_i, rho^vee_-1]}
For $i=0,1,\ldots,\dim\mathfrak{h}$, we have
\begin{align*}
[e_i^R, (\rho^\vee_{-1})^L]
= -\left(\sum_{\beta \in \Delta_+}\beta(h_i)\psi(\widehat{a}^*_\beta)\psi(\widehat{a}_\beta)\right)e_i^R
\end{align*}
on $\C[\mathcal{L}_+H\backslash\widehat{N}_+]$, where $h_0$ is defined by \eqref{eq:def-h0}.
\end{lemma}

\begin{theorem}\label{thm:geometric isom for M}
$\psi$ is an isomorphism such that
$\psi \circ G_i = -e_i^R \circ \psi$ for all $i=0,1,\ldots,\dim\mathfrak{h}$
and $\psi \circ \widetilde{\partial} = (\rho^\vee_{-1})^L \circ \psi$.
\end{theorem}
\begin{proof}
Recall that $\mathbb{M}$ has the $\Z$-grading with respect to the conformal weights,
and the $Q$-grading defined in Section \ref{sec:proof of thm screening op generic}.
We have
\begin{align*}
\deg \widehat{p}_\alpha^{(n)} = (n+1, \alpha),\quad
\deg \widehat{q}_\alpha^{(n)} = (n, -\alpha).
\end{align*}
Define the $\Z$-grading on $\C[\mathcal{L}_+H\backslash\widehat{N}_+]$
with respect to the action of $t\partial_t$ on $\widehat{N}_+(A) = G(A[\![t]\!]t)\cdot N_+(A)$,
and the $Q$-grading on $\C[\mathcal{L}_+H\backslash\widehat{N}_+]$
with respect to the right action of $H$ on $\mathcal{L}_+H\backslash\widehat{N}_+$.
Then we have
\begin{align*}
\deg p_\alpha^{(n)} = (n+1, \alpha),\quad
\deg q_\alpha^{(n)} = (n, -\alpha).
\end{align*}
Thus, the map $\psi$ preserves the $\Z \times Q$-bigradings.
For $\Z \times Q$-bigraded superspace
\begin{align*}
V = \bigoplus_{\Delta \in \Z, \alpha \in Q}V(\Delta, \alpha)
=  \bigoplus_{\Delta \in \Z, \alpha \in Q}V(\Delta, \alpha)_{\bar{0}} \oplus V(\Delta, \alpha)_{\bar{1}}
\end{align*}
with $\dim V(\Delta, \alpha)<\infty$, we define the character
\begin{align*}
\mathrm{ch}\,V = \sum_{\Delta \in \Z, \alpha \in Q, \bar{i} \in \Z_2}
\dim V(\Delta, \alpha)_{\bar{i}}\,q^\Delta \xi^i e^\alpha \in \Z[q,\xi][Q],
\end{align*}
where $q$ is an even indeterminate and $\xi$ is an odd indeterminate.
By construction, we have
\begin{align*}
\mathrm{ch}\,\mathbb{M} = \mathrm{ch}\,\C[\mathcal{L}_+H\backslash\widehat{N}_+].
\end{align*}
Therefore, $\psi$ is surjective if it is injective.

To prove the injectivity of $\psi$,
it suffices to show that all $p_\alpha^{(n)}$ and $q_\alpha^{(n)}$ are algebraically independent.
Using the same argument as in \cite[Sec.7, Sec.8]{FF99}
with the actions of $e_i^R$ given by \eqref{eq:action of ei}\eqref{eq:action of e0},
we confirm that all differentials of
$p_\alpha^{(n)}$ and $q_\alpha^{(n)}$ at the identity coset in $\mathcal{L}_+H\backslash\widehat{N}_+$
are linearly independent in the cotangent space of $\mathcal{L}_+H\backslash\widehat{N}_+$,
which is isomorphic to
\begin{align*}
(L_+(\mathfrak{h})\backslash\widehat{\mathfrak{n}}_+)^* \simeq \mathfrak{n}_-[t^{-1}] \oplus \mathfrak{n}_+[t^{-1}]t^{-1}.
\end{align*}
Thus, all $p_\alpha^{(n)}$ and $q_\alpha^{(n)}$ are algebraically independent,
and so $\psi$ is injective.

Finally, we can check that $G_i$ acts on $p_\alpha, q_\alpha$ as $-e_i^R$ through $\psi$
by comparing \eqref{eq:G_i cdot aa^*}\eqref{eq:G_0 cdot aa^*} with \eqref{eq:action of ei}\eqref{eq:action of e0}.
To show $\psi \circ \widetilde{\partial} = (\rho^\vee_{-1})^L \circ \psi$,
we only need to compare Lemma \ref{lem:[G_i, tilde_partial]} with Lemma \ref{lem:[e_i, rho^vee_-1]}.
This proves $\psi \circ G_i = -e_i^R \circ \psi$
since $\C[\mathcal{L}_+H\backslash\widehat{N}_+]$ is generated by $p^{(n)}_\alpha, q^{(n)}_\alpha$.
This completes the proof.
\end{proof}

\subsection{Proof of Lemma \ref{lem:[e_i, rho^vee_-1]}}

In this section, we prove Lemma \ref{lem:[e_i, rho^vee_-1]}, which completes the proof of Theorem \ref{thm:geometric isom for M}.
This section is inspired by the ideas from \cite{FF95, Fre98}.

For any $A \in \mathsf{SAlg}$, $g(t) \in \widehat{N}_+(A)$ is of the form
\begin{align*}
g(t) = \left(
I + \sum_{i=1}^\infty g_i t^i
\right)\cdot g_0,\quad
g_0 = \left.g(t)\right|_{t=0} \in N_+(A),\quad
g_i = \int g(t)g_0^{-1}t^{-i-1}dt\in \mathfrak{g}(A).
\end{align*}
Then
\begin{align*}
g(t)^{-1}\rho^\vee_{-1} g(t) = g_0^{-1}\left(
\rho^\vee t^{-1} + [\rho^\vee, g_1] + O(t)
\right)g_0.
\end{align*}
Define the map $d_{g(t)} \colon  \mathfrak{g}(A) \rightarrow A$ by
\begin{align}\label{eq:d_g(t)}
d_{g(t)}(u)=
-\int(u|g(t)^{-1}\rho^\vee_{-1} g(t))t^{-1}dt
=-(u|g_0^{-1}[\rho^\vee, g_1]g_0)
=-(g_0\,u\,g_0^{-1}|[\rho^\vee, g_1])
\end{align}
for $u \in \mathfrak{g}(A)$.
Then the map
\begin{align*}
(\mathcal{L}_+H\backslash\widehat{N}_+)(A) \rightarrow (T^*N_+ )(A),\quad
\overline{g(t)} \mapsto (g_0, d_{g(t)}|_{\mathfrak{n}_+(A)})
\end{align*}
is well-defined,
where $\overline{g(t)}$ denotes the coset element of $g(t)$ in $(\mathcal{L}_+H\backslash\widehat{N}_+)(A)$,
and we use the isomorphism
$(T^*N_+)(A) \simeq N_+(A) \times \mathfrak{n}_+^*(A)$
since $N_+$ is an affine supervariety.

Apply for $A=\C[\mathcal{L}_+H\backslash\widehat{N}_+]$ and $g(t) = \widehat{K}_+(x,t)$.
Recall that
\begin{align*}
\varphi_\alpha q_\alpha
&= -\int(\varphi_\alpha f_\alpha|\widehat{K}_+(x,t)^{-1}\rho^\vee_{-1}\widehat{K}_+(x,t))\,dt\\
&= -(\varphi_\alpha f_\alpha|\widehat{K}_+(x,t)_0^{-1}\rho^\vee\widehat{K}_+(x,t)_0)
\end{align*}
with 
$\widehat{K}_+(x,t)_0 = \left.\widehat{K}_+(x,t)\right|_{t=0} \in N_+(\C[\mathcal{L}_+H\backslash\widehat{N}_+])$.
Then $\{q_\alpha\}_{\alpha \in \Delta_+}$ forms a coordinate system on $N_+$.
We also have
\begin{align}\label{eq:d_K(e_alpha)=p_alpha}
\varphi_\alpha p_\alpha = -\int(\varphi_\alpha e_\alpha|\widehat{K}_+(x, t)^{-1}\rho^\vee_{-1}\widehat{K}_+(x, t))\,t^{-1}\,dt
=d_{\widehat{K}_+(x, t)}(\varphi_\alpha e_\alpha).
\end{align}
By \eqref{eq:d_g(t)}, $\{p_\alpha\}_{\alpha \in \Delta_+}$ forms a coordinate system on $\mathfrak{n}_+^*$.
Hence $\{(q_\alpha, p_\alpha)\}_{\alpha \in \Delta_+}$ is a coordinate system on $T^*N_+$.

The standard coordinate system $\{(q_\alpha, r_\alpha)\}_{\alpha \in \Delta_+}$ on $T^*N_+$
is defined as $r_\alpha$ to be the dual coordinate to $\partial_{q_\alpha}$:
\begin{align*}
d=\sum_{\alpha \in \Delta_+}r_\alpha dq_\alpha.
\end{align*}
Recall that $\C[N_+]$ is the left $\mathfrak{n}_+$-module induced from the right action of $N_+$.
Then, by similar computations to Section \ref{sec:geometric M}, we have
\begin{align*}
e_\alpha^R \cdot q_\beta = 
\begin{cases}
\rho^\vee(\alpha) & \text{if}\ \alpha=\beta,\\
c_{\beta-\alpha,\alpha}q_{\beta-\alpha}& \text{if}\ \alpha<\beta,\\
0 & \text{if}\ \text{otherwise}.
\end{cases}
\end{align*}
Thus, we get the expression
\begin{align*}
e_\alpha^R = \rho^\vee(\alpha)\partial_{q_\alpha} + \sum_{\beta \in \Delta_+}c_{\beta,\alpha}q_\beta\partial_{q_{\alpha+\beta}}.
\end{align*}
so that
\begin{align*}
d(\varphi_\alpha e_\alpha) = \varphi_\alpha(\rho^\vee(\alpha)r_\alpha + \sum_{\beta \in \Delta_+}c_{\beta,\alpha}q_\beta r_{\alpha+\beta}).
\end{align*}
Therefore, under the coordinate change between
$\{(q_\alpha, p_\alpha)\}_{\alpha \in \Delta_+}$ and $\{(q_\alpha, r_\alpha)\}_{\alpha \in \Delta_+}$,
we obtain
from \eqref{eq:d_K(e_alpha)=p_alpha}
that 
\begin{align}\label{eq:p_alpha_r_alpha}
p_\alpha = \rho^\vee(\alpha)r_\alpha + \sum_{\beta \in \Delta_+}c_{\beta,\alpha}q_\beta r_{\alpha+\beta}.
\end{align}
Notice that $\C[N_+]$ has a left $\mathfrak{h}$-action induced from the right action of $H$.
By similar computations to Section \ref{sec:geometric M},
\begin{align*}
h^R \cdot q_\beta = -\beta(h)q_\beta,\quad
h \in \mathfrak{h}.
\end{align*}
Thus, we get the expression
\begin{align*}
h^R = -\sum_{\beta \in \Delta_+}\beta(h)q_\beta \partial_{q_\beta}
\end{align*}
so that
\begin{align*}
d(h) = -\sum_{\beta \in \Delta_+}\beta(h)q_\beta r_\beta.
\end{align*}
Therefore, we obtain that
\begin{align}\label{eq:d_K(h)}
d_{\widehat{K}_+(x, t)}(h)
= -\int(h|\widehat{K}_+(x, t)^{-1}\rho^\vee \widehat{K}_+(x, t))t^{-1}dt
= -\sum_{\beta \in \Delta_+}\beta(h)q_\beta r_\beta.
\end{align}

Now, consider the commutation relations between $e_i^R$ and $(\rho_{-1}^\vee)^L$
for $i=0,1,\ldots,\dim\mathfrak{h}$.
Recall that the action $(\rho_{-1}^\vee)^L$ is induced from the left action of $H(At^{-1})$ with the first projection
\begin{align*}
\widehat{\mathfrak{n}}_+t^{-1} = \widehat{\mathfrak{n}}_+ \oplus (\mathfrak{h}\oplus\mathfrak{n}_-\oplus\mathfrak{n}_+ t^{-1})
\twoheadrightarrow \widehat{\mathfrak{n}}_+,\quad
a \mapsto a_+.
\end{align*}
We also denote the second projection by
\begin{align*}
\widehat{\mathfrak{n}}_+t^{-1} = \widehat{\mathfrak{n}}_+ \oplus (\mathfrak{h}\oplus\mathfrak{n}_-\oplus\mathfrak{n}_+ t^{-1})
\twoheadrightarrow (\mathfrak{h}\oplus\mathfrak{n}_-\oplus\mathfrak{n}_+ t^{-1}),\quad
a \mapsto a_-.
\end{align*}
Apply for
$a=\widehat{K}_+(x,t)^{-1}\rho^\vee_{-1}\widehat{K}_+(x,t)$.
Then, by direct culculations, we have
\begin{align*}
[\varphi_i e_i^R, (\rho_{-1}^\vee)^L] \cdot \widehat{K}_+(x,t)
&=\widehat{K}_+(x,t)  \left(
[a_+, \varphi_ie_i]
-[a,\varphi_ie_i]_+
\right)\\
&=-\widehat{K}_+(x,t) [a_-,\varphi_ie_i]_+.
\end{align*}
Here we use the following identity equations:
\begin{align*}
a
=a_+ +
a_-,\quad
[a_+,\varphi_ie_i]_+
=[a_+,\varphi_ie_i].
\end{align*}
Now, set 
\begin{align*}
a_-
= a_{\mathfrak{h}} + a',\quad
a_{\mathfrak{h}} \in \mathfrak{h},\quad
a' \in \mathfrak{n}_-\oplus \mathfrak{n}_+t^{-1}.
\end{align*}
Then
\begin{align*}
&[a_-,\varphi_ie_i]_+
=[a_{\mathfrak{h}}, \varphi_ie_i]
=\varphi_i\alpha_i(a_{\mathfrak{h}})e_i,\\
&\alpha_i(a_{\mathfrak{h}})
=\int(h_i|a)t^{-1}dt
=-d_{\widehat{K}_+(x,t)}(h_i).
\end{align*}
Therefore, we obtain that
\begin{align*}
[\varphi_i e_i^R, (\rho_{-1}^\vee)^L] \cdot \widehat{K}_+(x,t)
=\widehat{K}_+(x,t)\left(
\varphi_i d_{\widehat{K}_+(x,t)}(h_i)e_i
\right)
=\varphi_i d_{\widehat{K}_+(x,t)}(h_i)e_i^R\cdot\widehat{K}_+(x,t).
\end{align*}
By \eqref{eq:d_K(h)}, we have
\begin{align*}
[e_i^R, (\rho_{-1}^\vee)^L] = d_{\widehat{K}_+(x,t)}(h_i)\,e_i^R
=-\left(
\sum_{\beta \in \Delta_+}\beta(h_i)q_\beta r_\beta
\right)e_i^R.
\end{align*}
Combining with these equations with the fact that $r_\alpha=\psi(\widehat{a}_\alpha)$ and $q_\alpha=\psi(\widehat{a}_\alpha^*)$
from \eqref{eq:p_alpha_r_alpha}, we complete the proof.

\subsection{Proof of Proposition \ref{prop:screening operators infty for special}}\label{sec:proof of screening operators infty for special}

By \eqref{eq:reduction to M} and Theorem \ref{thm:geometric isom for M}, we obtain that
\begin{align*}
\bigcap_{\alpha_i \in \Pi}\Ker S^{\infty}_{\alpha_i}
\simeq \bigcap_{i=1}^{\dim\mathfrak{h}}\Ker_{\mathbb{M}}G_i\otimes\mathbb{H}
\simeq \bigcap_{i=1}^{\dim\mathfrak{h}}\Ker_{\C[\mathcal{L}_+H\backslash\widehat{N}_+]}e_i^R\otimes\mathbb{H}.
\end{align*}
Since $e_i^R$ for $i=1,\ldots,\dim\mathfrak{h}$ generates $\mathfrak{n}_+$,
\begin{align*}
\bigcap_{i=1}^{\dim\mathfrak{h}}\Ker_{\C[\mathcal{L}_+H\backslash\widehat{N}_+]}e_i^R
= \C[\mathcal{L}_+H\backslash\widehat{N}_+]^{\mathfrak{n}_+}
\simeq \C[\mathcal{L}_+H\backslash\widehat{N}_+/N_+].
\end{align*}
Then the $\Z \times Q$-bigraded character of $V^\infty(\mathfrak{g})$
coincides with that of
$\C[\mathcal{L}_+H\backslash\widehat{N}_+/N_+] \otimes \mathbb{H}$
with respect to the conformal weight and $Q$-grading.
Therefore, the embedding
\begin{align*}
\widehat{\rho}^\infty \colon V^\infty(\mathfrak{g}) \hookrightarrow \bigcap_{\alpha_i \in \Pi}\Ker S^{\infty}_{\alpha_i}
\simeq \C[\mathcal{L}_+H\backslash\widehat{N}_+/N_+] \otimes \mathbb{H}
\end{align*}
is an isomorphism.
This completes the proof of Proposition \ref{prop:screening operators infty for special}.

\appendix
\section{Examples of lower rank cases}
\subsection{$\g=\mathfrak{gl}_{1|2}$}
We have two invariant bilinear form on $\mathfrak{gl}_{1|2}$. We set $\kappa_K(x,y)=\mathsf{str}_{\mathfrak{gl}_{1|2}}(\mathsf{ad}_x\mathsf{ad}_y)$ and $\kappa_{\mathsf{str}}(x,y)=-\mathsf{str}(xy)$. We set $V^k(\mathfrak{gl}_{1|2})=V^{k \kappa_{\mathsf{str}}}(\mathfrak{gl}_{1|2})$.
For $k\in \C$, we have an embedding of vertex superalgebras 
\begin{align*}
    \begin{array}{cl}
        \widehat{\rho}_1^R\colon & V^{k}(\mathfrak{gl}_{1|2})\rightarrow M^{\mathfrak{gl}_{1|2}}\otimes \pi^{k\kappa_{\mathsf{str}}-\frac{1}{2}\kappa_{K}}_\mathfrak{h}\\
        &E_{1,2}(z)\mapsto \phi_1(z),\quad E_{2,3}(z)\mapsto a(z)+:\phi_1^*(z)\phi_2(z):,\quad E_{1,3}(z)\mapsto \phi_2(z),\vspace{1mm} \\
        &E_{1,1}(z)\mapsto -:\phi_1^*(z)\phi_1(z):-:\phi_2^*(z)\phi_2(z):+b_1(z)\\
        &E_{2,2}(z)\mapsto :\phi_1^*(z)\phi_1(z):-:a^*(z)a(z):+b_2(z)\\
        &E_{3,3}(z)\mapsto :\phi_2^*(z)\phi_2(z):+:a^*(z)a(z):+b_3(z)\vspace{1mm}\\
        &E_{2,1}(z)\mapsto -:\phi^*_1(z)\phi^*_2(z)\phi_2(z):+:\phi^*_2(z)a(z):-:a^*(z)\phi^*_1(z)a(z):\\
        &\hspace{1.7cm}+:\phi^*_1(z)(b_1(z)+b_2(z)):-(k + 1)\partial \phi^*_1(z)\\
        &E_{3,2}(z)\mapsto -:\phi^*_2(z)\phi_1(z):-:a^{*}(z)^2a(z):\\
        &\hspace{1.7cm}+:a^*(b_2(z)-b_3(z)):+(k-1)\partial a^*(z)\\
        &E_{3,1}(z)\mapsto :\phi^*_1(z)\phi^*_2(z)\phi_1(z):+:a^*(z)\phi^*_2(z)a(z):-:a^{*}(z)^2\phi^*_1(z)a(z):\\
        &\hspace{1.7cm}+:\phi^*_2(z)(b_1(z)+b_3(z)):-:\phi^*_1(z)a^*(z)(b_2(z)-b_3(z)):\\
       &\hspace{1.7cm}-(k - 1)\partial \phi^*_2(z)+ (k-1) :\phi_1^*(z)\partial a^*(z):-2 \partial :\phi^*_1(z)a^*(z):.
    \end{array}
\end{align*}
The image is contained in the kernel of screening operators
\begin{align*}
    &S_1^{(1)}=\int Y((\phi_{1,-1}+a^*_0\phi_{2,-1})|-\alpha_1\rangle,z)dz \colon \mathbb{W}^{k}(0)\rightarrow \mathbb{W}^{k}(-\alpha_1),\\
    &S_2^{(1)}=\int Y(a_{-1}|-\alpha_2\rangle,z)dz \colon \mathbb{W}^{k}(0)\rightarrow \mathbb{W}^{k}(-\alpha_2).
\end{align*}

For $k\in \C$, we have an embedding of vertex superalgebras 
\begin{align*}
    \begin{array}{cl}
        \widehat{\rho}_2^R\colon & V^{k}(\mathfrak{gl}_{1|2})\rightarrow M^{\mathfrak{gl}_{1|2}}\otimes \pi^{k\kappa_{\mathsf{str}}-\frac{1}{2}\kappa_{K}}_\mathfrak{h}\\
        &E_{2,1}(z)\mapsto \phi_1(z),\quad E_{2,3}(z)\mapsto a(z),\quad E_{1,3}(z)\mapsto \phi_2(z)+:\phi^*_1(z) a(z):,\vspace{1mm} \\
        &E_{1,1}(z)\mapsto :\phi_1^*(z)\phi_1(z):-:\phi_2^*(z)\phi_2(z):+b_1(z)\\
        &E_{2,2}(z)\mapsto -:\phi_1^*(z)\phi_1(z):-:a^*(z)a(z):+b_2(z)\\
        &E_{3,3}(z)\mapsto :\phi_2^*(z)\phi_2(z):+:a^*(z)a(z):+b_3(z)\vspace{1mm}\\
        &E_{1,2}(z)\mapsto -:a^*(z)\phi^*_2(z):-:\phi^*_1(z)\phi^*_2(z)\phi_2(z):-:\phi^*_1(z)a^*(z)a(z):\\
        &\hspace{1.7cm}+:\phi^*_1(z)(b_1(z)+b_2(z)):+k \partial \phi^*_1(z)\\
        &E_{3,2}(z)\mapsto -:a^*(z)\phi^*_1(z)\phi_1(z):-:a^{*}(z)\phi^*_2(z) \phi_2(z):-:a^{*2}(z)a(z):\\
        &\hspace{1.7cm}+:a^*(b_2(z)-b_3(z)):-:\phi^*_1(z)\phi^*_2(z)(b_1(z)+b_3(z)):\\
        &\hspace{1.7cm}+ \partial a^*(z)+(k+1) :\phi^*_1(z) \partial \phi^*_2(z):\\
        &E_{3,1}(z)\mapsto :a^*(z)\phi_1(z):+:\phi^*_2(z)(b_1(z)+b_3(z)):-(k+1)\partial \phi^*_2(z).
    \end{array}
\end{align*}
The image is contained in the kernel of screening operators
\begin{align*}
    &S_1^{(2)}=\int Y((\phi_{1,-1}-\phi^*_{2,0}a_{-1})|\alpha_1\rangle,z)dz \colon \mathbb{W}^{k}(0)\rightarrow \mathbb{W}^{k}(\alpha_1),\\
    &S_2^{(2)}=\int Y(\phi_{2,-1}|-(\alpha_1+\alpha_2)\rangle,z)dz \colon \mathbb{W}^{k}(0)\rightarrow \mathbb{W}^{k}(-\alpha_1-\alpha_2).
\end{align*}

\subsection{$\mathfrak{g}=\mathfrak{psl}_{2|2}$}

Let $h_1=-e_{1,1}-e_{3,3}$, $h_2=e_{1,1}-e_{2,2}$, $h_3=e_{2,2}+e_{4,4}$, $e_1 = e_{3,1}$, $e_2=e_{1,2}$, $e_3=e_{2,4}$, $e_4=e_{3,2}$, $e_5=e_{1,4}$, $e_6=e_{3,4}$, $f_1=-e_{1,3}$, $f_2=e_{2,1}$, $f_3=e_{4,2}$, $f_4=-e_{2,3}$, $f_5=e_{4,1}$, $f_6=-e_{4,3}$ in $\mathfrak{sl}_{2|2}$. Set $(x|y)=\operatorname{Str}(x \circ y)$ for $x, y \in \mathfrak{sl}_{2|2}$. Then $\widetilde{\mathfrak{h}} = \operatorname{Span}_\C\{h_1, h_2, h_3\}$ is a Cartan subalgebra of $\mathfrak{sl}_{2|2}$ and denote by $\alpha_i \in \widetilde{\mathfrak{h}}^*$ corresponding to $h_i$ under the isomorphism $\widetilde{\mathfrak{h}}^* \isom \widetilde{\mathfrak{h}}$ with respect to $(\cdot|\cdot)$. The set $\{\alpha_1, \alpha_2, \alpha_3\}$ forms a set of simple roots in $\mathfrak{sl}_{2|2}$ with the relations
\begin{align*}
(\alpha_1|\alpha_1) = (\alpha_3|\alpha_3) = (\alpha_1|\alpha_3) = 0,\quad
(\alpha_2|\alpha_2)=2,\quad
(\alpha_2|\alpha_1)=(\alpha_2|\alpha_3) = -1.
\end{align*}
Now consider $\mathfrak{g}=\mathfrak{psl}_{2|2}=\mathfrak{sl}_{2|2}/\C I$, where $I = e_{1,1}+e_{2,2}+e_{3,3}+e_{4,4}$. By abuse of notation, we shall write the same $u \in \mathfrak{psl}_{2|2}$ for the image of $u \in \mathfrak{sl}_{2|2}$ by the canonical projection. Then $h_3$ is identified with $h_1$ so that $\alpha_3$ with $\alpha_1$, and the set $\{\alpha_1, \alpha_2\}$ forms a set of simple roots of $\mathfrak{psl}_{2|2}$. We have a triangular decomposition $\mathfrak{g} - \mathfrak{n}_; \oplus \mathfrak{h} \oplus \mathfrak{n}_-$, where $\mathfrak{h} = \operatorname{Span}_\C\{h_1, h_2\}$, $\mathfrak{n}_+ = \operatorname{Span}_\C\{e_i\}_{i=1}^6$ and $\mathfrak{n}_-=\operatorname{Span}_\C\{f_i\}_{i=1}^6$. Let $V^k(\mathfrak{psl}_{2|2}) = V^\kappa(\mathfrak{psl}_{2|2})$ for $\kappa(u|v) = k (u|v)$. Denote by even generators $a_i(z), a^*_i(z)$ of $M^{\mathfrak{psl}_{2|2}}$ corresponding to even elements $e_i$ for $i=2,6$ and odd generators $\phi_i(z), \phi_i^*(z)$ of $M^{\mathfrak{psl}_{2|2}}$ corresponding to odd elements $e_i$ for $i=1,3,4,5$. The Heisenberg vertex algebra $\pi^k$ associated to $\mathfrak{h}$ at level $\kappa$ is generated by $b_1(z)$ and $b_2(z)$ corresponding to $h_1, h_2$. Set $\mathbb{W}^k = M^{\mathfrak{psl}_{2|2}} \otimes \pi^k$. Then there exists the Wakimoto free field realization $\widehat{\rho}^k \colon V^k(\mathfrak{psl}_{2|2}) \rightarrow \mathbb{W}^k$ defined by
\begin{align*}
&e_1 \mapsto \phi_1+\phi^*_5 a_6,\\
&e_2 \mapsto a_2+\phi^*_1\phi_4-\phi_3\phi_5,\\
&e_3 \mapsto \phi_3,\\
&e_4 \mapsto \phi_4+\phi^*_3a_6,\\
&e_5 \mapsto \phi_5,\\
&e_6 \mapsto a_6,\\
&h_1 \mapsto\ \NO{a^*_2a_2}+\NO{a^*_6a_6}+\NO{\phi^*_4\phi_4}+\NO{\phi^*_5\phi_5}+b_1,\\
&h_2 \mapsto -2\NO{a^*_2a_2}+\NO{\phi^*_1\phi_1}+\NO{\phi^*_3\phi_3}-\NO{\phi^*_4\phi_4}-\NO{\phi^*_5\phi_5}+b_2,\\
&f_1 \mapsto\ \NO{a^*_2\phi^*_1a_2}+a^*_6\phi_5+\NO{\phi^*_1\phi^*_4\phi_4}-\phi^*_4 a_2 +(k-1)\partial\phi^*_1+\phi^*_1 b_1,\\
&f_2 \mapsto -\NO{(a^*_2)^2a_2}+\phi^*_4\phi_1-\phi^*_5\phi_3+(k-2)\partial a^*_2+a^*_2 b_2,\\
&f_3 \mapsto\ \NO{a^*_2\phi^*_3 a_2}+a^*_6\phi_4+\NO{a^*_6\phi_3 a_6}-\phi^*_1\phi^*_5\phi_4+\NO{\phi^*_3\phi^*_4\phi_4}+\NO{\phi^*_3\phi^*_5\phi_5}+\phi^*_5 a_2+ k\partial\phi^*_3+\phi^*_3 b_1,
\end{align*}
where $f_4, f_5, f_6$ are determined by the relations $f_4=[f_2,f_1]$, $f_5=[f_3, f_2]$ and $f_6 = [f_3, f_4]$. For generic $k$, we have 
\begin{align*}
\Img\widehat{\rho}^k =
&\Ker \int (\phi_1+a^*_2\phi_4)(z)\mathrm{e}^{-\frac{b_1}{k}}(z)dz\\ &\cap\ \Ker\int a_2(z)\mathrm{e}^{-\frac{b_2}{k}}(z)dz\\
&\cap\ \Ker\int(\phi_3-a^*_2\phi_5+a^*_2\phi_1a_6-\phi^*_4a_6)(z)\mathrm{e}^{-\frac{b_1}{k}}(z)dz.
\end{align*}
\bibliographystyle{alpha} 
\bibliography{refs}

\end{document}